\documentclass[a4paper,11pt, twoside]{amsart}
\usepackage[utf8]{inputenc}
\usepackage{amsmath,amsthm}
\usepackage{amssymb}
\usepackage{etoolbox}
\usepackage{mathrsfs}
\usepackage[cal=boondox]{mathalfa}
\usepackage{amscd}
\usepackage{amsfonts}
\usepackage{booktabs}
\usepackage{tikz}
\usepackage{tikz-cd}
\usepackage{rotating}
\usepackage{tcolorbox}
\usepackage{xcolor}
\usepackage{mathtools}
\usepackage[shortlabels]{enumitem}
\usepackage[
backend=biber,
style=alphabetic,
sorting=anyt,
backref=true,
backrefstyle=none, minbibnames=6, maxbibnames=10,
giveninits=true,
]{biblatex}
\RequirePackage{doi}
\setlist{itemsep=1.0 pt}

\usepackage[a4paper,top=3cm,bottom=3cm,left=3cm,right=3cm]{geometry}
\usepackage{textgreek}

\theoremstyle{plain}
\newtheorem{teo}{Theorem}[section]
\newtheorem{prop}[teo]{Proposition}
\newtheorem{lemma}[teo]{Lemma}
\newtheorem{cor}[teo]{Corollary}

\newtheorem{thmintroinner}{Theorem}

\newenvironment{thmintro}[1]
  {\begin{thmintroinner}[Theorem~\ref{#1}]}
  {\end{thmintroinner}}

\newtheorem{conjintro}[thmintroinner]{Conjecture}

\theoremstyle{definition}

\newtheorem{defi}[teo]{Definition}

\newtheorem{ass}[teo]{Assumption}

\newtheorem{constr}[teo]{Construction}

\newtheorem{ex/}[teo]{Example}

\newtheorem{rmk/}[teo]{Remark}
\newenvironment{rmk}
  {%
   \pushQED{\qed}\begin{rmk/}}
  {\popQED\end{rmk/}}

\numberwithin{equation}{section}
\DeclareFontFamily{U}{wncy}{}{}
\DeclareFontShape{U}{wncy}{m}{n}{<->wncyr10}{}
\newcommand{\Sha}{{\!\text{\usefont{U}{wncy}{m}{n}X}}}

\DeclareMathOperator{\rig}{\mathrm{rig}}

\newcommand{\mbf}{\mathbf}
\newcommand{\Hom}{\mathrm{Hom}}
\newcommand{\Aut}{\mathrm{Aut}}
\newcommand{\Ker}{\mathrm{Ker}}

\newcommand{\frk}{\mathfrak}

\newcommand{\Q}{\mathbb{Q}}

\newcommand{\Z}{\mathbb{Z}}
\newcommand{\N}{\mathbb{N}}

\newcommand{\CA}{\mathcal{A}}

\newcommand{\DD}{\mathcal{D}}
\newcommand{\EE}{\mathcal{E}}
\newcommand{\FF}{\mathcal{F}}
\newcommand{\GG}{\mathcal{G}}
\newcommand{\HH}{\mathcal{H}}
\newcommand{\MM}{\mathcal{M}}
\newcommand{\OO}{\mathcal{O}}

\newcommand{\TT}{\mathcal{T}}
\newcommand{\CS}{\mathcal{S}}

\newcommand{\UU}{\mathcal{U}}
\newcommand{\VV}{\mathcal{V}}

\newcommand{\GL}{\mathrm{GL}}

\newcommand{\res}{\mathrm{res}}
\newcommand{\cores}{\mathrm{cores}}

\newcommand{\ord}{\mathrm{ord}}

\newcommand{\Gal}{\mathrm{Gal}}

\newcommand{\ac}{\mathrm{ac}}
\newcommand{\an}{\mathrm{an}}

\newcommand{\Frob}{\mathrm{Frob}}

\newcommand{\ur}{\mathrm{ur}}

\newcommand{\cris}{\mathrm{cris}}

\newcommand{\fs}{\mathrm{fs}}
\newcommand{\sing}{\mathrm{sing}}

\newcommand{\cyc}{\mathrm{cyc}}

\newcommand{\pr}{\mathtt{pr}}

\newcommand{\alln}{{n\geq 1}}

\newcommand{\loc}{\mathrm{loc}}
\newcommand{\tr}{\mathrm{tr}}

\newcommand{\francesco}[1]{{\color{blue}  $\clubsuit\clubsuit\clubsuit$
		Francesco: [#1]}}

\begin{document}

\title{The Heegner point ultra-Kolyvagin system}
\author{Luca Marannino}

\address{L.~Marannino
}
\email{luca.marannino@unimi.it}

\author{Francesco Zerman}
\address{F.~Zerman}
\email{francesco.zerman@gmail.com}
\date{last update: \today}

\begin{abstract}
Let $K$ be a quadratic imaginary field and let $N$ be a positive integer satisfying the Heegner hypothesis with respect to $K$. Fix an odd prime $p$ split or inert in $K$, and coprime to $N$. Under mild hypotheses, we prove one divisibility in an analytic anticyclotomic Iwasawa main conjecture for weight-two newforms $f$ of level $N$ that are non-ordinary at $p$. A key ingredient in the proof is a theory of anticyclotomic ultra-Kolyvagin systems, in the style of Sweeting and Loeffler--Zerbes.
\end{abstract}

\maketitle
\tableofcontents
\section{Introduction}
Let $\mathcal{E}/\mathbb Q$ be an elliptic curve of conductor $N$, and let $K$ be an imaginary quadratic field in which every prime dividing $N$ splits. Using the so-called Euler system of Heegner points on $\mathcal{E}$, the pioneering work of Kolyvagin showed that, if a certain Heegner point $P_K\in \mathcal{E}(K)$ has infinite order,
then $\mathcal{E}(K)$ has rank one and the Tate--Shafarevich group $\Sha(\mathcal{E},K)$ is finite (cf. \cite{Kol1988,Kol1990}). 

\medskip
Fix a rational prime $p$ of good reduction for $\mathcal{E}$ and unramified in $K$. Over the anticyclotomic $\Z_p$-extension $K^{\rm ac}/K$ (with Galois group $\Gamma^\ac$), the role of $P_K$ is played by a \emph{big} Heegner class $\mathbf c_{K}$. 

For primes $p$ of good ordinary reduction for $\mathcal{E}$, Perrin-Riou (\cite{PR1987}) formulated an anticyclotomic Iwasawa main conjecture that can be stated as an equality of characteristic ideals of two torsion $\Lambda^\ac:=\Z_p[\![\Gamma^\ac]\!]$-modules. Roughly speaking, it predicts that the behaviour of the Selmer groups of $\mathcal{E}$, as one climbs up the anticyclotomic $\Z_p$-extension, is controlled by the class $\mathbf c_{K}$. 

\medskip
Perrin-Riou's main conjecture is now a theorem in wide generality, thanks to the efforts of several mathematicians in the last four decades. We refer to \cite[Theorem A]{BCK2021}, \cite[Theorem A]{BLV2026} and \cite[Theorem E]{SweetingKoly} for instances of the validity of the main conjecture under suitable (weak) assumptions.

A decisive step towards the proof of Perrin-Riou's main conjecture appeared in \cite{How2004}, where Howard proved the so-called \emph{Euler system divisibility}. 

\medskip
The aim of this work is to develop a generalization of \emph{op.~cit.}~to the case of primes $p$ of good \emph{supersingular} reduction for $\mathcal{E}$, bypassing completely the machinery of signed classes and signed main conjectures. This generalization is already envisaged in \cite[Remark 6.4.4]{JLZ2021}, and our work is a first step in the program outlined there. 

\medskip
The key ingredient is the theory of ultra-Kolyvagin systems, initiated by Sweeting (\cite{SweetingKoly}) and developed by Loeffler--Zerbes (\cite{LZ2025}) (and more recently also by Angurel \cite{Ang2026}). This theory allows to obtain bounds for analytic Selmer groups in the sense of Pottharst (\cite{Pot2013}). For each root of the $p$-th Hecke polynomial of $\mathcal{E}$, we obtain, under suitable (rather mild) assumptions on $\mathcal{E}$, that a certain analytic Selmer group has rank one and that the analog of Howard's divisibility of (analytic) characteristic ideals holds. Here \emph{analytic} means that we work over the locally analytic distribution algebra $\mathcal D(\Gamma^{\rm ac},\Q_p)$, rather than over the usual Iwasawa algebra $\Lambda^\ac$. The construction applies both when $p$ splits in $K$ and when $p$ is inert.
The analytic setup is imposed by the lack of integrality in the wild norm relations in the Heegner-point Euler system, when $\mathcal{E}$ is supersingular at $p$.

\subsection{The analytic Euler system divisibility}
Our main result applies to any newform $f\in S_2(\Gamma_0(N))$ that is non-ordinary at $p$, in particular to the newform associated with $\mathcal{E}$ via modularity. Here we give a precise statement in this slightly more general framework.

Henceforth $E$ denotes a sufficiently large finite extension of $\mathbb Q_p$ (containing the Fourier coefficients of $f$), with valuation ring $\mathcal O$ and uniformizer $\varpi$. Let $\mathcal T=\mathcal T_p(f)(1)$ be the self-dual twist of the Deligne Galois representation of $f$ (with coefficients in $\OO$), $\mathcal V=\mathcal T\otimes_{\mathcal O}E$, and $\bar{\mathcal T}=\mathcal T/\varpi\mathcal T$. Write $-D_K$ for the discriminant of $K$. When $f$ comes from an elliptic curve $\mathcal{E}/\Q$, then $E=\Q_p$ and $\TT$ is the $p$-adic Tate module of $\mathcal{E}$.

\medskip
We assume the strong Heegner hypothesis above, $D_K\notin\{3,4\}$, and $(Np,D_K)=1$. The prime $p$ is odd, $p\nmid N$, and
$p$ does not divide the class number of $K$.
We assume that $a_p(f)\notin\OO^\times$, and that $X^2-a_p(f)X+p$ has distinct
roots in $E$ (this is always true, conjecturally). In particular, we allow $a_p(f)\ne0$.

\medskip
Write $\mathcal H^{\rm ac}=\mathcal D(\Gamma^{\rm ac},E)$ and $\mathbf V=\mathcal V\otimes_E\mathcal H^{\rm ac,\iota}$, where
$\iota$ indicates the inverse tautological action of $\Gamma^\ac$. A choice of a root $\xi$
of $X^2-a_p(f)X+p$ determines the rank-one submodule $\mathcal{D}_p^+$ (hence a triangulation) of $\mathbf D^\dagger_{\rm rig}(\mathcal V|_{G_{\Q_p}})$, the $(\varphi,\Gamma)$-module attached to $\VV$ over the Robba ring. We use this triangulation to define local conditions at each prime $\frk{p}$ of $K$ above $p$ for a suitable analytic Selmer complex for $\mathbf{V}$, constructed via the formalism introduced in \cite{Pot2013}. At primes of $K$ away from $p$, we impose the usual unramified local condition. Pottharst's work ensures that the cohomology groups $\widetilde H^i(K,\mathbf V;\Delta_\xi)$ of the resulting complex are coadmissible $\HH^\ac$-modules. For coadmissible torsion $\HH^\ac$-modules, it makes sense to define characteristic ideals, whose properties mirror those of characteristic ideals for torsion $\Lambda^\ac$-modules.

\medskip
Our main result is as follows.

\begin{thmintro}{thm: final}
\label{thmA}
Assume in addition that the residual $G_{\Q}$-representation $\bar{\mathcal T}$ is
absolutely irreducible and that some element of
$G_{\Q}$ acts on it as a non-trivial scalar. Then
the $\HH^\ac$-rank of $\widetilde{H}^2(K,\mbf{V};\Delta_\xi)$ and $\widetilde{H}^1(K,\mbf{V};\Delta_\xi)$ is one. Moreover, there exists a non-torsion analytic Heegner class $\mbf{c}_{K,\infty,\xi}\in\widetilde{H}^1(K,\mbf{V};\Delta_\xi)$ such that
\[
\mathrm{char}_{\HH^\ac}\widetilde{H}^2(K,\mbf{V};\Delta_\xi)_{\mathrm{tors}}\;\Big | \;\mathrm{char}_{\HH^\ac}\Bigg(\frac{\widetilde{H}^1(K,\mbf{V};\Delta_\xi)}{\mbf{c}_{K,\infty,\xi}\cdot\HH^\ac}\Bigg)^2.
\]
\end{thmintro}

The reader is invited to compare our result with \cite[Theorem B]{How2004}, via the following dictionary between Howard's and our notation.

\begin{center}
\begingroup
\small
\setlength{\tabcolsep}{4pt}
\renewcommand{\arraystretch}{1.25}
\begin{tabular}{@{}lll@{}}
\toprule
 & our Theorem \ref{thmA}  & Howard's Theorem~B  \\
\midrule
Coefficient algebra
 & $\mathcal H^{\mathrm{ac}}=\mathcal{D}(\Gamma^{\mathrm{ac}},E)$
 & $\Lambda=\mathbf Z_p[[\Gamma]]$ \\
Galois representation
 & $\mathbb V=\VV\otimes_E\mathcal H^{\mathrm{ac},\iota}$
 & $\mathbf T$ \\
Local condition at $p$
 & Triangulation attached to $\xi$ & Greenberg ordinary condition \\
Rank-one Selmer module
 & $\widetilde H^1(K,\mathbb V;\Delta_\xi)$
 & $H^1_{\mathcal F_\Lambda}(K,\mathbf T)$ \\
Heegner class
 & $c_{K,\infty,\xi}$ & $\kappa^{\mathrm{Hg}}_1$ \\
Submodule it generates
 & $\mathcal H^{\mathrm{ac}}c_{K,\infty,\xi}$
 & $\mathcal H=\Lambda\kappa^{\mathrm{Hg}}_1$ \\
Rank-one dual object
 & $\widetilde H^2(K,\mathbb V;\Delta_\xi)$
 & $X=H^1_{\mathcal F_\Lambda}(K,\mathbf A)^\vee$ \\
Torsion submodule
 & $\widetilde H^2(K,\mathbb V;\Delta_\xi)_{\mathrm{tors}}$
 & $X_{\Lambda\text{-}\mathrm{tors}}\sim M\oplus M$ \\
\bottomrule
\end{tabular}
\endgroup
\end{center}

\bigskip
In the table, $(-)^\vee$ denotes the Pontryagin dual and $\sim$ denotes pseudo-isomorphism (of $\Lambda$-modules).

\medskip
The square in the statement of Theorem \ref{thmA} corresponds to the two copies of $M$ in Howard's Theorem~B. Indeed, parts~(b) and~(c) of \cite[Theorem B]{How2004} give
\[
  \operatorname{char}_{\Lambda}(X_{\Lambda\text{-}\mathrm{tors}})
  =\operatorname{char}_{\Lambda}(M)^2
  \;\mid\;
  \operatorname{char}_{\Lambda}\!\left(
    H^1_{\mathcal F_\Lambda}(K,\mathbf T)/\mathcal H
  \right)^2 .
\]

As already mentioned, the divisibility proven by Howard has been upgraded to the equality conjectured by Perrin-Riou in several cases. We are thus led to conjecture the following equality of characteristic ideals.

\begin{conjintro}
\label{conjB}
In the setting and with the notation of Theorem \ref{thmA}, we have
\[
\mathrm{char}_{\HH^\ac}\widetilde{H}^2(K,\mbf{V};\Delta_\xi)_{\mathrm{tors}}\;= \;\mathrm{char}_{\HH^\ac}\Bigg(\frac{\widetilde{H}^1(K,\mbf{V};\Delta_\xi)}{\mbf{c}_{K,\infty,\xi}\cdot\HH^\ac}\Bigg)^2.
\]
\end{conjintro}

\subsection{Proof structure}
\label{subsec: proofstruct}
The structure of the proof of Theorem \ref{thmA} follows the same steps as the proof of \cite[Theorem B]{How2004}:
\begin{enumerate}[(i)]
    \item construct an (analytic) anticyclotomic Euler system (cf. Definition \ref{defi: anES}) via Heegner points/classes;
    \item implement a version of Kolyvagin's method to obtain Selmer bounds for all twists $\TT\otimes\chi^{-1}$ of $\TT$ by continuous $\bar{\Q}_p$-valued characters of $\Gamma^\ac$ (except possibly for a discrete set of $\chi$'s in the \emph{anticyclotomic weight space} $W^\ac=\mathrm{Spf}(\Lambda^\ac)^{\rig}$);
    \item translate the bounds obtained in (ii) into the rank one statement for the $H^1$ and $H^2$ groups of the relevant analytic Selmer complex and the divisibility of characteristic ideals.
\end{enumerate}

Step (i) is carried out in Section \ref{section: applications} and is rather standard. Step (iii) is achieved in Section \ref{section: anES}. See in particular Theorem \ref{thm: Iwasawadiv}, whose proof can be viewed as the analytic counterpart of the proof of \cite[Theorem 2.2.10]{How2004} and also as an anticyclotomic transposition of the strategy developed in \cite[\S 7 and \S 8]{LZ2025} to obtain similar results in the context of cyclotomic Euler systems.

\medskip
We believe that the main contribution of this work lies in carrying out Step (ii), via the theory of ultra-Kolyvagin systems. 

\subsection{Anticyclotomic ultra-Kolyvagin systems}
In this section, write $T=\TT(\chi^{-1})$, where $\chi:\Gamma^\ac\to E^\times$ is a continuous character. Starting from the Heegner-point Euler system classes, the classical machinery of Kolyvagin's derivatives produces classes $\kappa_{m,k}\in H^1(K, T/\varpi^k T)$, where $m$ is a squarefree integer whose factors are so-called $k$-Kolyvagin primes, i.e., they are inert in $K$ and satisfy a suitable condition depending on $k$. A fixed Kolyvagin prime $\ell$ does not satisfy these conditions for $k$ arbitrarily large. Following Sweeting's insight (\cite{SweetingKoly}), we fix a nonprincipal ultrafilter on the set of positive integers, and introduce ultraprimes, namely equivalence classes of sequences $(\ell_n)_\alln$. Two sequences define the same ultraprime if the set of indices where the two sequences coincide lies in the ultrafilter. The theory of ultraprimes and patched cohomology groups is reviewed in Section \ref{section: ultrabasics}.

\medskip
It is thus possible to define \emph{Kolyvagin ultraprimes} as those ultraprimes represented by a sequence $(\ell_n)_\alln$ such that, for every fixed $k$, the set of $n$'s such that $\ell_n$ is a $k$-Kolyvagin ultraprime is large, in the sense that it belongs to the fixed ultrafilter. We replace Kolyvagin primes with Kolyvagin ultraprimes in Kolyvagin's method, and show that the classical Kolyvagin classes $\kappa_{m,k}$ can be patched into ultra-Kolyvagin classes $\varkappa_{\mbf{r}}$, living in patched Selmer groups for $T$ (and not for $T/\varpi^kT$). Here $\mbf{r}$ denotes a finite set of pairwise distinct Kolyvagin ultraprimes.

\medskip
This process leads to a theory of anticyclotomic ultra-Kolyvagin systems, developed in Section \ref{section: ultrakolymethod}, and culminating in the following.

\begin{thmintro}{Kolyclassicalbound}
\label{thmC}
Let $T$ be as above, and write $A=(T\otimes_{\mathcal O}E)/T$. Let
$(T,\mathcal F,\mathbb{B}')$ be an ultra-Selmer triple (in the sense of Definition \ref{defi: ultraSelmertriple}) satisfying Assumption \ref{assT}. Suppose that $\mathbb B'$ is cofinite in the set of all Kolyvagin ultraprimes for $T$ and that there exists an ultra-Kolyvagin system $\{\varkappa_\mbf{r}\}$ for $(T,\mathcal F,\mathbb{B}')$. Then, for any $\mbf{r}_0$ with $\varkappa_{\mbf{r}_0}\ne0$, $H^1_{\mathcal F(\mbf{r}_0)}(K,T)$ is free of rank one over $\OO$, and there exists a finite-length
$\OO$-module $M(\mbf{r}_0)$ such that
\[
 H^1_{\mathcal F(\mbf{r}_0)}(K,A)
     \cong E/\mathcal O\oplus M(\mbf{r}_0)\oplus M(\mbf{r}_0)
\]
\[
\mathrm{length}_{\mathcal O}M(\mbf{r}_0)
 \leq \mathrm{length}_{\mathcal O}(H^1_{\mathcal F(\mbf{r}_0)}(K,T)/\langle \varkappa_{\mbf{r}_0}\rangle) .
\]
 
\end{thmintro}
Let us elaborate briefly on the statement of Theorem \ref{thmC}. An ultra-Selmer triple is the datum of $T$, together with a set $\mathbb{B}'$ of Kolyvagin ultraprimes and a so-called ultra-Selmer structure $\FF$ on $H^1(K,T)$, i.e., a generalization of the notion of Selmer structure to the case of patched Selmer groups. Assumption \ref{assT} is the transposition of conditions H.0)-H.5) in \cite[\S 1.3]{How2004} to the ultra-setting. Ultra-Kolyvagin classes are indexed by finite subsets $\mbf{r}$ of $\mathbb{B}'$ of pairwise distinct Kolyvagin ultraprimes, and the patched Selmer group $H^1_{\FF(\mbf{r})}(K,T)$ is defined imposing Selmer conditions described by $\FF$ away from $\mbf{r}$, and the analog of the so-called transverse condition at ultraprimes $q\in\mbf{r}$.

\medskip
Assume that $\FF$ comes from a classical Selmer structure and write $\mbf{r}=\mbf{1}$ when $\mbf{r}$ is the empty set. Then $H^1_\FF(K,T)=H^1_{\FF(\mbf{1})}(K,T)$ is a classical Selmer group. Moreover, under the hypothesis of Theorem \ref{thmC}, if $\varkappa_{\mbf{1}}\neq 0$, we obtain the precise analog of \cite[Theorem 1.6.1]{How2004}.

\medskip
In fact, Theorem \ref{thmC} holds for more general rank two, conjugate self-dual, $G_K$-representations, and generalizes to the case of so-called \emph{modified} ultra-Kolyvagin systems, with a weaker hypothesis on the set $\mathbb{B}'$ of Kolyvagin ultraprimes. We refer to Theorem \ref{mod-Kolyclassicalbound} for the precise general statement.

\medskip
Section \ref{section: fromEStoKS} shows how to convert a Heegner-style Euler system for $(T,\FF)$ into a (modified) ultra-Kolyvagin system for $(T,\FF,\mathbb{B}')$, and can be viewed as the ultra-analog of \cite{MZ2026}.

\medskip
The main advantage of ultra-Kolyvagin classes, compared with usual Kolyvagin classes, is that local conditions satisfied by the Euler system classes are more easily transferred to ultra-Kolyvagin classes. As already observed in \cite{LZ2025}, this is particularly relevant when the local conditions imposed at primes above $p$ are not of Greenberg style, but rather of Pottharst style (i.e., they come from non-\'{e}tale sub-$(\varphi,\Gamma)$-modules), cf. Proposition \ref{prop: loccondatp}. 

\medskip
In fact, even at primes where $\TT$ is ramified (the primes of $K$ dividing $N$, in our case), the fact that $\TT$ is pure of weight $-1$ implies that, for all but finitely many $\chi$'s, the ultra-Kolyvagin classes satisfy the Bloch--Kato local condition at these primes, without any hypothesis on the $p$-part of the Tamagawa numbers of $\TT$ and without requiring the surjectivity of the residual representation $\bar{\TT}$ (cf.~Proposition \ref{prop: pure-1}). Assumptions of this kind, together with an amount of nontrivial work, are typically needed to show that classical Kolyvagin derivative classes (constructed modulo $\varpi^k$) satisfy the correct local condition at bad primes. The ultra-Kolyvagin method completely removes this difficulty.

\subsection{Signed main conjectures \emph{vs} analytic main conjectures}
As already mentioned, a fruitful method to study the $p$-supersingular case consists in studying integral, signed Heegner point main conjectures. A non-exhaustive list of recent contributions on the subject includes works by Castella--Wan \cite{CW2024}, Burungale--B\"uy\"ukboduk--Lei \cite{BBL2026}, and the already cited \cite{BLV2026}. We recall that the main difference between this approach and ours lies in the choice of the local conditions at $p$. Signed classes have bounded Iwasawa coefficients and satisfy signed local conditions, typically expressed in terms of signed Coleman maps.

\medskip
In our \emph{analytic} approach, we fix a root $\xi$ of the Hecke polynomial $X^2-a_p(f)X+p$ and use it to regularize the Heegner classes. The resulting classes are compatible under corestriction at every layer of the corresponding anticyclotomic $\Z_p$-tower, but this compatibility comes at the cost of denominators. We are thus forced to work over the distribution algebra $\mathcal H^{\mathrm{ac}}$ to interpolate the regularized classes. The choice of $\xi$ also determines the local conditions satisfied by the regularized classes and entering the definition of the analytic Selmer complexes.

\subsection{Expected generalizations}
Since Steps (ii) and (iii) described in \S \ref{subsec: proofstruct} above are carried out regardless of the fact that the representation $\TT$ comes from $f\in S_2(\Gamma_0(N))$, we expect analogs of Theorem \ref{thmA} to hold in more general settings.

\medskip
In particular, one should be able to obtain the same conclusions of Theorem \ref{thmA} when $\TT=\TT_p(f)(k/2)$, where $f\in S_k(\Gamma_0(N))$ is a newform of even weight $k>2$ that is non-ordinary at $p$, with $N$ satisfying the (strong) Heegner hypothesis with respect to $K$. In this case, families of Heegner classes are replaced by generalized Heegner classes, whose $p$-adic interpolation has already been studied in \cite{JLZ2021}. The only difference we expect between the $k=2$ case and the higher-weight case is the fact that, at least when $p$ is inert in $K$, one would be obliged to postulate that the analogue of $\mbf{c}_{K,\infty,\xi}$ is non-torsion, since one cannot rely on the non-vanishing results of Cornut (\cite{Cor2002}) and Cornut--Vatsal (\cite{CV2007}). We intend to discuss the details of the higher-weight case in a separate note.

\medskip
Let us also observe that other (rather standard) ways of generalizing Theorem \ref{thmA} can consist in
\begin{enumerate}[(i)]
    \item relaxing the strong Heegner hypothesis on $N$ and working with (generalized) Heegner points on suitable Shimura curves;
    \item improving slightly the machinery to replace $\TT$ by $\TT(\eta)$, with $\eta$ a finite order anticyclotomic character of $K$ (possibly with some restrictions on its conductor). 
\end{enumerate}

\medskip
The experienced reader has noticed that we chose not to introduce $p$-adic $L$-functions in this article. Nevertheless, let us include here a couple of remarks.

When $p$ splits in $K$, the base class $\mbf{c}_{K,\infty,\xi}$ is related to a BDP-type $p$-adic $L$-function via a Perrin-Riou regulator map (cf.~for instance \cite[Theorem B]{JLZ2021}). One can thus envisage a version of Conjecture \ref{conjB} \emph{with $p$-adic $L$-functions}, namely an analytic counterpart of \cite[Conjecture 1.3]{BCK2021}

When $p$ is inert, the situation is less understood. One expects a relation between $\mbf{c}_{K,\infty,\xi}$ and the BDP-type $p$-adic $L$-function constructed by Andreatta--Iovita in \cite{AI2024}, but a suitable theory of Perrin-Riou regulators is not yet available.

\subsection*{AI disclosure}
This project started at the beginning of 2026, and most of its content was developed by the authors without the help of LLMs. We used an AI tool (ChatGPT-6.2 Astra) to generate reports on drafts of this manuscript, and implemented corrections and clarifications accordingly, always based on our mathematical understanding. The interaction with artificial intelligence led to the improvement of some technical results, in particular in Section \ref{section: fromEStoKS}. For example, some suggestions on Proposition \ref{prop: infinitegoodKoly} and Lemma \ref{lemma: biggishimage} allowed us to minimize the \emph{big image} assumptions. 

The manuscript was entirely written by the authors, who are responsible for all mistakes and inaccuracies. The only part of the \LaTeX~code written directly by ChatGPT-6.2 Astra is the code for the table appearing in the Introduction.
\subsection*{Acknowledgements}
We are grateful to Naomi Sweeting, David Loeffler, and Sarah Zerbes for introducing the beautiful theory of ultraprimes, patched Selmer groups, and ultra-Kolyvagin systems. We thank Fabrizio Andreatta, Joaquín Rodrigues Jacinto, and the other organizers of the events within the special semester on \emph{p-adic Kudla program and p-adic automorphic forms} at CIRM, Marseille. Among other things, these research schools and conferences provided an opportunity for us to work together on this project.

\medskip
L.M.~was funded by the Simons Collaboration on Perfection in Algebra, Geometry and Topology as a postdoctoral researcher at CNRS during the first phase of the project. He is currently funded by the Progetto di Eccellenza U-GOV DECC23\_012\_AC as a postdoctoral researcher at Università degli Studi di Milano. F.Z.~was supported by the ERC Consolidator Grant \textit{ShimBSD: Shimura varieties and the BSD conjecture} as a postdoctoral researcher at Unidistance Suisse.

\section{Ultraprimes and patched cohomology}
\label{section: ultrabasics}
\subsection{Ultrafilters and ultraprimes}
\begin{defi}
\label{defi-ultrafilter}
An \textit{ultrafilter} on a set $X$ is a family of subsets $\UU\subset\mathcal{P}(X)$ such that:
\begin{enumerate}[(i)]
    \item if $A\in\UU$ and $A\subseteq B$, then $B\in\mathcal{U}$;
\item if $A, B\in\UU$ then $A\cap B\in\UU$;
\item if $A\in\mathcal{P}(X)$, then $A\in\UU$ if and only if $X\backslash A\notin\UU$. 
\end{enumerate}
If $\UU$ is an ultrafilter on $X$ and $\FF$ is a property whose validity is indexed by the set $X$, we say that $\FF$ holds for $\UU$-many $x\in X$ if the set $\{x\in X\mid \text{$\FF$ holds for $x$}\}\in\UU$.
\end{defi}

\begin{rmk}
\label{rmk-finite partition}
Note that property (iii) in Definition \ref{defi-ultrafilter} above generalises immediately to finite partitions of $X$, i.e., if one writes $X=A_1\sqcup A_2\sqcup\dots\sqcup A_r$, then exactly one of the $A_i$'s lies in $\UU$.
\end{rmk}

\begin{defi}
Let $\mathcal{M}=\{M_x\}_{x\in X}$ be a family of sets indexed by a set $X$ and let $\UU$ be an ultrafilter on $X$. We define the \textit{ultraproduct}
\[
\UU(\mathcal{M}):=\Big(\prod_{x\in X}M_x\Big)\big/\sim
\]
where $\sim$ is the equivalence relation defined by $(a_x)_{x\in X}\sim(b_x)_{x\in X}$ if $a_x=b_x$ for $\UU$-many $x\in X$. We write elements of $\UU(\mathcal{M})$ as $a=[a_x]_{x\in X}$.

If $\mathcal{M}$ is a constant family (i.e., $M_x=M$ for a single object in the appropriate ambient category), we write $\UU(\mathcal{M})=\UU(M)$.
\end{defi}

If $\mathcal{M}=\{M_x\}_{x\in X}$ is a family of topological spaces, we endow $\UU(\mathcal{M})$ with the topology induced by the box topology on $\prod_{x\in X}M_x$. For a discussion on why this topology behaves in a better way than the product topology in this setting, see Remark \ref{rk:diagonal-map} and \cite{BANKSTON_1977_Ultraproducts}. 

If $\mathcal{M}=\{M_x\}_{x\in X}$ is a family of (topological) groups, modules or rings, then the set $\UU(\mathcal{M})$ is naturally a (topological) group, module or ring, respectively. If $\mathcal{N}=\{N_x\}_{x\in X}$ is another family of elements in the same category, a family of morphisms $f_x\colon M_x\to N_x$ for all $x\in X$ naturally induces a morphism $f_\UU : \UU(\mathcal{M})\to \UU(\mathcal{N})$. Moreover, if $f_x$ is injective (resp., surjective) for $\UU$-many $x\in X$, then $f_\UU$ is injective (resp., surjective); see \cite[Proposition 2.1.4]{SweetingKoly}.

We now fix a non-principal ultrafilter $\UU$ on the set $\N^*=\{1,2,\dots\}$ of positive natural numbers. Here non-principal means that $\UU$ is not of the form $\UU_n:=\{A\in\mathcal{P}(\N^*)\mid n\in A\}$ for some $\alln$. The existence of non-principal ultrafilters is granted by the axiom of choice.

\begin{rmk}
Observe that such a non-principal ultrafilter $\UU$ will automatically contain all cofinite subsets of $\N^*$. If this was not the case, by (iii) in Definition \ref{defi-ultrafilter} there would be a finite subset $S\subset\N^*$ such that $S\in\UU$. In this case, it follows immediately (using Remark \ref{rmk-finite partition}) that there exists a unique $n\in S$ such that $\UU=\UU_n$ is the principal ultrafilter generated by $n$.
\end{rmk}

\begin{lemma}
\label{lemma: ultradiagonal}
Let $\mathcal{M}=\{M_n\}_{\alln}$ be a constant family with $M_n=M$. 
\begin{enumerate}[(i)]
\item If $M$ is a finite set (resp., group, module, ring) endowed with the discrete topology, then the diagonal map $d:M\to\UU(M)$ is a homeomorphism (resp., isomorphism).
\item If $M$ is a profinite set (group, module, ring), then the diagonal map $d:M\to\UU(M)$ is injective (but not necessarily continuous) and admits a canonical continuous left inverse $r:\UU(M)\to M$ in the corresponding category.
\end{enumerate}
\begin{proof}
The statement in (i) is left as an easy exercise for the reader. For (ii), assume that $M=\varprojlim_{i\in I} M_i$ is profinite (with $I$ a directed poset and $M_i$ finite discrete for all $i\in I$). Then for each $i\in I$ we get continuous morphisms $\UU(M)\to\UU(M_i)=M_i$ (induced by the projections $M\to M_i$), satisfying the obvious diagram compatibilities. By the universal property of inverse limits, we obtain a unique continuous morphism $r:\UU(M)\to M$ which, by uniqueness, must satisfy $r\circ d=\mathrm{id}_M$.
\end{proof}
\end{lemma}

\begin{rmk}\label{rk:diagonal-map}
If we endowed $\UU(\mathcal{M})$ with the topology induced by the product topology on $\prod_{n\in\N}M_n$ instead of the box topology, when $\mathcal{M}=\{M_n\}_{\alln}$ is the constant family with $M_n=M$ finite and discrete the topology on $\UU(M)$ would be the trivial one and the diagonal map would not necessarily have been an open map.

In general for $M$ profinite the diagonal $M\to\UU(M)$ is neither an isomorphism nor continuous. For instance, pick $M=\Z_p$. Then it is easy to see that the element $[p^{n}]_{\alln}\in\UU(\Z_p)$ satisfies $r([p^n]_{\alln})=0$, but $[p^{n}]\neq 0$ in $\UU(\Z_p)$. Moreover, the preimage via $d$ of the open set $[p^n\Z_p]_{\alln}$ is the singleton $\{0\}$.
\end{rmk}

Let us fix an algebraic closure $\bar{\Q}$ of $\Q$, so that all number fields will be viewed inside $\bar{\Q}$. Given a number field $L$, let $\mathcal{P}_L$ denote the set of (finite) primes of $L$ and let $G_L$ denote the absolute Galois group of $L$.

\begin{defi}
A \emph{$\UU$-ultraprime} of $L$ is an element $q\in\UU(\mathcal{P}_L)=\UU(\{\mathcal{P}_L\}_{\alln})$. We say that $q$ is a \emph{constant} $\UU$-ultraprime if $q=[\frk{q}]_{\alln}$ for some $\frk{q}\in\mathcal{P}_L$ and non-constant otherwise.
\end{defi}

Since $\UU$ is fixed, in what follows we will simply write \emph{ultraprime} to mean $\UU$-ultraprime.

\begin{defi}
Given an ultraprime $q=[\frk{q}_n]_{\alln}\in\UU(\mathcal{P}_L)$ and an algebraic extension $L\subseteq E\subseteq\bar{\Q}$, we say that $q$ is \emph{unramified} in $E$ if, for every finite subextension $L\subseteq_f F\subseteq E$, $\frk{q}_n$ is unramified in $F$ for $\UU$-many $\alln$.
\end{defi}

\begin{rmk}
It is an easy exercise to see that the above definition does not depend on the choice of representative for the ultraprime $q$.
\end{rmk}

\begin{lemma}
Let $q$ be a non-constant ultraprime of $L$. Then $q$ is unramified in every algebraic extension $E$ of $L$ (inside $\bar{\Q}$).
\begin{proof}
We proceed by contradiction and assume that $q$ is not unramified in some algebraic extension $E$ of $L$, i.e., there exists a finite extension $F$ of $L$ such that 
\[
\{\alln\mid \frk{q}_n\text{ ramifies in $F$}\}\in\UU.
\]
Since only finitely many primes of $L$ ramify in $F$, it is easy to see (using Remark \ref{rmk-finite partition}) that there is a unique $\frk{q}\in\mathcal{P}_L$ such that $\frk{q}=\frk{q}_n$ for $\UU$-many $\alln$, i.e., $q$ is constant. 
\end{proof}
\end{lemma}

In what follows, we fix for every prime $\frk{q}\in\mathcal{P}_L$ an algebraic closure $\bar{L}_\frk{q}$ of the completion $L_\frk{q}$ of $L$ at $\frk{q}$ and an embedding $\iota_\frk{q}:\bar{\Q}\hookrightarrow\bar{L}_\frk{q}$.

\begin{lemma}
\label{lemma: ultrafrobq}
Let $q=[\frk{q}_n]_{\alln}$ be a non-constant ultraprime. Then there exists a unique element $\Frob_q\in G_L$ (depending on the choice of the embeddings $\{\iota_\frk{q}\}_{\frk{q}\in\mathcal{P}_L}$) such that, for every finite Galois extension $F$ of $L$ (inside $\bar{\Q}$), the image of $\Frob_q$ in $\Gal(F/L)$ is the arithmetic Frobenius at $\frk{q}_n$ for $\UU$-many $n$'s.
\begin{proof}
Fix any $F$ as in the statement. Then, since $q$ is non-constant, we know that $\frk{q}_n$ is unramified in $F$ for $\UU$-many $n$'s. Moreover, since $\Gal(F/L)$ is a finite group, there exists a unique element $g_F\in\Gal(F/L)$ such that $g_F$ is the arithmetic Frobenius at $\frk{q}_n$ (depending on the choice of $\iota_{\frk{q}_n}$) for $\UU$-many $n$'s. By this uniqueness property, the collection $\{g_F\}_F$ defines an element $\Frob_q\in G_L=\varprojlim_F\Gal(F/L)$ satisfying the requirements.
\end{proof}
\end{lemma}

\begin{defi}
We call the element $\Frob_q$ of Lemma \ref{lemma: ultrafrobq} above the \emph{(arithmetic) Frobenius} at $q$ (for the given choice of embeddings $\{\iota_\frk{q}\}_{\frk{q}\in\mathcal{P}_L}$).
\end{defi}

\begin{lemma}[Ultra-Chebotarev density]
\label{lemma: ultrachebo}
For any $\tau\in G_L$, there exist infinitely many (non-constant) ultraprimes $q$ such that $\Frob_q$ is conjugate to $\tau$.
\begin{proof}
See \cite[Lemma 5.4]{LZ2025}.
\end{proof}
\end{lemma}

\begin{rmk}
Note that, taking $\tau=1_L\in G_L$ in Lemma \ref{lemma: ultrachebo}, we can find infinitely many ultraprimes such that $\Frob_q=1_L$, showing that indeed $\Frob_q$ can be an element of finite order in $G_L$ for $q$ a non-constant ultraprime. 
\end{rmk}

Given a non-constant ultraprime $q$ of $L$, we would like to have a \emph{natural} definition of the decomposition subgroup $G_q=G_{L,q}$ of $G_L$ at $q$, with respect to our fixed choice of embeddings $\iota_\frk{q}$ done above. 

\medskip
We suggest the following definition for what should be the \emph{unramified quotient} of a hypothetical $G_q$.

\begin{defi}
\label{defi: ultradecompq}
Let $q=[\frk{q}_n]_{\alln}\in\UU(\mathcal{P}_L)$ be an ultraprime of $L$. We define the unramified decomposition group $G^{\ur}_q$ at $q$ as a copy of $\hat{\Z}$ topologically generated by $\Frob_q$. We also let $\tilde{G}_q$ be the image of the following composition:
\[
\begin{tikzcd}
& \UU\big(\{\Gal(\bar{L}_\frk{q_n}/L_{\frk{q}_n})\}_{\alln}\big)\arrow[r,hook, "\iota"] &\UU(G_L)\arrow[r,"r"] &G_L
\end{tikzcd},
\]
where $\iota$ is induced by the inclusions $\Gal(\bar{L}_\frk{q_n}/L_{\frk{q}_n})\hookrightarrow G_L$ for every $\alln$ and the map $r$ is the retraction coming from Lemma \ref{lemma: ultradiagonal}. We give $\tilde{G}_q$ the subspace topology coming from the profinite topology on $G_L$.
\end{defi}

\begin{rmk}
We leave it as an exercise to the reader to check that if $q$ is a constant ultraprime corresponding to $\frk{q}\in\mathcal{P}_L$, the group $\tilde{G}_q$ in Definition \ref{defi: ultradecompq} is the usual decomposition group at $\frk{q}$ (for the given choice of embedding $\iota_\frk{q}$) and $G^{\ur}_q$ can be identified as its quotient by the inertia subgroup at $\frk{q}$.
\end{rmk}

\begin{prop}
Let $q=[\frk{q}_n]_{\alln}\in\UU(\mathcal{P}_L)$ be a non-constant ultraprime. Then $\tilde{G}_q$ is the closure of $\langle\Frob_q\rangle$ inside $G_L$.
\begin{proof}
We give the proof assuming that $\Frob_q$ has infinite order in $G_L$. The case in which $\Frob_q$ has finite order can be dealt with in the same way.

Let $g=[g_n]_{\alln}\in\UU\big(\{\Gal(\bar{L}_\frk{q_n}/L_{\frk{q}_n})\}_{\alln}\big)$. For $\alln$, we let $m_n\in\hat{\Z}$ be defined by the property that $g_n\equiv \Frob_{\frk{q}_n}^{m_n}$ modulo inertia (with $\Frob_{\frk{q}_n}$ the arithmetic Frobenius at $\frk{q}_n$ chosen according to the embedding $\iota_{\frk{q}_n}$). It is easy to check that the retraction $r$ takes as input $[h_n]_{\alln}\in\UU(G_L)$ and sends it to the element of $G_L$ defined by the collection $\{h_F\}_F\in\varprojlim_F\Gal(F/L)=G_L$ (for $F$ running over the finite Galois extensions of $L$ inside $\bar{\Q}$), where $h_F$ is the unique element of $\Gal(F/L)$ such that $h_n|_F=h_F$ for $\UU$-many $n$'s. 

Since $q$ is non-constant, we can use again the fact that $F$ is unramified at $\frk{q}_n$ for $\UU$-many $n$'s to deduce that $r\circ\iota([g_n]_{\alln})$ corresponds to $\{g_F\}_F$, where $g_F=g_n|_F=\Frob_{\frk{q}_n}^{m_n}|_F$ for $\UU$-many $n$'s. 

Let $\Frob_{q,F}$ denote the image of $\Frob_q$ in $\Gal(F/L)$ and let $a_F$ denote its order as element of $\Gal(F/L)$. It must hold that $g_F=\Frob_{q,F}^{m_F}$ for a unique $m_F\in\Z/a_F\Z$. Since the $g_F$'s are compatible by design, we see that the $m_F$'s must be compatible as well and define a unique element $m\in\varprojlim_F \Z/a_F \Z$. This shows that $r\circ\iota (g)=\Frob_q^m$, i.e., that $r\circ\iota(g)\in\overline{\langle\Frob_q\rangle}$. 

For the reverse inclusion, consider the natural quotient map $\hat{\Z}\twoheadrightarrow\overline{\langle\Frob_q\rangle}$ sending $1$ to $\Frob_q$. For $m\in\hat{\Z}$, it makes sense to consider $g_n=\Frob_{\frk{q}_n}^m\in \Gal(\bar{L}_\frk{q_n}/L_{\frk{q}_n})$, and it is clear that $g=[g_n]_\alln\in \UU\big(\{\Gal(\bar{L}_\frk{q_n}/L_{\frk{q}_n})\}_{\alln}\big)$ maps to $\Frob_q^m$ under $r\circ\iota$.
\end{proof}
\end{prop}

For $q$ a non-constant ultraprime, we can thus fix a canonical map $G^{\ur}_q\to G_L$ (that factors through $\tilde{G}_q$).

\begin{rmk}
\label{rmk: fakedecomposition}
In the preprints \cite{SweetingKoly} and \cite{LZ2025}, the authors define, for a non-constant ultraprime $q\in\UU(\mathcal{P}_L)$, a decomposition group at $q$ given by $G_q:=\hat{\Z}(1)\rtimes G^{\ur}_q$ with $\Frob_q$ acting by conjugation on the first factor (the inertia subgroup) by the cyclotomic character. Then they obtain \emph{canonical} maps $G_q\twoheadrightarrow G^{\ur}_q\to G_L$ taking the quotient by $\hat{\Z}(1)$. This has some advantages for the development of the theory, but looks a bit artificial to us.
\end{rmk}

\subsection{Ultraprimes and Galois cohomology}
\label{subsec: ultra Galois}
Let $M$ be a finite (discrete) $G_L$-module. Recall that, for $\frk{q}\in\mathcal{P}_L$, one defines the unramified cohomology subgroup of $H^1(L_\frk{q}, M)$ as 
\[
H^1_{\ur}(L_\frk{q},M):=\Ker\big(H^1(L_\frk{q}, M)\to H^1(I_\frk{q},M)\big)
\]
where $I_\frk{q}\subset G_\frk{q}=\Gal(\bar{L}_\frk{q}/L_\frk{q})$ denotes the inertia subgroup at $\frk{q}$ and the arrow is the obvious restriction.

If the $G_L$-action on $M$ is unramified at $\frk{q}$, we also denote the unramified cohomology subgroup by $H^1_f(L_\frk{q}, M)$, and we deduce an identification 
\begin{equation}
\label{eq: unrcoh}    H^1_{f}(L_\frk{q},M)\cong H^1(\Frob_\frk{q}^{\hat{\Z}}, M).
\end{equation}

\begin{defi}
Let $M$ be a finite (discrete) $G_L$-module and $q=[\frk{q}_n]_{\alln}\in\UU(\mathcal{P}_L)$ be an ultraprime. We define
\[
H^i(L_q, M):=\UU\big(\{H^i(L_{\frk{q}_n}, M)\}_\alln\big),\qquad H^i(I_q,M):=\UU\big(\{H^i(I_{\frk{q}_n}, M)\}_\alln\big).
\]
If $q$ is non-constant or $q$ is constant with $M$ unramified at $q$, we define
\[
H^1_f(L_q,M):=\Ker\big(H^1(L_q, M)\to H^1(I_q,M) \big)
\]
and 
\[
H^1_\sing(L_q,M):=\frac{H^1(L_q,M)}{H^1_f(L_q,M)}.
\]
\end{defi}

If $q$ is a constant ultraprime, the above definitions recover the usual ones (except the definition of $H^i(I_q,M)$, since the cohomology groups $H^i(I_{\frk{q}},M)$ can be infinite for $\frk{q}\in\mathcal{P}_L$, even if $M$ is finite).

\begin{lemma}
\label{lemma: ultraunramified}
Let $M$ be a finite $G_L$-module and let $q=[\frk{q}_n]_\alln\in\UU(\mathcal{P}_L)$ be a non-constant ultraprime. Then there is a canonical isomorphism 
\[
H^1_{f}(L_q,M)\cong H^1(G_q^{\ur},M).
\]
\begin{proof}
The action of $G_L$ on $M$ factors through $\Gal(F/L)$ for $F$ a finite Galois extension of $L$. By construction, $\Frob_q|_F=\Frob_{\frk{q}_n}|_F$ for $\UU$-many $n$'s. Since $M$ is only ramified at the primes that ramify in $F$, it is unramified at $\frk{q}_n$ for $\UU$-many $n$'s. Hence, for $\UU$-many $n$'s, the abstract (but still canonical) identification of $G_{\frk{q}_n}/I_{\frk{q}_n}$ and $G_q^{\ur}$ sending $\Frob_{\frk{q}_n}$ to $\Frob_q$ is compatible with the way the two groups act on $M$ and gives rise to the required isomorphism, after invoking \eqref{eq: unrcoh} and Lemma \ref{lemma: ultradiagonal}.
\end{proof}
\end{lemma}

\begin{rmk}
As a follow-up to Remark \ref{rmk: fakedecomposition}, we note that in the same framework as in the Lemma above, \cite[Proposition 2.3.2]{SweetingKoly} shows that $H^i(G_q,M)$ is \emph{canonically} isomorphic to $H^i(L_{\frk{q}_n},M)$ for $\UU$-many $n$'s for $i=0,1,2$, hence that $H^i(L_q,M)$ (with our definition) is canonically identified with $H^i(G_q,M)$. In particular, these cohomology groups are finite groups when $M$ is finite. The proof is similar to that of our Lemma \ref{lemma: ultraunramified} above, with the caveat that one has to implicitly fix abstract isomorphisms between Sweeting's $G_q$ and the so-called tame decomposition group at $\frk{q}_n$ (i.e., the quotient of $G_{\frk{q}_n}$ by the wild inertia subgroup).
\end{rmk}

Now let $S=\{q^{(1)},\dots,q^{(r)}\}$ be a finite set of ultraprimes, say $q^{(j)}=[\frk{q}^{(j)}_n]_\alln$ for $j=1,\dots, r$. Write $S_n=\{\frk{q}^{(1)}_n,\dots \frk{q}^{(r)}_n\}$ for $\alln$ and let $G_{L,S_n}:=\Gal(L^{S_n}/L)$, where $L^{S_n}$ is the maximal extension of $L$ unramified outside $S_n$.

\begin{rmk}
Theoretically, we should be more careful and allow $S$ to be the union of a finite set of ultraprimes and a finite set of archimedean places of $L$. In this work we will be exclusively concerned with totally imaginary number fields (where ramification at archimedean places does not play any role), so we leave to the reader the task of including archimedean places in the following discussion, if needed. Alternatively, one can assume directly that $L$ is totally imaginary in what follows.
\end{rmk}

\begin{defi}
\label{def: patched coh}
We say that a $G_L$-module $M$ is unramified outside $S$ if it is unramified outside $S\cap\mathcal{P}_L$ (i.e., outside the primes corresponding to constant ultraprimes in $S$). 

If $M$ is a finite $G_L$-module unramified outside $S$, we define the \textit{patched cohomology groups}
\[
H^i(L^S/L,M):=\UU\big(\{H^i(G_{L,S_n},M)\}_\alln\big).
\]
\end{defi}

\begin{rmk}
\label{rmk: patchedproperties}
In the previous definition, it may happen that $M$ is ramified at a prime of $S_n$. However, the set of $n$'s for which this happens is not in $\UU$, so we can still make sense of the ultraproduct defining $H^i(L^S/L,M)$ in a canonical way. This abuse of notation will be repeatedly used in similar contexts without further remarks. 

Moreover, it is easy to check that the above definition does not depend on the representatives of the $q^{(j)}$'s, that the patched cohomology groups are functorial in $M$ and that, if $S'\subseteq S$ and $M$ is unramified outside $S'$, there is a natural map $\mathrm{inf}^{S'}_S\colon H^i(L^{S'}/L,M)\to H^i(L^{S}/L,M)$. When $M$ is finite, this map is induced by a sequence of inflation maps. Moreover, these patched cohomology groups are finite and discrete for all $i$. See \cite[Proposition 2.4.4 and Lemma 2.4.5]{SweetingKoly} for these facts.
\end{rmk}

\begin{lemma}
\label{lemma: locatq}
Let $M$ be a finite $G_L$-module unramified outside $S$ and let $q=[\frk{q}_n]_\alln$ be a non-constant ultraprime such that $q\notin S$. Then there are (functorial in $M$) restriction maps
\[
\mathrm{loc}^S_q\colon H^1(L_q,M)\to H^1_f(L_q, M),
\]
induced by the usual restriction maps
\[
\mathrm{loc}^{S_n}_{\frk{q}_n}\colon H^1(L^{S_n}/L,M)\to H^1_f(L_{\frk{q}_n},M)
\]
for $\UU$-many $n$'s.

Moreover, if $S'\subseteq S$ and $M$ is unramified outside $S'$, then $\mathrm{loc}^{S'}_q=\mathrm{loc}^S_q\circ \mathrm{inf}^{S'}_S $.
\begin{proof}
Note that, since $q\notin S$, it is easy to see that $\frk{q}_n\notin S_n$ for $\UU$-many $n$'s. For such $n$'s, the composition 
\[
G_{\frk{q}_n}\hookrightarrow G_L\twoheadrightarrow G_{L,S_n}
\]
factors through $G_{\frk{q}_n}/I_{\frk{q}_n}$. This allows us to define the required localization map and check the claimed factorization (since $G_{L,S'_n}$ is a quotient of $G_{L,S_n}$ for $\UU$-many $n$'s).
\end{proof}
\end{lemma}

Remark \ref{rmk: patchedproperties} allows us to define patched cohomology groups for profinite and ind-finite $G_L$-modules unramified outside $S$ as
\begin{align*}
& H^i(L^S/L,M):=\varprojlim_{M\twoheadrightarrow M'}H^i(L^S/L,M')\quad\text{ if $M$ is profinite},\\   
& H^i(L^S/L,M):=\varinjlim_{M'\subseteq M}H^i(L^S/L,M')\quad\text{ if $M$ is ind-finite},
\end{align*}
where the projective limit is over finite quotients of a profinite $M$ and the direct limit is over finite submodules of an ind-finite $M$. We equip $H^i(L^S/L,M)$ with the profinite topology or ind-finite topology depending on the case. 

\medskip
In what follows, we will restrict our attention to \emph{light} profinite $G_L$-modules, i.e., to profinite $G_L$-modules that admit only countably many finite quotients (so that the above inverse limit can be indexed over $\N$). This is because we want to exploit the fact that taking countable inverse limits over finite abelian groups is exact.

\medskip
We extend in the obvious way to the case of (light) profinite or ind-finite $G_L$-modules the definition of local cohomology groups $H^1(L_q,M)$, $H^1_f(L_q,M)$ and $H^1_\sing(L_q,M)$, equipping $H^1(L_q,M)$ with the profinite or ind-finite topology depending on the case. Note that the existence of the inflation map $\mathrm{inf}_S^{S'}$ and the results of Lemma \ref{lemma: locatq} generalize immediately to the (light) profinite and ind-finite case. 

\medskip
From now on, we fix a rational prime $p$ and an algebraic closure $\bar{\Q}_p$ of $\Q_p$. We let $\iota_p:\bar{\Q}\hookrightarrow\bar{\Q}_p$ be a choice of embedding, which determines a prime $\frk{p}$ of our number field $L$ lying over $p$. We assume that this embedding is identified with the previously fixed embedding $\bar{\Q}\hookrightarrow \bar{L}_\frk{p}=\bar{\Q}_p$.

\medskip
Let $E$ be a finite extension of $\Q_p$ (inside the fixed algebraic closure $\bar{\Q}_p$), with ring of integers $\OO$ and fixed uniformizer $\varpi$. In what follows, all $G_L$-modules will be continuous $\OO[G_L]$-modules unramified outside a finite set of primes.

\medskip
Given such a module $M$, we let $M^*:=\Hom_{\OO}(M, E/\OO(1))$ denote its Cartier dual and $M^\vee:=\Hom_{\OO}(M,E/\OO)$ denote its Pontryagin dual.

\begin{prop}[{\cite[Proposition 2.6.4]{SweetingKoly}}]
\label{prop: locdualq}
Given an ultraprime $q=[\frk{q}_n]_\alln\in\UU(\mathcal{P}_L)$, $M$ as above and $i\in\{0,1,2\}$, there is a perfect cup product pairing
\[
\langle\cdot,\cdot\rangle_q:H^i(L_q,M)\times H^{2-i}(L_q,M^*)\to E/\OO
\]
such that, if $i=1$ and $q$ is not a constant ultraprime lying above $p$, then $H^1_\ur(L_q,M)$ and $H^1_\ur(L_q,M^*)$ are exact annihilators under this pairing. 

Moreover, if $M$ is unramified outside a finite set $S$ of ultraprimes of $L$ (including all primes above $p$ and the archimedean places), the induced pairing
\[
\sum_{q\in S}\langle\cdot,\cdot\rangle_q: H^i(L^S/L,M)\times H^{2-i}(L^S/L, M^*)\to E/\OO
\]
is identically zero for $i\in\{0,1,2\}$.
\end{prop}

\begin{defi}
\label{def: ultraselmer structure}
Let $M$ be a light profinite or ind-finite $\OO[G_L]$-module. An \emph{ultra-Selmer structure} $\FF=(S,\{\FF_q\}_{q\in S})$ on $M$ over $L$ is given by the following data:
\begin{enumerate}[(i)]
    \item a finite set $S\subset\UU(\mathcal{P}_L)$ containing all constant ultraprimes corresponding to primes of $L$ above $p$ and such that $M$ is unramified outside $S$;
    \item for each $q\in S$, a choice $\FF_q$ of a closed $\OO$-module
    \[
    H^1_{\FF_q}(L_q,M)\subseteq H^1(L_q,M).
    \]
    
\end{enumerate}
The patched Selmer group associated with the given ultra-Selmer structure $\FF$ is given by
\[
H^1_{\FF}(L,M):=\Ker\bigg(H^1(L_q,M)\to\prod_{q\in S} \frac{H^1(L_q,M)}{H^1_{\FF_q}(L_q,M)}\bigg).
\]
\end{defi}

\begin{rmk}
As the notation suggests, the patched Selmer group only depends on the choice of local conditions $\FF_q$, since the unramified condition at all ultraprimes not lying in $S$ is already built into the definition of $H^1(L_q,M)$. The interested reader can compare with the discussion in \cite[\S 2.4 and \S 2.5]{SweetingKoly}. Note, moreover, that if $S$ is given only by constant ultraprimes, then the above definition recovers the usual one.
\end{rmk}

\begin{defi}
An ultra-Selmer structure $\FF=(S,\{\FF_q\}_{q\in S})$ such that $S$ only contains constant ultraprimes will be called a \emph{classical} Selmer structure.
\end{defi}

\begin{rmk}
\label{rmk: ultraSelmercomp}
Let $\FF=(S_\FF,\{\FF_q\}_{q\in S_\FF})$ and $\GG=(S_\GG,\{\GG_q\}_{q\in S_\GG})$ be two ultra-Selmer structures on $M$ over $L$. In order to compare $\FF$ and $\GG$, we can always enlarge $S_\FF$ and $S_\GG$ (since imposing the unramified condition at the additional ultraprimes does not change the patched Selmer group) and assume that $S_\FF=S_\GG=:S$. In this situation, we write $\FF\leq\GG$ if $H^1_{\FF_q}(L_q,M)\subseteq H^1_{\GG_q}(L_q,M)$ for all $q\in S$. Moreover, we can also obtain ultra-Selmer structures $\FF+\GG$ and, respectively, $\FF\cap\GG$ characterized by the local conditions
\[
H^1_{(\FF+\GG)_q}(L_q,M):=H^1_{\FF_q}(L_q,M)+H^1_{\GG_q}(L_q,M)
\]
and, respectively,
\[
H^1_{(\FF\cap\GG)_q}(L_q,M):=H^1_{\FF_q}(L_q,M)\cap H^1_{\GG_q}(L_q,M)
\]
for $q\in S$.
\end{rmk}

\begin{rmk}
A local condition $\FF$ at an ultraprime can be propagated to the local cohomology of quotients (resp., submodules) of $M$ in the obvious way, i.e., taking the image (resp., the inverse image) of the local condition under the maps induced by functoriality. The propagated local condition will again be denoted with the same letter $\FF$.
\end{rmk}

\begin{prop}[{\cite[Proposition 2.5.6]{SweetingKoly}}]
\label{prop: ultraSelmerlimits}
Let $M$ be a light profinite (resp., ind-finite) $\OO[G_L]$-module and let $\FF$ be an ultra-Selmer structure on $M$ over $L$. Then there is a natural isomorphism
\[
H^1_\FF(L,M)\cong\varprojlim_{M\twoheadrightarrow M'} H^1_\FF(L,M')\qquad\text{(resp. } H^1_\FF(L,M)\cong\varinjlim_{M'\subseteq M} H^1_\FF(L,M')\text),
\]
where the limit is taken over the finite quotients (resp., submodules) $A'$ of $M$ (in the category of $\OO[G_L]$-modules).
\end{prop}

For later purposes, we also record the following.
\begin{lemma}
\label{lemma: fingenultraSelmer}
Let $M$ be an $\OO[G_L]$-module that is finite and free as an $\OO$-module, and let $\FF$ be an ultra-Selmer structure on $M$ over $L$. Then $H^1_\FF(L,M)$ is a finitely generated $\OO$-module.
\begin{proof}
It is enough to prove that $H^1(L_q,M)$ is finitely generated. Note that we have a natural injection
\[
H^1(L_q,M)/\varpi H^1(L_q,M)\hookrightarrow H^1(L^S/L,M/\varpi M)
\]
and we know by \cite[Lemma 2.4.5]{SweetingKoly} that $H^1(L^S/L,M/\varpi M)$ is finite. We conclude by topological Nakayama's lemma that $H^1(L_q,M)$ is indeed finitely generated.
\end{proof}
\end{lemma}

\begin{defi}
Let $M$ be a light profinite or ind-finite $\OO[G_L]$-module. Fix an ultra-Selmer structure $\FF=(S,\{\FF_q\}_{q\in S})$ on $M$ over $L$. The \textit{dual ultra-Selmer structure} $\FF^*=(S,\{\FF^*_ q\}_{q\in S})$ on the Cartier dual $M^*$ of $M$ over $L$ is obtained by choosing the local condition $H^1_{\FF^*_q}(L_q,M^*)$ for $q\in S$ to be the annihilator of $H^1_{\FF_q}(L_q,M)$ under the local duality pairing of Proposition \ref{prop: locdualq}.
\end{defi}

The above definition allows us to state a version of global duality satisfied by patched Selmer groups.

\begin{prop}[{\cite[Proposition 4.10]{Ang2026}}]
\label{prop: patchedglobaldual}
Let $M$ be a light profinite or ind-finite $\OO[G_L]$-module. Let $\FF$ and $\GG$ be two ultra-Selmer structures on $M$ over $L$ and assume that $\FF\leq\GG$ (in the sense of Remark \ref{rmk: ultraSelmercomp}). Then there is a long exact sequence
\[
\begin{tikzcd}
    &0\arrow[r] &H^1_{\FF}(L,M)\arrow[r] &H^1_{\GG}(L,M)\arrow[r] &\bigoplus_{q\in S}\frac{H^1_{\GG_q}(L_q,M)}{H^1_{\FF_q}(L_q,M)}\arrow[out=-30, in=150]{dll} \\
    & & H^1_{\FF^*}(L,M^*)^\vee\arrow[r] & H^1_{\GG^*}(L,M^*)^\vee\arrow[r]& 0.
\end{tikzcd}
\]
\end{prop}

\section{Ultra-Kolyvagin's method}
\label{section: ultrakolymethod}
We aim at implementing Kolyvagin's method in the framework introduced above, generalizing some of the main results of \cite{How2004}, to cover the case of more general local conditions at $p$, as described below in Construction \ref{Selmeratp}.

\medskip
Let $K$ be an imaginary quadratic field of discriminant $-D_K$. Let $\tau$ be a fixed complex conjugation. Let $p$ be an odd prime and let $\OO$ denote the ring of integers of a finite extension $E$ of $\Q_p$. Denote by $\mbf{k}$ the finite residue field of $\OO$ and let $\varpi\in\OO$ be a uniformizer. 

Let $T$ denote a free $\OO$-module of rank $2$ equipped with a continuous $G_K$-action, unramified outside a finite set $S'$ of primes of $K$. Write $S=S'\cup\{\frk{p}\mid p\}$, $V:= T\otimes_\OO E$, and $A=:V/T$.

\begin{ass}
\label{assK}
From now on we assume:
\begin{enumerate}[(i)]
    \item $D_K\notin\{3,4\}$;
    \item the primes in $S$ are coprime to $D_K$ (in particular, $p$ is unramified in $K$);
    \item the class number of $K$ is coprime to $p$.    
\end{enumerate}
\end{ass}

\medskip
Let, moreover, $\mathcal{B}_T$ denote the set of rational primes $\ell$ that are inert in $K$ and whose corresponding primes of $K$ do not lie in $S$ and let $\mathcal{M}_T$ denote the set of positive integers that are squarefree products of elements of $\mathcal{B}_T$. For a subset $\mathcal{B}'$ of $\mathcal{B}_T$, we denote by $\mathcal{M}'$ the elements of $\mathcal{M}_T$ only divisible by the primes in $\mathcal{B}'$.

\subsection{Kolyvagin ultraprimes}
\label{subsec: Kolyultra}
\begin{defi}
\label{def: Kolyprime}
For an integer $k\geq 1$, we write $T_k:=T/\varpi^kT$ and let $F_k$ denote the Galois closure over $\Q$ of $K(T_k)$, the latter being the finite extension of $K$ cut out by the representation $T_k$. We call a rational prime $\ell\in\mathcal{B}_T$ a \emph{$k$-Kolyvagin prime} if the conjugacy class of the complex conjugation $\tau$ coincides with the conjugacy class of $\Frob_\ell$ in $\Gal(F_k/\Q)$.  Let $\mathcal{B}_{T,k}$ denote the set of $k$-Kolyvagin primes and let $\mathcal{M}_{T,k}$ be the set of squarefree products of elements of $\mathcal{B}_{T,k}$.  When $T$ is clear from the context, we simply write $\mathcal{B}$ (resp.~$\mathcal{B}_k$, $\mathcal{M}_k$) instead of $\mathcal{B}_T$ (resp.~$\mathcal{B}_{T,k}$, $\mathcal{M}_{T,k}$).
\end{defi}

From now on we assume that:
\begin{enumerate}
    \item [H.4*)] there is a perfect, symmetric, $\OO$-bilinear pairing 
    \[
    \langle-,-\rangle:T\times T\to \OO(1)
    \]
    such that $\langle x^\sigma, y^{\tau\sigma\tau}\rangle=\langle x,y\rangle^\sigma$ for all $x,y\in T$, $\sigma\in G_K$;
    \item [H.5*)] the $G_K$ action on $\bar{T}:=T_1$ extends to an action of $G_\Q$, such that (any) complex conjugation acts on $\bar{T}$ with non-trivial $+1$ and $-1$ eigenspaces (both one-dimensional $\mbf{k}$-vector spaces).
\end{enumerate}

\medskip
These two conditions will later be restated as part of conditions H.4) and H.5) of Assumption \ref{assT} below, but, for the moment, they are sufficient to proceed.

\begin{lemma}\label{lem:arithmetic-congruence-lambda}
Under assumption H.4*), it holds that, for $\ell\in\mathcal{B}_k$:
\begin{enumerate}[(i)]
    \item $\Frob_\lambda=\mathrm{id}$ on $T_k$, where $\lambda=\ell\OO_K$;
    \item $\varpi^k\mid \ell+1$.
\end{enumerate} 
\begin{proof}
For (i), note that, for $\ell\in\mathcal{B}_k$, $\Frob_\lambda=\Frob_{\ell}^2=\mathrm{id}_{F_k}$ in $\Gal(F_k/\Q)$, and in particular $\Frob_\lambda=\mathrm{id}$ on $T_k$.

For (ii), note that, for $g\in G_{F_k}$, we have that $g$ and $\tau g\tau$ must act trivially on $T_k$. Considering the pairing in H.4*) modulo $\varpi^k$, we deduce that $\chi_\cyc(g)\equiv 1\mod \varpi^k$ for all $g\in G_{F_k}$, where $\chi_\cyc$ is the cyclotomic character. Hence, the cyclotomic character modulo $\varpi^k$ factors through $\Gal(F_k/\Q)$. But, for $\ell\in\mathcal{B}_k$, we know that $\Frob_\ell$ is conjugate to $\tau$ in $\Gal(F_k/\Q)$, hence
\[
\ell=\chi_\cyc(\Frob_\ell)\equiv\chi_\cyc(\tau)=-1\mod\varpi^k.
\]
\end{proof}
\end{lemma}

\begin{defi}
Let $q\in\UU(\mathcal{P}_\Q)$ be an ultraprime. We say that $q$ is a \emph{Kolyvagin ultraprime} for $T$ if $q$ lies in the image of $\UU(\mathcal{B}_T)$ inside $\UU(\mathcal{P}_\Q)$ and, moreover, the image of $\Frob_q$ in $\Gal(\widetilde{K(T)}/\Q)$ lies in the same conjugacy class of the complex conjugation $\tau$. Here, $\widetilde{K(T)}$ denotes the Galois closure of $K(T)$ over $\Q$, $K(T)$ being the Galois extension of $K$ cut out by $T$. We denote by $\mathbb{B}=\mathbb{B}_T$ the set of all Kolyvagin ultraprimes for $T$.
\end{defi}

It is an easy consequence of Chebotarev density theorem that the set $\mathcal{B}_k$ is infinite for all $k\geq 1$. This information can be repackaged as follows.

\begin{lemma}
\label{lemma: infinite Kolyultraprimes}
There exist infinitely many (non-constant) Kolyvagin ultraprimes for $T$.
\begin{proof}
As above, let $F_k$ denote the Galois closure over $\Q$ of $K(T_k)$. First, one can define $q=[q_n]_{\alln}\in\UU(\mathcal{P}_\Q)$ with the property that $q_n\in\mathcal{B}_n$ for $\alln$. In particular, $\Frob_q|_{F_k}$ lies in the same conjugacy class of $\tau$ in $\Gal(F_k/\Q)$, since $\Frob_q|{F_k}=\Frob_{q_n}$ for $\UU$-many $n$'s. Since the extensions $F_k$ exhaust $\widetilde{K(T)}$, we see that $\Frob_q$ must lie in the same conjugacy class of $\tau$ in $\Gal(\widetilde{K(T)}/\Q)$, so $q\in\mathbb{B}_T$. 

Assume we are given $q^{(1)},q^{(2)},\dots, q^{(r)}$ Kolyvagin ultraprimes for $T$, with $q^{(j)}=[q^{(j)}_n]_\alln$ for $j=1,\dots,r$. Since $\mathcal{B}_k$ is infinite for all $k\geq 1$, we can repeat the procedure to construct a Kolyvagin ultraprime $q$ and, moreover, assume that $q_n\neq q^{(j)}_n$ for all $\alln$ and $j=1,\dots,r$, thus obtaining an ultraprime $q\neq q^{(j)}$ for $j=1,\dots,r$. This shows that there are infinitely many Kolyvagin ultraprimes for $T$.
\end{proof}
\end{lemma}

In Section \ref{sec:koly-derivatives}, following \cite[\S 2.10]{MZ2026}, we will need to work with explicit infinite subsets $\mathcal{B}'_k\subseteq \mathcal{B}_k$ of \textit{good} Kolyvagin primes (cf.~Definition \ref{defi: goodKoly}). For now, we just fix infinite subsets $\mathcal{B}'_k\subseteq \mathcal{B}_k$ for every $k\ge 1$ such that $\mathcal{B}'_{k+1}\subseteq\mathcal{B}'_k$, and we give the following definition.

\begin{defi}
\label{def: goodultra}
We let $\mathcal{B}'=\bigcup_{k\ge 1}\mathcal{B}_k'$ and we denote by $\mathbb{B}'$ the set of Kolyvagin ultraprimes $q=[q_n]_{n\ge 1}\in\mathbb{B}$ such that, for every $k\geq 1$, $q_n\in\mathcal{B}'_k$ for $\UU$-many $n$'s. We write $\mathbb{M}'$ to denote the set of finite subsets of $\mathbb{B}'$.
\end{defi}

\begin{rmk}
\label{rmk: good ultraprimes}
Arguing as in Lemma \ref{lemma: infinite Kolyultraprimes} above, one can show that $\mathbb{B}'$ is infinite.

\end{rmk}

\begin{rmk}
In what follows, we will often use the same notation for a Kolyvagin ultraprime $q=[(q_n)_\alln]$ and the (unique) ultraprime of $K$ lying above it.
\end{rmk}

\subsection{Kolyvagin systems}
\begin{defi}
A \emph{Selmer triple} $(T,\FF,\mathcal{B}')$ is the datum of an $\OO[G_K]$-module $T$ as above, together with a classical Selmer structure $\FF=(S_\FF,\{\FF_\frk{q}\}_{\frk{q}\in S})$ on $T$ over $K$ and an infinite subset $\mathcal{B}'$ of Kolyvagin primes as in Definition \ref{def: goodultra}, such that $S_{\FF}$ does not contain primes of $K$ lying above those in $\mathcal{B}'$.
\end{defi}

We fix a Selmer triple $(T,\FF,\mathcal{B}')$.

\medskip
For every integer $m\geq 1$, we let $K[m]$ denote the ring class field of $K$ of conductor $m$ and $K[m]^{(p)}$ denote the maximal $p$-subextension of $K$ inside $K[m]$.

\medskip
For each $\ell\in\,\mathcal{B}$, let $G_\ell:=\Gal(K[\ell]/K[1])$. Let also $\lambda$ denote again the unique prime of $K$ above $\ell$. It is well-known that $G_\ell$ is cyclic of order $\ell+1$. We fix once and for all a generator $\sigma_\ell$ of $G_\ell$. For $m\in\mathcal{M}_T$, it is well-known that $G_m:=\Gal(K[m]/K[1])\cong\prod_{\ell\mid m}G_\ell$, where the product runs over all prime divisors $\ell$ of $m$. 

\medskip
Let $\ell\in \mathcal{B}_k$ and let $\lambda$ denote the prime of $K$ above $\ell$. Then one can define the so-called finite-singular isomorphism at $\ell$:
\begin{equation}
\label{fsiso}
\phi^{\fs}_{\ell,k}: H^1_f(K_\lambda, T_k)\xrightarrow{\cong} H^1_{\sing}(K_\lambda, T_k)   
\end{equation}
(depending on the choice of $\sigma_\ell$). We recall that this isomorphism is obtained as the composition of an isomorphism
\[
\alpha_\ell: H^1_f(K_\lambda, T_k)\xrightarrow{\cong} T_k
\]
with the inverse of an isomorphism
\[
\beta_\ell: H^1_\sing(K_\lambda, T_k)\xrightarrow{\cong} T_k.
\]

Fix $\ell\in\mathcal{B}$ such that $p\mid \ell+1$. Then there is a unique prime $v_\lambda$ of $K[\ell]^{(p)}$ above $\lambda$ and one can prove (cf., for instance, \cite[Lemma 2.3]{MZ2026}) that the extension of local fields $K[\ell]^{(p)}_{v_\lambda}/K_\lambda$ is a maximal totally tamely ramified abelian $p$-extension of $K_\lambda$.

\begin{defi}
With the notation of the previous paragraph, we define the \emph{transverse} local condition at $\lambda$ for $T_k$ as
\[
H^1_{\tr}(K_\lambda,T_k):=\Ker\big(H^1(K_\lambda,T_k)\xrightarrow{\mathrm{res}}H^1(K[\ell]^{(p)}_{v_\lambda},T_k)\big).
\]
If $m\in \mathcal{M}'_k$, we write $H^1_{\FF(m)}(K,T_k)$ to denote the Selmer group defined by the same local conditions as $H^1_{\FF}(K,T_k)$ at primes away from $m$, and by the transverse local condition at primes dividing $m$. 
\end{defi}

In this setting, the notion of (universal) Kolyvagin systems, introduced formally in \cite{MR2004} and studied by many other authors, plays a crucial technical role in the study of the structure of Selmer groups. Roughly, a Kolyvagin system for the Selmer triple $(T,\FF,\mathcal{B}')$ is a collection of classes
\[
\kappa_{m,k}\in H^1_{\FF(m)}(K, T_k)
\]
for all pairs $(m,k)$ with $k\geq 1$ and $m\in\mathcal{M}'_k$, such that
\begin{itemize}
    \item [(K1)] if $h\geq k$ and $m\in\mathcal{M}'_h$, then $\kappa_{m,k}$ is the image of $\kappa_{m,h}$ under the obvious projection;
    \item [(K2)] if $(m,\ell)$ (with $m$ a squarefree product of primes inert in $K$ and $\ell$ a rational prime inert in $K$) are such that $m\ell\in\mathcal{M}'_k$, then 
    \[ \pr_\sing\circ\mathrm{loc}_\lambda(\kappa_{m\ell,k})=\phi^{\fs}_{\ell,k}\circ\mathrm{loc}_\lambda (\kappa_{m,k})
    \]
    as elements of $H^1_\sing(K_\lambda,T_k)$, where $\pr_\sing$ denotes the projection to the singular quotient.
\end{itemize}
The aim of the next section will be to introduce an ultra-version of this notion, which will allow us to control local conditions at primes above $p$ in a very natural way, while for classical Kolyvagin systems might be harder or impossible.

\begin{rmk}
In \cite{MZ2026}, the authors allow more flexibility in the definition of Kolyvagin systems, introducing twisted versions of the finite-singular isomorphisms. We refer to \S \ref{subsec: modifiedultra} below for more details on \emph{modified} (ultra-)Kolyvagin systems.
\end{rmk}

\subsection{Ultra-Kolyvagin systems}
In what follows, we sometimes adopt the notational convention that $T_\infty=T$.

\begin{defi}
\label{defi: ultraSelmertriple}
An \emph{ultra-Selmer triple} is the datum of $(T,\FF,\mathbb{B}')$, where:
\begin{enumerate}[(i)]
    \item $T$ is a $G_K$-representation as above,
    \item  $\FF=(S_\FF,\{\FF_q\}_{q\in S_\FF})$ is an ultra-Selmer structure on $T$ over $K$ (see Definition \ref{def: ultraselmer structure}),
    \item $\mathbb{B}'$ is a subset of Kolyvagin ultraprimes for $T$ as in Definition \ref{def: goodultra}.
\end{enumerate}
such that $S_\FF$ includes all constant ultraprimes corresponding to the elements of $S$ and the ultraprimes of $K$ associated with the elements of $\mathbb{B}'$ do not lie in $S_\FF$.
\end{defi}

\begin{rmk}
We can always assume, without loss of generality, that the support $S_\FF$ of the ultra-Selmer structure $\FF$ is stable under conjugation.
\end{rmk}

Given a Kolyvagin ultraprime $q=[(q_n)_\alln]$ and $k\in\Z_{\geq 1}$, the finite-singular isomorphisms $\phi^\fs_{q_n,k}$ are defined for $\UU$-many $n$'s, and can thus be patched into finite-singular isomorphisms for $k\in\Z_{\geq 1}\cup\{\infty\}$
\begin{equation}
\label{finitesingq}
\phi^\fs_{q,k}: H^1_f(K_q,T_k)\xrightarrow[\cong]{\alpha_q} T_k\xleftarrow[\cong]{\beta_q}H^1_\sing(K_q,T_k).    
\end{equation}


One can generalize the transverse local condition to the case of ultraprimes, setting, for a Kolyvagin ultraprime $q=[(q_n)_\alln]$ and for $k\in\Z_{\geq 1}$,
\[
H^1_{\tr}(K_q,T_k):=\UU(\{H^1_\tr(K_{q_n},T_k)\}_\alln)
\]
and 
\[
H^1_{\tr}(K_q,T):=\varprojlim_k H^1_{\tr}(K_q,T_k).
\]
Since $H^1_\tr(K_{q_n},T_k)$ is well-defined for $\UU$-many $n$'s, the above definitions make sense (and do not depend on the representative of $q$). It also makes sense to write
\[
H^1_\tr(K_q,T^*):=\varinjlim_k H^1_{\tr}(K_q,T^*_k),
\]
where the transverse condition on $H^1(K_q,T^*_k)$ is defined as above, replacing $T_k$ with its Cartier dual $T^*_k$.

\begin{prop}
\label{prop: ultraf+tr}
Let $q$ be a Kolyvagin ultraprime. Then, for $k\in\Z_{\geq 1}\cup\{\infty\}$ the transverse submodule $H^1_\tr(K_q,T_k)$ projects isomorphically onto $H^1_\sing(K_q,T_k)$, affording a decomposition for the local patched cohomology 
\[
H^1(K_q,T_k)=H^1_f(K_q,T_k)\oplus H^1_\tr(K_q,T_k).
\]
Moreover, under the local Tate pairing of Proposition \ref{prop: locdualq}, $H^1_\tr(K_q,T_k)$ and $H^1_\tr(K_q,T^*_k)$ are exact orthogonal complements.
\begin{proof}
If $q=[(q_n)_\alln]$, it is enough to patch the analogous statements for $H^1(K_{q_n},T_k)$ (with $k\in\Z_{\geq 1}$), which hold true for $\UU$-many $n$'s (cf. \cite[Proposition 1.1.9]{How2004} and the references therein).
\end{proof}
\end{prop}

\begin{defi}
Let $(T,\FF,\mathbb{B}')$ be an ultra-Selmer triple (with $\FF=(S_\FF,\{\FF_q\}_{q\in S_\FF})$ as above) and fix $\mbf{r}\in\mathbb{M}'$ (a finite subset of $\mathbb{B}'$). We define $\FF(\mbf{r})$ as the ultra-Selmer structure on $T$ over $K$ with $S_{\FF(\mbf{r})}=S_{\FF}\cup \mbf{r}$, $\FF(\mbf{r})_q=\FF_q$ for all $q\in S_\FF$ and $\FF(\mbf{r})_q$ given by the transverse condition at the Kolyvagin ultraprimes $q\in \mbf{r}$ (again, by abuse of notation, we treat them as ultraprimes of $K$). We will write $H^1_{\FF(\mbf{r})}(K,T)$ for the corresponding patched Selmer group.
\end{defi}

We are thus led to the following.
\begin{defi}
\label{defi: ultrakolysystem}
An \emph{ultra-Kolyvagin system} for an ultra-Selmer triple $(T,\FF,\mathbb{B}')$ is a collection of classes
\[
\varkappa_{\mbf{r}}\in H^1_{\FF(\mbf{r})}(K,T)
\]
for all $\mbf{r}\in\mathbb{M}'$ such that
\begin{equation}
\label{ultraKolycond}
\pr_\sing\circ \loc_q (\varkappa_{\mbf{r}\cup\{q\}})=\phi^\fs_q\circ \loc_q (\varkappa_\mbf{r})
\tag{UK}
\end{equation}
holds for every $\mbf{r}\in\mathbb{M}'$ and $q\in\mathbb{B}'$, $q\notin\mbf{r}$.
\end{defi}

\begin{rmk}
One good reason to introduce this definition is that, as shown in Proposition \ref{prop: loccondatp} below, it could be relatively easy to prove that ultra-Kolyvagin classes satisfy certain conditions at primes above $p$, while doing it for usual Kolyvagin classes might be harder or impossible.
\end{rmk}

\begin{ass}
\label{assT}
The ultra-Selmer triple $(T,\FF,\mathbb{B}')$ satisfies the following requirements (cf. \cite[\S 1.3]{How2004}).
\begin{itemize}
    \item [H.1)] The residual $G_K$-representation $\bar{T}=T_1$ is absolutely irreducible.
    \item [H.2)] There is a Galois extension $F$ of $\Q$ containing $K$, such that $\Gal(\bar{\Q}/F)$ acts trivially on $T$ and $H^1(\Gal(F(\mu_{p^\infty})/K),\bar{T})=0$;
    \item [H.3)] For every $q\in S_\FF$, the local condition $\FF_q$ is Cartesian on the category $\mathrm{Quot}(T)$ (cf. \cite[Definitions 1.1.2 and 1.1.3]{How2004}).
    \item [H.4)] There is a perfect, symmetric, $\OO$-bilinear pairing 
    \[
    \langle-,-\rangle:T\times T\to \OO(1)
    \]
    such that $\langle x^\sigma, y^{\tau\sigma\tau}\rangle=\langle x,y\rangle^\sigma$ for all $x,y\in T$, $\sigma\in G_K$. This pairing induces local pairings
    \[
    H^1(K_q,T)\times H^1(K_{\bar{q}},T)\to\OO
    \]
    for all ultraprimes $q$ of $K$ (here $\bar{q}=q^\tau$ is the conjugate ultraprime). We assume that the local conditions on $H^1(K_q,T)$ and $H^1(K_{\bar{q}},T)$ for all ultraprimes $q$ of $K$ are exact orthogonal complements of each other under the local pairing.
    \item [H.5)] \begin{enumerate}[(a)]
        \item the $G_K$ action on $\bar{T}$ extends to an action of $G_\Q$, such that (any) complex conjugation acts on $\bar{T}$ with non-trivial $+1$ and $-1$ eigenspaces (both one-dimensional $\mbf{k}$-vector spaces).
        \item The condition $\FF$ propagated to $\bar{T}$ is stable under the $G_\Q$-action. 
        \item  The residual pairing $(-,-):\bar{T}\times \bar{T}\to \mbf{k}(1)$ induced by $\langle-,-\rangle$ satisfies $(a^\tau,b^\tau)=(a,b)^\tau$.
    \end{enumerate}
\end{itemize}
\end{ass}

Before continuing our discussion, we provide a condition that is perhaps easier to test, and implies H.2):
\begin{itemize}
     \item [H.2+)] there exists $\sigma\in G_K$ acting on $\bar{T}$ as a non-trivial scalar.
\end{itemize}

\begin{prop}
\label{prop: H2+}
Assume that $T$ satisfies Conditions H.1), H.4*), and H.5*). Then H.2+) implies H.2).
\begin{proof}
Let $F=\cup_{k\geq 1}F_k$, where recall that $F_k$ denotes the Galois closure over $\Q$ of $K(T_k)$. In particular, $F$ is Galois over $\Q$. Then, by the proof of Lemma \ref{lem:arithmetic-congruence-lambda}, we deduce that $F(\mu_{p^\infty})=F$ and by construction $\Gal(\bar{\Q}/F)$ acts trivially on $T$. In order to prove that $H^1(\Gal(F/K),T_1)=0$, it is enough to show that, for $j\geq 1$, it holds
\begin{equation}
\label{H1Ljvanish}
    H^1(\Gal(L_j/K),T_1)=0,
\end{equation}
where $L_j$ denotes the Galois closure over $\Q$ of $K(T_j,\mu_{p^j})$. 

Set $G_j=\Gal(L_j/K)$, $H=\Gal(K(T_1)/K)$, and let $N_j$ denote the kernel of the projection $G_j\twoheadrightarrow H$. Inflation-restriction gives an exact sequence
\[
0\to H^1(H,T_1)\to H^1(G_j,T_1)\to\Hom(N_j,T_1)^{H}.
\]
Thus, it is enough to prove that $H^1(H,T_1)=0$ and $\Hom(N_j,T_1)^{H}=0$.
Condition H.2) says that there exists $\sigma\in H$ acting on $T_1$ as multiplication by $a\in\mbf{k}^\times$, $a\neq 1$. Since $\sigma$ is central in $H$, by Sah's lemma we know that $\sigma-1$ annihilates $H^1(H,T_1)$. On the other hand, $\sigma-1$ acts as multiplication by $a-1\in\mbf{k}^\times$ on $H^1(H,T_1)$, hence $H^1(H,T_1)=0$. 

In order to show that $\Hom(N_j,T_1)^H=0$, observe that there is an embedding
\[
N_j\subseteq G_j\xhookrightarrow{\alpha_j}\GL_2(\OO/\varpi^j)\times \GL_2(\OO/\varpi^j)\times (\Z/p^j\Z)^\times
\]
given by $G_j\ni g\mapsto (\rho_j(g),\rho^\tau_j(g),\chi_\cyc(g))$, where $\rho_j$ is the representation given by the action of $G_K$ on $T_j$, and $\rho_j^\tau$ its conjugate. The $\alpha_j$'s can be chosen compatibly with the projections $G_{j+1}\twoheadrightarrow G_j$ in the obvious sense. 

By Condition H.5), we see that, if $\tilde{\sigma}$ is any lift of $\sigma$ to $G_j$, $\rho_j(\tilde{\sigma})\equiv \rho^\tau_j(\tilde{\sigma})\equiv a\cdot I_2\mod \varpi$ (where $I_2$ is the $2\times 2$ identity matrix). Now we proceed inductively on $j\geq 1$. If $j=1$, Condition H.5) ensures that $N_1$ can be identified with a subgroup of $(\Z/p\Z)^\times$ under $\alpha_1$. Since $T_1$ has cardinality a power of $p$, any morphism $N\to T_1$ is trivial, so $\Hom(N_1,T_1)^H=0$. Now assume that $\Hom(N_j,T_1)^{H}=0$ for some $j\geq 1$. Let $A=\Ker(N_{j+1}\twoheadrightarrow N_j)$, $B=\Ker(G_{j+1}\twoheadrightarrow G_j)$. Then the embeddings $\alpha_{j+1}$ and $\alpha_j$ induce an embedding
\[
A\subseteq B\hookrightarrow M_2(\mbf{k})\times M_2(\mbf{k})\times \Z/p\Z.
\]
(where  $M_2(\mbf{k})$ is the additive group of $2\times 2$ matrices with coefficients in $\mbf{k}$). Since we have already observed that $\rho_j(\tilde{\sigma})\equiv \rho^\tau_j(\tilde{\sigma})\equiv a\cdot I_2\mod \varpi$, it follows that, for every $n\in A$, $\tilde{\sigma}n\tilde{\sigma}^{-1}=n$. Hence, for every $f\in \Hom(N_{j+1},T_1)^{H}$, we have $a f(n)=f(\tilde{\sigma}n\tilde{\sigma}^{-1})=f(n)$ (where the first equality follows from the $H$-invariance of $f$). We deduce that $f(n)=0$ for all $n\in A$, so $f$ defines an element of $\Hom(N_{j},T_1)^{H}=0$, by the inductive hypothesis. We conclude that $\Hom(N_{j+1},T_1)^{H}=(0)$.
\end{proof}
\end{prop}
\medskip
From now on, we assume that $(T,\FF,\mathbb{B}')$ satisfies Assumption \ref{assT}.

\medskip
If $M$ is a $G_K$-module, we let $\mathrm{Tw}(M)$ denote the $G_K$-module whose underlying module is $M$ but with Galois action conjugated by the complex conjugation $\tau$. Recall that we defined $A:=V/T$. Condition H.4) of Assumption \ref{assT} can be restated as the existence of a perfect, symmetric, $\OO$-bilinear and $G_K$-equivariant pairing 
\[
\langle-,-\rangle^\tau: T\times\mathrm{Tw}(T)\to\OO(1).
\]
allowing us to identify $\mathrm{Tw}(T)\cong\Hom_\OO(T,\OO(1))$ (as $G_K$-modules). In particular, under the canonical identification $H^1(K_q,\mathrm{Tw}(T))\cong H^1(K_{\bar{q}},T)$, the local pairing appearing in Condition H.4) of Assumption \ref{assT} is identified with the pairing induced by local Tate duality.

\medskip
We also deduce the existence of a perfect, $G_K$-equivariant pairing
\[
A\times\mathrm{Tw}(T)\to E/\OO(1),
\]
allowing us to identify $A$ with the Cartier dual $\mathrm{Tw}(T)^*$ (as $G_K$-modules).

\medskip
Given an ultra-Selmer structure $\FF=(S_\FF,\{\FF_q\}_{q\in S_\FF})$, there are two natural choices of Selmer structure on $\mathrm{Tw}(T)$. We can consider the \emph{conjugate} Selmer structure $\FF^\tau=(S_\FF^\tau,\{\FF^\tau_q\}_{q\in S_\FF})$ (cf. \cite[Remark 2.5.7]{SweetingKoly}) or the Selmer structure $\FF'(1)$ induced by the identification $T'(1):=\Hom_\OO(T,\OO(1))\cong \mathrm{Tw}(T)$ afforded by the above pairing. The orthogonality requirement in condition H.4) implies that these two Selmer structures actually coincide. 

\medskip
In what follows, $A$ is equipped with the dual ultra-Selmer structure $(\FF^\tau)^*=(\FF'(1))^*$ under the identification $A\cong \mathrm{Tw}(T)^*$. In order to keep a reasonable notation, we will abusively denote by $\FF$ this Selmer structure on $A$, as well.
\begin{lemma}
If $(T,\FF,\mathbb{B}')$ satisfies Assumption \ref{assT}, then, for all $\mbf{r}\in\mathbb{M}'$, $(T,\FF(\mbf{r}),\mathbb{B}'\setminus\mbf{r})$ satisfies Assumption \ref{assT}.
\begin{proof}
Most conditions of Assumption \ref{assT} transfer directly to $(T,\FF(\mbf{r}),\mathbb{B}'\setminus\mbf{r})$. We elaborate briefly on the less obvious points.

Note that $H^1(K_q,T)/ H^1_\tr(K_q,T)$ is $\OO$-torsion free (being isomorphic to $T$ as $\OO$-module, by Proposition \ref{prop: ultraf+tr}). Hence, (a patched version of) \cite[Proposition 3.7.1]{MR2004} ensures that H.3) holds for $\FF(\mbf{r})$. Finally, the self-orthogonality in Condition H.4) for $q\in\mbf{r}$ is also ensured by Proposition \ref{prop: ultraf+tr} and the discussion above. 
\end{proof}
\end{lemma}

\begin{rmk}
\label{rmk: H1free}
It follows easily from the residual irreducibility of $T$ that $H^1(K,T)$ is $\OO$-torsion-free. This, together with Lemma \ref{lemma: fingenultraSelmer}, implies that $H^1_{\FF(\mbf{r})}(K,T)$ is a finite free $\OO$-module for all $\mbf{r}\in\mathbb{M}'$.
\end{rmk}

\medskip
The main result of this section is the following generalization of \cite[Theorem 1.6.1]{How2004}.

\begin{teo}
\label{Kolyclassicalbound}
Let $(T,\FF,\mathbb{B}')$ be an ultra-Selmer triple satisfying Assumption \ref{assT} and such that $\mathbb{B}'$ is cofinite in $\mathbb{B}$. Assume that there exists an ultra-Kolyvagin system $\{\varkappa_{\mbf{r}}\}_{\mbf{r}\in\mathbb{M}'}$ for $(T,\FF,\mathbb{B}')$ such that $\kappa_{\mbf{r}_0}\neq 0$ for some $\mbf{r}_0\in\mathbb{M}'$. Then $H^1_{\FF(\mbf{r}_0)}(K,T)$ is a free $\OO$-module of rank one. Moreover, there exists a finite length $\OO$-module $M(\mbf{r}_0)$ such that
\[
H^1_{\FF(\mbf{r}_0)}(K,A)\cong E/\OO\oplus M(\mbf{r}_0)\oplus M(\mbf{r}_0)
\]
and $\mathrm{length}_\OO(M(\mbf{r}_0))\leq \mathrm{length}_\OO\big(H^1_{\FF(\mbf{r}_0)}(K,T)/\langle\kappa_{\mbf{r}_0}\rangle\big)$.
\end{teo}

The rest of this section is devoted to the proof of Theorem \ref{Kolyclassicalbound} and to its counterpart for \emph{modified} ultra-Kolyvagin systems, namely Theorem \ref{mod-Kolyclassicalbound}.

\subsection{Preliminary lemmas}
We start with some facts already observed by Sweeting, always working under the assumptions of Theorem \ref{Kolyclassicalbound}.

\begin{lemma}
\label{lemma: Naomi1}
Assume $(T,\FF,\mathbb{B}')$ is as above and let $\mbf{r}\in\mathbb{M}'$. Then there is a non-canonical isomorphism of $\OO$-modules
\[
H^1_{\FF(\mbf{r})}(K,A)\cong (E/\OO)^{m_{\mbf{r}}}\oplus M(\mbf{r})\oplus M(\mbf{r})
\]
for some finite length $\OO$-module $M(\mbf{r})$ and an integer $m_{\mbf{r}}$, with $m_{\mbf{r}}=\mathrm{rk}_\OO H^1_{\FF(\mbf{r})}(K,T)$.
\begin{proof}
As in \cite[Proposition 3.3.6]{SweetingKoly}, the proof of \cite[Theorem 1.4.2]{How2004} can be generalized to patched Selmer groups, under the hypotheses H.1), H.3) and H.4) of Assumption \ref{assT}.
\end{proof}
\end{lemma}

If $N$ is an $\OO$-module carrying an action of $\Gal(K/\Q)$, we write $N^{\pm}$ to denote the maximal submodules of $N$ where the generator $\tau\in\Gal(K/\Q)$ acts as $\pm 1$. With reference to the notation introduced in Lemma \ref{lemma: Naomi1}, we also write $\rho_\mbf{r}^\pm :=\mathrm{dim}_\mbf{k} H^1_{\FF(\mbf{r})}(K,T_1)^\pm$.

\begin{lemma}
\label{lemma: Naomi2}
Assume that $(T,\FF,\mathbb{B}')$ is as above. Let $\mbf{r}\in\mathbb{M}'$ and $q\in\mathbb{B}'\setminus\mbf{r}$. Then either
\[
\loc_q\big(H^1_{\FF(\mbf{r})}(K,T_1)^\pm\big)\neq 0\quad\text{and}\quad \rho_{\mbf{r}\cup\{q\}}^\pm = \rho_\mbf{r}^\pm -1,
\]
or
\[
\loc_q\big(H^1_{\FF(\mbf{r})}(K,T_1)^\pm\big)= 0\quad\text{and}\quad \rho_{\mbf{r}\cup\{q\}}^\pm = \rho_\mbf{r}^\pm +1.
\]
In particular, the parity of $\rho_{\mbf{r}}:=\rho_{\mbf{r}}^++\rho_{\mbf{r}}^-$ does not depend on $\mbf{r}$.
\begin{proof}
This is the ultra version of \cite[Lemma 1.5.3]{How2004}, and the proof works exactly in the same way as in \emph{loc.~cit.}, relying on Proposition \ref{prop: locdualq} and global duality for patched Selmer groups (as stated in Proposition \ref{prop: patchedglobaldual}).
\end{proof}
\end{lemma}

\begin{lemma}
\label{lemma: Naomi3}
Assume $(T,\FF,\mathbb{B}')$ is as above, with $S_\FF$ stable under conjugation. Suppose we have $c^{\pm}\in H^1(K^{S_\FF}/K,T_1)^\pm$. Then there exist infinitely many Kolyvagin ultraprimes $q\in\mathbb{B}'$ such that
\[
c^\pm \neq 0\Rightarrow \loc_q (c^\pm)\neq 0.
\]
\begin{proof}
Write $S_\FF=\{q^{(1)},\dots,q^{(r)}\}$, with $q^{(j)}=[\frk{q}^{(j)}_n]_\alln$, and $S_n=\{\frk{q}_n^{(1)},\dots, \frk{q}_n^{(r)}\}$ for $n\geq 1$. By assumption, the set $S_n$ is stable under conjugation for $\UU$-many $n$'s. It is easy to check that $H^1(K^{S_\FF}/K,T_1)^\pm$ identifies with $\UU\big(\{H^1(G_{K,S_n},T_1)^\pm\}_\alln\big)$, since a class $c^{\pm}\in H^1(K^{S_\FF}/K,T_1)^\pm$ is represented by a collection of classes in $H^1(G_{K,S_n},T_1)$ lying in $H^1(G_{K,S_n},T_1)^\pm$ for $\UU$-many $n$'s.

Represent a class $c^{\pm}\in H^1(K^{S_\FF}/K,T_1)^\pm$ as $[c^\pm_n]_\alln$ according to this identification. We invoke \cite[Lemma 1.6.2]{How2004}, obtaining the existence of infinitely many $k$-Kolyvagin primes $\ell\in\mathcal{B}_k$, for every $k\gg 0$, such that $c_n^{\pm}\neq 0$ implies $\loc_\lambda(c_n^\pm)\neq 0$ (with $\lambda=\ell\OO_K$). For every $n\geq 1$ such that $S_n$ is stable under conjugation, choose an $n$-Kolyvagin prime $q_n$ (with $q_n\OO_K\in\mathcal{B}_n\backslash S_n$) such that $c_n^\pm\neq 0$ implies $\loc_{q_n\OO_K}(c_n^\pm)\neq 0$. Since we are assuming that $\mathbb{B}'$ is cofinite in the set of all Kolyvagin ultraprimes for $T$, we deduce that it is always possible to choose the $q_n$'s in such a way that $q=[q_n]_\alln\in\mathbb{B}'$. It follows from the construction that $c^\pm \neq 0$ implies $\loc_q(c^\pm)\neq 0$. Since we have infinitely many choices for $q_n$ at each stage, we can produce infinitely many Kolyvagin ultraprimes $q\in\mathbb{B}'$ such that $c^\pm \neq 0$ implies $\loc_q(c^\pm)\neq 0$.
\end{proof}
\end{lemma}

\begin{rmk}
   Lemma \ref{lemma: Naomi3} is the only point in the proof of Theorem \ref{Kolyclassicalbound} where Condition H.2) is needed.  
\end{rmk}

\subsection{The proof of Theorem \ref{Kolyclassicalbound}}
Following \cite[Corollary 3.3.5]{SweetingKoly}, for $k\geq 1$ we have canonical isomorphisms
\begin{equation}
\label{TkAkiso}
H^1_{\FF(\mbf{r})}(K,T_k)\cong H^1_{\FF(\mbf{r})}(K,A[\varpi^k])\cong H^1_{\FF(\mbf{r})}(K,A)[\varpi^k].    
\end{equation}
Moreover, for $k\geq 1$, Lemma \ref{lemma: Naomi1} affords an identification
\begin{equation}
\label{explicitisoAk}
H^1_{\FF(\mbf{r})}(K,T_k)\cong H^1_{\FF(\mbf{r})}(K,A)[\varpi^k]\cong (\OO/\varpi^k\OO)^{m_\mbf{r}}\oplus M(\mbf{r})[\varpi^k]\oplus M(\mbf{r})[\varpi^k].    
\end{equation}
We let $\varepsilon\in\{0,1\}$ denote the parity of $\rho_{\mbf{r}}$. By \eqref{explicitisoAk}, $\varepsilon$ is also the parity of $m_{\mbf{r}}$. 

In what follows, we write $d_{\mbf{r}}:=(m_{\mbf{r}}-\varepsilon)/2\in\Z_{\geq 0}$, $\lambda_\mbf{r}(k):=\mathrm{length}_\OO(M(\mbf{r})[\varpi^k])+k d_{\mbf{r}}$ and $\CS^k(\mbf{r}):=\varpi^{\lambda_\mbf{r}(k)} H^1_{\FF(\mbf{r})}(K,T_k)$. Note that, for $k\gg 0$, we clearly have $M(\mbf{r})[\varpi^k]=M(\mbf{r})$, so $\lambda_\mbf{r}(k)$ becomes a linear function of $k$.

\medskip
Recall that, by Proposition \ref{prop: ultraSelmerlimits}, $H^1_{\FF(\mbf{r})}(K,T)=\varprojlim_k H^1_{\FF(\mbf{r})}(K,T_k)$. If $c\in H^1_{\FF(\mbf{r})}(K,T)$, we write $c_k$ for its image in $H^1_{\FF(\mbf{r})}(K,T_k)$.

\begin{lemma}
Assume $(T,\FF,\mathbb{B}')$ is as above and that there exists an ultra-Kolyvagin system $\{\varkappa_{\mbf{r}}\}_{\mbf{r}\in\mathbb{M}'}$ for $(T,\FF,\mathbb{B}')$. If $\mbf{r}\cup\{q\}\in\mathbb{M'}$ with $q\notin\mbf{r}$, then, for every $k\geq 1$, we have that
\[
\pr_\sing\circ \loc_q (\varkappa_{\mbf{r}\cup\{q\},k})=\phi^\fs_{q,k}\circ \loc_q (\varkappa_{\mbf{r},k}).
\]
\begin{proof}
The relation follows immediately from Definition \ref{defi: ultrakolysystem} and the functoriality of all the arrows involved with respect to the quotient maps $T\twoheadrightarrow T_k$.
\end{proof}
\end{lemma}

\begin{lemma}
\label{lemma: new163}
Assume $(T,\FF,\mathbb{B}')$ is as above and let $\mbf{r}\in\mathbb{M}'$. If $m_\mbf{r}\neq 0$ and $\CS^{k}(\mbf{r})\neq (0)$, then the image of the natural map
\[
H^1_{\FF(\mbf{r})}(K,T_{2k-1})\xrightarrow{(\dagger)} H^1_{\FF(\mbf{r})}(K,T_k)
\]
is a free $\OO/\varpi^k\OO$-module of rank one.
\begin{proof}
It is clear that $\CS^{k}(\mbf{r})\neq (0)$ implies $m_{\mbf{r}}\in\{0,1\}$ (otherwise $\lambda_\mbf{r}(k)\geq k$ and $\CS^{k}(\mbf{r})=(0)$). In our case, we obtain $m_{\mbf{r}}=1$. Under the identifications \eqref{TkAkiso} and \eqref{explicitisoAk}, the map $(\dagger)$ in the statement corresponds to multiplication by $\varpi^{k-1}$
\[
\varpi^{1-2k}\OO/\OO\oplus M(\mbf{r})[\varpi^{2k-1}]\oplus M(\mbf{r})[\varpi^{2k-1}]\xrightarrow{\cdot\varpi^{k-1}}\varpi^{-k}\OO/\OO\oplus M(\mbf{r})[\varpi^{k}]\oplus M(\mbf{r})[\varpi^{k}].
\]
Using the structure theorem for finite $\OO$-modules, write 
\[
M:=M(\mbf{r})\cong\bigoplus_{j=1}^{+\infty}(\OO/\varpi^j)^{\oplus n_j}
\]
with $n_j\in\Z_{\geq 0}$, $n_j=0$ for $j\gg 0$. Since $\CS^k(\mbf{r})\neq (0)$ and $m_\mbf{r}=1$, we have $\lambda_{\mbf{r}}(k)=\mathrm{length}_\OO(M(\mbf{r})[\varpi^k])<k$, which implies immediately that $n_j=0$ for $j\geq k$ in the above description of $M$. In particular, we deduce that $M[\varpi^{k-1}]=M$, i.e., that $\varpi^{k-1} M=(0)$. It follows immediately that the image of $(\dagger)$ is a free $\OO/\varpi^k\OO$ module of rank one.
\end{proof}
\end{lemma}
\begin{lemma}
\label{lemma: new159}
Let $\mbf{r}\cup\{q\}\in\mathbb{M'}$ with $q\notin\mbf{r}$. If $\loc_q(\CS^k(\mbf{r}))=(0)$ then $\loc_q(\CS^k(\mbf{r}\cup\{q\}))=(0)$.
\begin{proof}
This result is the ultraprime analogue of \cite[Proposition 1.5.9]{How2004}. The same strategy of proof generalizes to the ultraprime case, relying on the corresponding ingredients available in our setting, namely local (Proposition \ref{prop: locdualq}) and global (Proposition \ref{prop: patchedglobaldual}) duality for patched cohomology group, together with the description of the structure of $H^1(K_q,T)$ (and of $H^1(K_q,T_k)$) obtained in Proposition \ref{prop: ultraf+tr}. 
\end{proof}
\end{lemma}

\begin{prop}
\label{prop: Sk}
Assume $(T,\FF,\mathbb{B}')$ is as above and that there exists an ultra-Kolyvagin system $\{\varkappa_{\mbf{r}}\}_{\mbf{r}\in\mathbb{M}'}$ for $(T,\FF,\mathbb{B}')$. Then $\varkappa_{\mbf{r},k}\in\CS^{k}(\mbf{r})$ for all $k\geq 1$ and for all $\mbf{r}\in\mathbb{M}'$.
\begin{proof}
The proof of \cite[Lemma 1.6.4]{How2004} generalizes immediately to this setting, replacing \cite[Proposition 1.5.9, Lemmas 1.6.2 and 1.6.3]{How2004} with (respectively) Lemmas \ref{lemma: new159}, \ref{lemma: Naomi3}, and \ref{lemma: new163}.
\end{proof}
\end{prop}

\begin{proof}[Proof of Theorem \ref{Kolyclassicalbound}]
Remark \ref{rmk: H1free} and Lemma \ref{lemma: Naomi1} imply that if $\varkappa_{\mbf{r}_0}\neq 0$, then $m_{\mbf{r}_0}\geq 1$. Moreover, if $m_{\mbf{r}_0}\geq 2$, we know that $\CS^k(\mbf{r}_0)=(0)$ for all $k\ge 1$, and hence, by Proposition \ref{prop: Sk}, $\varkappa_{\mbf{r}_0,k}=0$ for all $k\ge 1$, so $\varkappa_{\mbf{r}_0}=0$, contradicting the hypothesis that $\varkappa_{\mbf{r}_0}\neq 0$. Thus, $m_{\mbf{r}_0}=1$. In this case, for $k\gg 0$, $\lambda_{\mbf{r}_0}(k)\equiv \mathrm{length}_\OO(M(\mbf{r}_0))=:\lambda_{\mbf{r}_0}$, so $\varkappa_{\mbf{r}_0,k}\in\varpi^{\lambda_{\mbf{r}_0}}H^1_{\FF(\mbf{r}_0)}(K,T_k)$ for $k\gg 0$. It follows that $\varkappa_{\mbf{r}_0}\in\varpi^{\lambda_{\mbf{r}_0}} H^1_{\FF(\mbf{r}_0)}(K,T)$, i.e.,
\[
\mathrm{length}_\OO(M(\mbf{r}_0))\leq \mathrm{length}\big(H^1_{\FF(\mbf{r}_0)}(K,T)/\langle\kappa_{\mbf{r}_0}\rangle\big).
\]
This completes the proof.
\end{proof}

\subsection{Modified ultra-Kolyvagin systems}
\label{subsec: modifiedultra}
In \cite{MZ2026}, Mastella and the second named author introduce a modification of the usual definition of (classical) Kolyvagin systems, in order to solve some issues related to the application of Kolyvagin's method in the anticyclotomic setting. Here, we present a generalisation of this theory in the ultra-Kolyvagin setting. The main result (Theorem \ref{mod-Kolyclassicalbound}) is an analogue (and, in fact, a strengthening) of Theorem \ref{Kolyclassicalbound}, and will be extensively used in the next sections.

As in the previous subsection, let $(T,\FF,\mathbb{B}')$ be an ultra-Selmer triple, with $S_\FF$ stable under the action of $\tau$, that satisfies Assumption \ref{assT}. For every couple $(\mbf{r}, q)\in\mathbb{M}'\times\mathbb{B}'$ with $q\notin\mbf{r}$, fix an $\OO$-automorphism $\chi_{\mbf{r},q}$ of $T$, which induces $\OO/\varpi^k$-automorphisms of $T_k$, to be denoted with the same symbol. Then, one can modify the finite-singular isomorphisms \eqref{finitesingq} into
\begin{equation*}
    \phi^\fs_{q,k}(\chi_{\mbf{r},q}): H^1_f(K_q,T_k)\xrightarrow[\cong]{\alpha_q} T_k\xrightarrow[\cong]{\chi_{\mbf{r},q}} T_k\xleftarrow[\cong]{\beta_q}H^1_\sing(K_q,T_k)
\end{equation*}
for all $k\in\Z_{\ge 1}\cup\{\infty\}$.

\begin{defi}
\label{defi: mod-ultrakolysystem}
A \emph{$\{\chi_{\mbf{r},q}\}$-ultra-Kolyvagin system} for an ultra-Selmer triple $(T,\FF,\mathbb{B}')$ is a collection of classes
\[
\varkappa_{\mbf{r}}\in H^1_{\FF(\mbf{r})}(K,T)
\]
for all $\mbf{r}\in\mathbb{M}'$ such that
\begin{equation}
\label{modultraKolycond}
\pr_\sing\circ \loc_q (\varkappa_{\mbf{r}\cup\{q\}})=\phi^\fs_q(\chi_{\mbf{r},q})\circ \loc_q (\varkappa_\mbf{r})
\tag{modUK}
\end{equation}
holds for every $\mbf{r}\in\mathbb{M}'$ and $q\in\mathbb{B}'$, $q\notin\mbf{r}$.
\end{defi}

Other than generalising Theorem \ref{Kolyclassicalbound} to \emph{modified} Kolyvagin systems, we would like to treat the case when $\mathbb{B}'$ is not cofinite in $\mathbb{B}$. In the proof of Theorem \ref{Kolyclassicalbound}, this is only used to prove Lemma \ref{lemma: Naomi3}. This is why we give the following definition.

\begin{defi}\label{def:good-kol-ultra}
A set $\mathbb{B}'$ of Kolyvagin ultraprimes as in Definition \ref{def: goodultra} is \emph{good} if, for $k\gg 0$, the following property holds: given $c^\pm\in H^1(K,\bar{T})^\pm$, there exist infinitely many $\ell\in\mathcal{B}'_k$ such that
\[
c^{\pm}\neq 0\Rightarrow \mathrm{loc}_\lambda (c^\pm)\neq 0,
\]
where $\lambda=\ell\OO_K$. The ultra-Selmer structure $(T,\FF,\mathbb{B}')$ is \emph{good} if $\mathbb{B}'$ is good.
\end{defi}

\begin{teo}
\label{mod-Kolyclassicalbound}
Let $(T,\FF,\mathbb{B}')$ be a good ultra-Selmer triple satisfying Assumption \ref{assT}. Assume that there exists a $\{\chi_{\mbf{r},q}\}$-ultra-Kolyvagin system $\{\varkappa_{\mbf{r}}\}_{\mbf{r}\in\mathbb{M}'}$ for $(T,\FF,\mathbb{B}')$ such that $\kappa_{\mbf{r}_0}\neq 0$ for some $\mbf{r}_0\in\mathbb{M}'$. Then $H^1_{\FF(\mbf{r}_0)}(K,T)$ is a free $\OO$-module of rank one. Moreover, there exists a finite length $\OO$-module $M(\mbf{r}_0)$ such that
\[
H^1_{\FF(\mbf{r}_0)}(K,A)\cong E/\OO\oplus M(\mbf{r}_0)\oplus M(\mbf{r}_0)
\]
and $\mathrm{length}_\OO(M(\mbf{r}_0))\leq \mathrm{length}_\OO\big(H^1_{\FF(\mbf{r}_0)}(K,T)/\langle\kappa_{\mbf{r}_0}\rangle\big)$.
\end{teo}
\begin{proof}
We argue exactly as in the proof of Theorem \ref{Kolyclassicalbound}. There, the finite-singular isomorphism is only used to say that a class $\mathbf{c}\in H^1_f(K_q,T_k)$ is zero if and only if $\phi_{q,k}^{\fs}(\mathbf{c})\in H^1_{\sing}(K_q,T_k)$ is zero. This property still holds if we replace $\phi_{q,k}^{\fs}$ with its twisted version $\phi_{q,k}^{\fs}(\chi_{\mathbf{r},q})$. As already recalled, the analog of Lemma \ref{lemma: Naomi3} is the only point where the assumption that $(T,\FF,\mathbb{B}')$ is \emph{good} is needed.
\end{proof}

\section{From anticyclotomic Euler systems \emph{à la Kolyvagin} to ultra-Kolyvagin systems}
\label{section: fromEStoKS}
\subsection{Anticyclotomic Euler systems}
\label{subsec: acKoly}
In this section, we introduce the notion of anticyclotomic Euler system \emph{à la Kolyvagin}, modifying slightly the axiomatization given by Mastella and the second-named author in \cite{MZ2026} (and the references given therein). 

\medskip
Let $K^{\ac}$ denote the anticyclotomic $\Z_p$-extension of $K$, with $\Gamma^{\ac}:=\Gal(K^{\ac}/K)$. Fix a topological generator $\gamma_{\ac}\in\Gamma^{\ac}$ and let $\Lambda^\ac:=\OO[\![\Gamma^\ac]\!]$ denote the Iwasawa algebra. 

\medskip 
Keep denoting by $E$ a finite extension of $\Q_p$ and by $\OO$ its valuation ring. In what follows, we work with representations $T$ of the form $T=\mathcal{T}\otimes\chi^{-1}$, where $\mathcal{T}$ is a free $\OO$-module of rank $2$ carrying a $G_{\Q}$-action and $\chi$ is a $p$-adic character of $G_K$ factoring through $\Gamma^\ac$ and with values in a finite extension $E_\chi$ of $E$. Up to enlarging $E$, we assume that $E_\chi=E$, unless otherwise stated. 

As before, we also assume that $\TT$ is almost everywhere unramified and we let $S'$ be the set of primes of $K$ such that $\TT|_{G_K}$ is unramified outside $S'$. We also write $S=S'\cup\{\frk{p}\mid p\}$, and notice that $T$ is unramified outside $S$. Assumption \ref{assK} is always enforced. Let $\mathcal{B}=\mathcal{B}_{\TT}=\mathcal{B}_T$ denote the set of rational primes $\ell$ that are inert in $K$ and do not lie in $S$ and $\mathcal{M}$ be the set of squarefree products of elements of $\mathcal{B}$. By class field theory, the primes of $\mathcal{B}$ are totally split in $K^\mathrm{ac}/K$. Moreover, we assume that:
\begin{enumerate}[(i)]
    \item the residual representation $\TT/\varpi\TT$ is absolutely irreducible as $G_K$-representation;
    \item $\mathcal{V}:=\mathcal{T}\otimes_\OO E$ is an odd $G_\Q$-representation;
    \item $\det(\Frob_\ell|\TT)=\ell$ for all $\ell\in\mathcal{B}$;
    \item $\TT$ is conjugate self-dual as $G_K$-representation, in the sense of condition H.4*) of \S \ref{subsec: Kolyultra}.
\end{enumerate} 

\begin{rmk}
\label{rmk:howard-holds}
It follows immediately that condition H.1) of Assumption \ref{assT} and conditions H.4*) and H.5*) of \S \ref{subsec: Kolyultra} hold true for $T=\TT\otimes\chi^{-1}$, since $\chi$ will automatically be trivial modulo $\varpi$ ($\chi$ modulo $\varpi$ has $p$-power order and $\mbf{k}^\times=(\OO/\varpi)^\times$ has cardinality coprime to $p$).
\end{rmk}

\begin{rmk}
In practice, we aim at working with $G_\Q$-representations of the form $\TT=\TT_p(\EE)$ for $\EE$ an elliptic curve over $\Q$ (where $\TT_p(\EE))$ is the $p$-adic Tate module of $\EE$), or, more generally, $\mathcal{T}=\TT_p(f)$, where $\TT_p(f)$ is the self-dual twist of the $G_\Q$-representation attached to a modular newform $f\in S_k(\Gamma_0(N))$ for some even integer $k\geq 2$ and $N\in\Z_{\geq 1}$. It should not be too difficult to adapt our discussion to the slightly more general scenario where $T$ can be replaced with $\TT\otimes\eta$, where $\eta$ is any anticyclotomic character of $G_K$ (not necessarily factoring through $\Gamma^\ac$) of finite order and residually trivial.
\end{rmk}

\medskip
Fix a classical Selmer structure $\FF_m$ (resp.~$\FF$) on $H^1(K[m],T)$ for all $m\in\mathcal{M}$ (resp.~on $H^1(K,T)$)), supported on the primes of $K[m]$ lying above $S$ (resp.~supported on $S$) and compatible under corestriction. Fix a set $\mbf{u}=\{u_\ell\}_{\ell\in\mathcal{B}}\subset\OO^\times$ and define a set $\mbf{a}=\{a_\ell\}_{\ell\in\mathcal{B}}\subset\OO$ by the assignment
\[
\mathrm{Trace}(\Frob_\ell\mid \TT)=u_\ell a_\ell.
\]

\begin{defi}[cf. {\cite[Definition 2.18]{MZ2026}}]
\label{defi: tameacES}
A \emph{(tame) anticyclotomic Euler system} for the pair $(T,\{\FF_m\}_{m\in\mathcal{M}})$ and relative to the set $\mbf{a}$ is a collection $\{c_m\}_{m\in\mathcal{M}}$ of classes 
\[
c_m\in H^1_{\FF_m}(K[m],T)
\]
such that whenever $m\ell\in\mathcal{M}$ (with $\ell$ prime), we have:
\begin{itemize}
    \item [($E_1$)] $\cores_{K[m]}^{K[m\ell]}c_{m\ell}=a_\ell\cdot c_m$;
    \item [($E_2$)] $\mathrm{loc}_{\lambda_{m\ell}}c_{m\ell}=\res_{K[m]_{\lambda_m}}^{K[m\ell]_{\lambda_{m\ell}}}\big(\Frob_\ell (\mathrm{loc}_{\lambda_m}c_m)\big)$ in $H^1(K[m\ell]_{\lambda_{m\ell}},T)$ for every prime $\lambda_{m\ell}$ of $K[m\ell]$ above $\ell$ and setting $\lambda_m=\lambda_{m\ell}\cap K[m]$.  
\end{itemize}
\end{defi}

If $\{c_m\}_{m\in\mathcal{M}}$ is a tame anticyclotomic Euler system for $(T,\{\FF_m\}_{m\in\mathcal{M}})$, we will denote by $c_K:=\cores_K^{K[1]}c_1$ the base class of the Euler system. Moreover, if $k\geq 1$, we let $c_{m,k}$ denote the image of $c_m$ in $H^1(K[m],T_k)$.

\begin{rmk}
\label{rmk: Frobellaction}
    In the notation of the previous definition, since $\chi$ is anticyclotomic and $\lambda=\ell\OO_K$ is totally split in $K^\ac/K$, we have that $\chi|_{G_{K_\lambda}}$ is trivial, so that $G_{\Q_\ell}$ acts naturally on $T$ and, in particular, the action of $\Frob_\ell$ on $H^1(K[m]_{\lambda_m},\TT\otimes\chi^{-1})=H^1(K[m]_{\lambda_m},\TT)$ occurring in ($E_2$) makes sense.
\end{rmk}

\subsection{Kolyvagin's derivatives and ultra-Kolyvagin classes}\label{sec:koly-derivatives}
Starting from an anticyclotomic Euler system for the pair $(T,\{\FF_m\}_{m\in\mathcal{M}})$ as above, one can define Kolyvagin derivative classes, following, for instance, the recipe in \cite[Definition 2.34]{MZ2026}. We briefly explain how to adapt the machinery of Kolyvagin derivatives to our case. 

\medskip
For $\ell\in\mathcal{B}$, let $\sigma_\ell$ denote our fixed generator of $G_\ell$. Set $D_\ell:=\sum_{i=1}^\ell i\sigma_\ell^i\in\OO[G_\ell]$. For $m\in\mathcal{M}$, write $G_m:=\prod_{\ell\mid m}G_\ell\cong\Gal(K[m]/K[1])$, and define $D_m:=\prod_{\ell\mid m} D_\ell\in\OO[G_m]$. For every $k\ge 1$, denote by $\mathcal{B}_k=\mathcal{B}_{T,k}$ the set of $k$-Kolyvagin primes for $T$ and by $\mathcal{M}_k=\mathcal{M}_{T,k}$ the set of squarefree products of elements of $\mathcal{B}$.

\begin{lemma}
\label{lemma: tracecong}
In the above setting, for every $\ell\in\mathcal{B}_k$, we have that
\[
\mathrm{Trace}(\Frob_\ell|\TT)\equiv 0\mod \varpi^k.
\]
\begin{proof}
Let $\ell\in\mathcal{B}_k$ and $\lambda=\ell\OO_K$. We have already observed that $T|_{G_{K_\lambda}}=\VV|_{G_{K_\lambda}}$, so that we can endow $T$ with a natural $G_{\Q_\ell}$-action, cf. Remark~\ref{rmk: Frobellaction}. We know that complex conjugation acts on $\TT$ with characteristic polynomial $X^2-1$. Since $\Frob_\ell$ is conjugate to complex conjugation in $\Gal(F_k/\Q)$ (where recall that $F_k$ denotes the Galois closure over $\Q$ of the Galois extension of $K$ cut out by $T_k$), we see that the characteristic polynomial for the (extended) action of $\Frob_\ell$ on $T|_{G_{K_{\lambda}}}$ must be congruent to $X^2-1$ modulo $\varpi^k$. Since the extended action of $G_{\Q_\ell}$ on $T|_{G_{K_{\lambda}}}$ coincides with the (unramified) action of $G_{\Q_\ell}$ on $\TT$, the result follows by comparing traces.
\end{proof}
\end{lemma}

\begin{lemma}
Let $\{c_m\}_{m\in\mathcal{M}}$ be an anticyclotomic Euler system for the pair $(T,\{\FF_m\}_{m\in\mathcal{M}})$ (relative to the set $\mbf{a}$). Then, if $m\in\mathcal{M}_k$, it holds that $D_m(c_{m,k})\in H^1(K[m],T_k)^{G_m}$.
\begin{proof}
It is clearly enough to show that $(\sigma_\ell-1)D_m(c_{m,k})=0$ in $H^1(K[m],T_k)$ for all primes $\ell\mid m$. Using the easily checked telescopic identity
\[
(\sigma_\ell-1)D_\ell=\ell+1-\mathrm{Norm}_\ell\qquad\text{with}\quad\mathrm{Norm}_\ell=\sum_{i=0}^\ell\sigma_\ell^i,
\]
and the fact that $\ell+1\equiv 0\mod\varpi^{k}$ (see Lemma \ref{lem:arithmetic-congruence-lambda}), one is left to prove that
\[
\cores_{K[m/\ell]}^{K[m]}(c_{m,k})=0.
\]
Since, by Lemma \ref{lemma: tracecong}, we deduce that $\varpi^k\mid a_\ell$, the claim follows from condition $(E_1)$ in Definition \ref{defi: tameacES}.
\end{proof}
\end{lemma}

The residual irreducibility of $T$ (cf.~Remark \ref{rmk:howard-holds})) implies (cf.~\cite[Lemma 2.17]{MZ2026}) that $H^0(K[m],T_k)=0$ for all $k\in\Z_{\geq 1}\cup\{\infty\}$ (recall $T_\infty=T$) and $m\in\mathcal{M}\cup\{0\}$ (recall $K[0]=K$). In particular, the restriction map
\[
\mathrm{res}_{K[1]}^{K[m]}:H^1(K[1],T_k)\to H^1(K[m],T_k)^{\Gal(K[m]/K[1])}
\]
is an isomorphism for all $m\in\mathcal{M}_T$. This leads to the following.

\begin{defi}
Let $\{c_m\}_{m\in\mathcal{M}}$ be an anticyclotomic Euler system for the pair $(T,\{\FF_m\}_{m\in\mathcal{M}})$ (relative to the set $\mbf{a}$). Then, if $m\in\mathcal{M}_k$, we define the so-called \emph{Kolyvagin derivative classes}
\[
\kappa_{m,k}:=\cores^{K[1]}_K\Big(\mathrm{res}_{K[1]}^{K[m]}\Big)^{-1}\big(D_m(c_{m,k})\big)\in H^1(K,T_k).
\]
\end{defi}


\medskip
The same proof as in Proposition 2.35 of \emph{op.~cit.}~shows that the classes $\kappa_{m,k}$ are unramified at primes away from $m$ and $S$ and satisfy the transverse condition at primes dividing $m$. We will denote by $H^1_{\FF(m)_{\mathrm{rel}}}(K,T_k)$ the Selmer group where we impose the transverse condition at primes $\ell\mid m$, no condition at primes above those in $S$ and the unramified condition elsewhere, so that $\kappa_{m,k}\in H^1_{\FF(m)_{\mathrm{rel}}}(K,T_k)$. 

\begin{rmk}
For the primes $\frk{q}\in S\backslash\{\frk{p}\mid p\}$, one can typically check local conditions satisfied by the derivative classes with \emph{ad hoc} arguments. Note that, for the moment, we are not able to say anything about the local properties of $\kappa_{m,k}$ at primes dividing $p$. 
\end{rmk}

\begin{defi}
Let $e=e(E/\Q_p)$ denote the ramification index of $E$ over $\Q_p$. For $j\in\Z_{\geq 1}$, we define 
\[
\mathcal{L}_j=\mathcal{L}_{T,j}:=\{\ell\in\mathcal{B}_{ej}| (1+\ell\pm a_\ell)/p^j\in(\OO/p^j)^\times\text{ and }(1+\ell\pm u_\ell a_\ell)/p^j\in(\OO/p^j)^\times\}.
\]
\end{defi}

\begin{prop}
\label{prop: infinitegoodKoly}
In the above setting, we have that $\mathcal{L}_j$ is an infinite subset of $\mathcal{B}_{ej}$ for any $j\gg 0$.
\end{prop}
\begin{proof}
Fix an isomorphism $\TT\cong\OO^{\oplus 2}$ and let $\rho: G_\Q\to\GL_2(\OO)$ denote the representation describing the $G_\Q$-action on $\TT$ via this isomorphism.
Note that, since we are assuming that $\det(\Frob_\ell|\VV)=\ell$ for all $\ell\in\mathcal{B}=\mathcal{B}_\TT$, we deduce (by Chebotarev) that $\det(\rho)$ coincides with the $p$-adic cyclotomic character $\chi_\cyc$ on the subset $\tau G_K$ of $G_\Q$. Since $\TT$ is also assumed to be odd as $G_\Q$-representation, we also have $\det(\rho)(\tau)=\chi_\cyc(\tau)$, therefore $\det(\rho)=\chi_\cyc$ as $G_\Q$-characters. In particular the image of $\det(\rho)$ is $\Z_p^\times$. A representation-theoretic argument relying on the absolute irreducibility of $\TT$ -- see Lemma \ref{lemma: biggishimage} below -- then allows to deduce that $1+p^{j_0}\Z_p\cdot \mathrm{I}_2\subseteq\rho(G_K)$ for some $j_0\geq 1$ (here $\mathrm{I}_2$ is the $2\times 2$ identity matrix).

Pick $j\geq j_0$ and let $s=1+p^j$. Since $p$ is odd, there exists $\sigma\in G_K$ such that $\rho(\sigma)=s^{1/2}\mathrm{I}_2$. Let $\gamma=\sigma\cdot\sigma^\tau=\sigma(\tau\sigma\tau)$. Then $\chi(\gamma)=1$ and $\rho(\gamma)=s \mathrm{I}_2$. Hence, $\gamma$ and $\tau\gamma\tau$ act trivially on $T/p^jT$, since $s-1\in p^j\OO=\varpi^{ej}\OO$. This means that $\gamma$ fixes $F_{ej}$ (the Galois closure of $K(T/p^jT)$ over $\Q$) pointwise, so that $\gamma\tau$ and $\tau$ are identified in $\Gal(F_{ej}/\Q)$.

Define $\mathcal{L}_{j,\gamma}$ to be the set of primes $\ell\in\mathcal{B}$ such that $\Frob_\ell$ is conjugate to $\gamma\tau$ in the composite field $L_j:=F_{ej}\cdot \Q(\TT/\varpi^{ej+1}\TT)$ (here $\Q(\TT/\varpi^{ej+1}\TT)$ is the Galois extension of $\Q$ cut out by $\TT/\varpi^{ej+1}\TT$). By Chebotarev, we know that the set $\mathcal{L}_{j,\gamma}$ is infinite. By construction, we see that $\mathcal{L}_{j,\gamma}\subseteq\mathcal{B}_{T,ej}$. We claim that $\mathcal{L}_{j,\gamma}\subseteq\mathcal{L}_j$ (this would conclude the proof of the Proposition).

Observe that, by construction, $\mathrm{Trace}(\rho(\gamma\tau))=0$ and $\det(\rho(\gamma\tau))=-s^2$ (recall $s=1+p^j$). Hence, for $\ell\in\mathcal{L}_{j,\gamma}$, we deduce that
\[
\mathrm{Trace}(\rho(\Frob_\ell))=u_\ell a_\ell\equiv 0\mod \varpi^{ej+1}
\]
and
\[
\det(\rho(\Frob_\ell))=\ell\equiv -(1+p^j)^2\mod \varpi^{ej+1}.
\]
Since $u_\ell\in\OO^\times$, we have $a_\ell\equiv 0\mod \varpi^{ej+1}$.

Hence (here we need again that $p$ is odd):
\[
v_\varpi(\ell+1\pm a_\ell)=v_\varpi( -2p^j-p^{2j})=ej,
\]
(where $v_\varpi$ is the $\varpi$-adic valuation) showing that $(\ell+1\pm a_\ell)/p^j\in(\OO/p^j)^\times$.

Arguing in the same way, we deduce that $(\ell+1\pm u_\ell a_\ell)/p^j\in(\OO/p^j)^\times$ for $\ell\in\mathcal{L}_{j,\gamma}$.
\end{proof}

\begin{lemma}
\label{lemma: biggishimage}
Let $L$ be a number field and let $\rho:G_L\to\GL_n(E)$ be an absolutely irreducible continuous representation of $G_L$. Assume the image of $\det(\rho)$ is an open subgroup of $\Q_p^\times$. Then there exists $j_0\geq 1$ such that $1+p^{j_0}\Z_p\cdot I_n\subseteq \rho(G_L)$, where $I_n$ is the $n\times n$ identity matrix.
\end{lemma}

\begin{proof}
Regard \(V=E^n\) as a \(\mathbf Q_p\)-vector space and let $H=\rho(G_L)\subseteq \Aut_{\Q_p}(V)$ (a compact $p$-adic Lie group). As $\Q_p[H]$-representation, $V$ is semisimple. In fact, the absolute irreducibility of $\rho$ gives $E\cdot \Q_p[H]=M_n(E)$. If $J$ is the Jacobson radical of $\Q_p[H]$, then $EJ$ is a nilpotent two-sided ideal of $M_n(E)$, hence trivial. Thus, $J=0$, $\Q_p[H]$ is semisimple and $V$ is semisimple as $\Q_p[H]$-representation.

Let $G$ be the algebraic group over $\Q_p$ defined as the Zariski closure of $H$ in the algebraic group $\mathrm{Res}_{E/\mathbf Q_p}\mathrm{GL}_{n,E}
\subseteq \mathrm{GL}_{\mathbf Q_p}(V)$. The tautological representation (induced by $\rho$) of $G$ on $V$ is faithful and semisimple. In fact, since the stabilizer of any $\mathbf Q_p$-linear subspace of $V$ is Zariski closed in $\mathrm{GL}_{\mathbf Q_p}(V)$, $H$ and $G$ have the same invariant subspaces.

Let $G^\circ$ denote the connected component of the identity in $G$. Its unipotent radical $R_u(G^\circ)$ is normal in $G$, so it acts trivially on every simple $G$-module, and hence on $V$. Since the representation of $G$ on $V$ is faithful, $R_u(G^\circ)=1$. Hence, by \cite[Proposition 19.17]{Milne2017}, $G^\circ$ is reductive. By \cite[Corollary 22.43]{Milne2017}, the finite-dimensional algebraic representations of $G$ are all semisimple.

The group $H$ is a compact $p$-adic analytic subgroup of $\GL_n(E)$. Its Lie algebra over $\Q_p$ is naturally a sub-Lie-algebra of  $M_n(E)=\mathrm{Lie}(\mathrm{Res}_{E/\mathbf Q_p}\mathrm{GL}_{n,E})$ stable under conjugation by $H$ (and hence also by $G$, once more because the stabilizer of $\mathfrak h$ under the algebraic conjugation action of $\mathrm{GL}_{\mathbf Q_p}(V)$ is Zariski closed). By our assumption that the image of $\det(\rho)$ is an open subgroup of $\Q_p^\times$, differentiating the determinant gives a surjective $G$-equivariant map
\[
\mathrm{tr}_E:\mathfrak h\twoheadrightarrow\Q_p=\mathrm{Lie}(\Q_p^\times),
\]
with trivial $G$-action on the target. Then \emph{loc. cit.} implies that $\mathrm{tr}_E$ splits as morphism of finite-dimensional algebraic $G$-representations. Therefore, there exists a $G$-invariant $X\in\mathfrak h$ with $\mathrm{tr}_E(X)=1$. Since $X$ commutes with $H$, absolute irreducibility of $\rho$ and the fact that $\mathrm{tr}_E(X)=1$ imply $X=1/n\cdot I_n$. Hence, $\mathbf Q_p I_n\subseteq\mathfrak h$.
The (local, $p$-adic) exponential map in a neighbourhood of $0$ yields $1+p^{j_0}\mathbf Z_p\cdot I_n\subseteq H$ for sufficiently large $j_0$.
\end{proof}

\begin{defi}
\label{defi: goodKoly}
In what follows, we set $\mathcal{B}'_k:=\bigcup_{j\geq\lceil k/e\rceil}\mathcal{L}_j\subseteq\mathcal{B}_k$. If $\ell\in\mathcal{B}'_k$, we let $j(\ell)\in\Z_{\geq 1}$ be the unique integer such that $\ell\in\mathcal{L}_j$. We also write $\mathbb{B}'$ to denote the resulting set of Kolyvagin ultraprimes $q=[q_n]_{n\ge 1}$ such that, for every $k\geq 1$, $q_n\in\mathcal{B}'_k$ for $\UU$-many $n$'s, cf.~Definition \ref{def: goodultra}.
\end{defi}

\begin{prop}
\label{prop: B'good}
Assume, moreover, that condition H.2) of Assumption \ref{assT} holds for $T$. Then the set $\mathbb{B}'$ is a good set of Kolyvagin ultraprimes for $T$, in the sense of Definition \ref{def:good-kol-ultra}.
\end{prop}
\begin{proof}
Let $c^\pm\in H^1(K,T_1)^\pm$. We have to prove that, for $k\gg 0$, there are infinitely many primes $\ell\in\mathcal{B}'_k$ (as defined above) such that:
\[
c^\pm\neq 0\quad\Rightarrow\quad \mathrm{loc}_\lambda(c^\pm)\neq 0.
\]
We assume that both $c^+$ and $c^-$ are non-zero, the other cases being analogous. We adapt the proof of \cite[Lemma 1.6.2]{How2004} and \cite[Lemma 2.39]{MZ2026}, resuming the notation of the proof of Proposition \ref{prop: infinitegoodKoly}. Let $F_{ej}$ be the Galois closure (over $\Q$) of $K(T_{ej})$, for $j\geq j_0$. Let also $\gamma\in G_K$ and $L:=L_j$ be as in the proof of Proposition \ref{prop: infinitegoodKoly}. Clearly $L$ is contained in $F(\mu_{p^\infty})$, where $F$ is the field of Condition H.2) of Assumption \ref{assT} (in fact, $L\subseteq F_{ej+1}$). In particular, restriction
\[
H^1(K,T_1)\to H^1(L,T_1)^{\Gal(L/K)}=\Hom(G_{L},T_1)^{\Gal(L/K)}
\]
is injective, so we view $c^\pm$ as nontrivial group homomorphisms $f^\pm: G_L\to T_1$. Let $E=E_j$ be the smallest extension of $L$ cut out by $c^\pm$ and Galois over $\Q$ and write $G=\Gal(E/L)$. We write $\bar{f}^\pm: G\to T_1$ for the induced group homomorphisms. Lemma \ref{lemma: techB'good} below shows that 
\[
(\bar{f}^+,\bar{f}^-): G\to T_1\oplus T_1
\]
is injective. This implies $G$ is an $\mathbb{F}_p$-vector space with an action of $\Gal(L/\Q)$. In particular (since $p$ is odd) we can decompose $G=G^+\times G^-$ according to the action of complex conjugation $\tau$. As in the proof of \cite[Lemma 1.6.2]{How2004}, Conditions H.1) and H.5*), together with the fact that $c^\pm$ are $\tau$-eigenclasses, imply that $\bar{f}^\pm(G^+)\subseteq T_1^\pm$ and that $\bar{f}^{+}:G^+\to T_1^+$ and $\bar{f}^{-}:G^+\to T_1^-$ are both nontrivial, with kernel of codimension $\geq 1$ (over $\mathbb{F}_p$). 

\medskip
Lemma \ref{lemma: techB'good} below also shows that there exists $\sigma\in G^+$ such that $c^{\pm}((\sigma\gamma\tau)^2)\neq 0$, where we implicitly fix cocycle representatives for $c^\pm$, as cocycles for the group $\Gal(E/K)$.

Hence, we are led to consider the set $\mathcal{L}_{j,\gamma,\sigma}$ of primes $\ell\in\mathcal{B}$ unramified in $E$ and such that $\Frob_\ell$ is conjugate to $\sigma\gamma\tau$ in $\Gal(E/\Q)$. By Chebotarev, we know that $\mathcal{L}_{j,\gamma,\sigma}$ is infinite. Since $\sigma$ restricts to the identity on $L$, we see that (again with the notation of the proof of Proposition \ref{prop: infinitegoodKoly}$) \mathcal{L}_{j,\gamma,\sigma}\subseteq\mathcal{L}_{j,\gamma}\subseteq\mathcal{B}'_{ej}$. On the other hand, for $\ell\in \mathcal{L}_{j,\gamma,\sigma}$, we see that $c^\pm(\Frob_\ell^2)\neq 0$ by construction. Let $\lambda$ be the prime of $K$ above $\ell$. By construction, we have $\loc_\lambda(c^\pm)\in H^1_f(K_\lambda,T_1)$. Exploiting the identification $H^1_f(K_\lambda,T_1)\cong T_1$ (given by evaluation at $\Frob_\lambda$), we see that $c^\pm(\Frob_\lambda)=c^\pm(\Frob_\ell^2)\neq 0$ implies that $\mathrm{loc}_\lambda(c^\pm)\neq 0$.
\end{proof}

\begin{lemma}
\label{lemma: techB'good}
With the notation as in the proof of Proposition \ref{prop: B'good}, the morphism 
\[
(\bar{f}^+,\bar{f}^-): G\to T_1\oplus T_1
\]
is injective, and there exists $\sigma\in G^+$ such that $c^{\pm}((\sigma\gamma\tau)^2)\neq 0$   
\end{lemma}
\begin{proof}
Let $N=\Ker(f^+)\cap\Ker(f^-)\subseteq G_L$. By the cocycle condition, $N$ is normal in $G_K$, and we claim that it is normal in $G_\Q$, so that $E$ is the fixed field of $\bar{\Q}$ under $N$. This implies the injectivity of $(\bar{f}^+,\bar{f}^-)$.

To check the normality of $N$ in $G_\Q$, we are left to see that $N$ is stable under conjugation by $\tau$. But $c^\pm$ were chosen to be $\tau$-eigenclasses, so $f^\pm(\tau a\tau^{-1})=\pm\tau f^\pm(a)$ for all $a\in G_L$ and $N$ is stable under conjugation by $\tau$.

For the existence of $\sigma\in G^+$ with the required properties, note that $\gamma$ acts trivially on $G$ by conjugation. Indeed, for $a\in G$, $\bar{f}^\pm(\gamma^{-1}a\gamma)=\bar{f}^\pm(a)$, since $\gamma$ acts trivially on $T_1$, and the injectivity of $(\bar{f}^+,\bar{f}^-)$ shows that $\gamma^{-1}a\gamma=a$ in $G$.

In particular, for every $g\in G^+$, we have $(g\gamma\tau)^2=g^2(\gamma\tau)^2$ in $\Gal(E/\Q)$.

Write $d^\pm=c^\pm((\gamma\tau)^2)$. Hence (since $G$ acts trivially on $T_1$),
\[
c^\pm((g\gamma\tau)^2)=2\bar{f}^\pm(g)+d^\pm\text{ for all $g\in G^+$.}
\]
We thus want to be able to choose $\sigma\in G^+$ such that $2\bar{f}^\pm(\sigma)+d^\pm\neq 0$. The sets 
\[
\{g\in G^+\mid 2\bar{f}^\pm(g)+d^\pm= 0\},
\]
if not empty, are translates of $\Ker(\bar{f}^\pm)$, so they have cardinality at most $|G^+|/p$ and, since $p$ is odd, their union has cardinality strictly smaller than $|G^+|$. Any $\sigma$ lying in the complement of these two sets in $G^+$ has the required property.    
\end{proof}

\begin{rmk}
\label{automorphismsTk}
If $\ell\in\mathcal{B}'_k$ and we view $T$ as $G_{\Q_\ell}$-module for the extended action, then 
\[
\varphi_{\ell,k}:=\frac{(\ell+1)\Frob_\ell- a_\ell}{p^{j(\ell)}}\quad\text{and}\quad \psi_{\ell,k}:=\frac{(\ell+1)- u_\ell a_\ell\Frob_\ell}{p^{j(\ell)}}
\]
define $\OO/\varpi^k\OO$-linear automorphisms of $T_k$. Moreover, if $\ell\in\mathcal{B}'_{k+1}$, then $\varphi_{\ell,k+1}\mod\varpi^k$ (resp. $\psi_{\ell,k+1}\mod\varpi^k$) is equal to $\varphi_{\ell,k}$ (resp. $\psi_{\ell,k}$).
\end{rmk}

\begin{lemma}
\label{phiqpsiq}
Let $q=[q_n]_\alln\in\mathbb{B}'$. Then the families of automorphisms $\varphi_{q_n,k}$ (resp.~$\psi_{q_n,k}$) induce unique $\OO$-linear automorphisms $\varphi_q$ (resp.~$\psi_q$) of $T$, characterized by the property that, for every $k\geq 1$, $\varphi_q =\varphi_{q_n,k}\mod\varpi^k$ (resp.~$\psi_q =\psi_{q_n,k}\mod\varpi^k$) for $\UU$-many $n$'s.
\begin{proof}
Fix $k\geq 1$ and work only with $\varphi_{q_n,k}$ (the other case is treated in the same way). Since $\Aut_{\OO/\varpi^k\OO}(T_k)$ is a finite group, there exists a unique $\varphi_{q,k}\in\Aut_{\OO/\varpi^k\OO}(T_k)$ such that $\varphi_{q,k}=\varphi_{q_n,k}$ for $\UU$-many $n$'s. By Remark \ref{automorphismsTk}, we deduce immediately that the $\varphi_{q,k}$'s are compatible under the projection maps $T_{k+1}\to T_k$, and thus afford an $\OO$-linear automorphism $\varphi_q$ of $T$ with the required property.
\end{proof}
\end{lemma}

Now let $\mbf{r}:=\{q^{(1)},\dots,q^{(t)}\}\in\mathbb{M}'$. Recall that this means that $\mbf{r}$ is a finite set of pairwise distinct \emph{good} Kolyvagin ultraprimes $q^{(i)}\in\mathbb{B}'$ (see Definition \ref{defi: goodKoly}). Write $q^{(i)}=[q_n^{(i)}]_\alln$ for $i=1,\dots,t$. Set $r_n:=\prod_{i=1}^t q_n^{(i)}$ and $\mbf{r}_n:=\{q_n^{(1)},\dots,q_n^{(t)}\}$. Since by construction $r_n\in\MM'_{k}$ for $\UU$-many $n$'s, the Kolyvagin derivative class
\[
\kappa_{r_n,k}\in H^1_{\FF(r_n)_\mathrm{rel}}(K^{S\cup \mbf{r}_n}/K, T_k)
\]
is defined for $\UU$-many $n$'s, affording a unique class
\[
\varkappa_{\mbf{r},k}\in H^1_{\FF(\mbf{r})_\mathrm{rel}}(K^{S\cup\mbf{r}}/K,T_k),
\]
where $H^1_{\FF(\mbf{r})_\mathrm{rel}}(K^{S\cup\mbf{r}}/K,T_k)$ is the patched Selmer group where one imposes the transverse local conditions at $q^{(i)}$ for $i=1,\dots,t$, the unramified local condition away from $S$ and the relaxed condition at $S$.

\medskip
Note that here we are slightly abusing notation, since by $S\cup\mbf{r}_n$ (resp.~$S\cup\mbf{r}$) we really mean the union of $S$ with the set of primes of $K$ dividing the rational primes in $\mbf{r}_n$ (resp.~the set of ultraprimes of $K$ given by the constant ultraprimes underlying the primes in $S$ and the ultraprimes of $K$ lying above the $q^{(i)}$'s).

\medskip
The same observations as in \cite[Proof of Theorem 2.30]{MZ2026} show that the Kolyvagin classes $\kappa_{m,k}$ are compatible as $k$ varies (whenever this makes sense), so that the same holds for the classes $\varkappa_{\mbf{r},k}$.

\begin{defi}
\label{defi: ultraKolyclass}
With the above notation, we let
\[
\varkappa_{\mbf{r}}\in H^1_{\FF(\mbf{r})_\mathrm{rel}}(K^{S\cup\mbf{r}}/K, T)=\varprojlim_{k}H^1_{\FF(\mbf{r})_\mathrm{rel}}(K^{S\cup\mbf{r}}/K,T_k)
\]
be the element defined by the compatible sequence $(\varkappa_{\mbf{r},k})_{k\geq 1}$. We call it the \textit{ultra-Kolyvagin class} associated with $\mbf{r}$.
\end{defi}

We write $\mbf{1}$ for the empty set of ultraprimes and $\varkappa_{\mbf{1}}=(\varkappa_{\mbf{1},k})_{k\geq 1}\in  H^1(K^S/K,T)$ for the corresponding ultra-Kolyvagin class. Note that in this case the group $H^1(K^S/K,T)$ is a classical cohomology group (since $S$ consists entirely of constant ultraprimes) and, by construction, $\varkappa_{\mbf{1}}$ coincides with the base class $c_K$ of the anticyclotomic Euler system (cf.~\cite[Theorem 2.30]{MZ2026}).

\begin{prop}
For every $q\in\mathbb{B}'$, there exists an $\OO$-linear automorphism $\chi_q$ of $T$ such that, for all $\mbf{r}\in\mathbb{M}'$ with $q\notin\mbf{r}$, it holds
\[
    \pr_\sing\circ \loc_q (\varkappa_{\mbf{r}\cup\{q\}})=\phi^\fs_{q}(\chi_{q})\circ \loc_q (\varkappa_\mbf{r}),
\]
with $\phi^\fs_{q}(\chi_{q})$ as in §\ref{subsec: modifiedultra}. In particular, the collection of ultra-Kolyvagin classes $\{\varkappa_\mbf{r}\}_{\mbf{r}\in\mathbb{M}'}$ is a modified ultra-Kolyvagin system for the triple $(T,\FF_{\mathrm{rel}},\mathbb{B}')$.
\end{prop}
\begin{proof}
Let $\mbf{r}=\{q^{(1)},\dots,q^{(t)}\}\in\mathbb{M}'$ with $q^{(i)}=[q^{(i)}_n]_{\alln}$, let $q=[q_n]_{\alln}\in\mathbb{B}'\setminus\mbf{r}$ and fix $k\ge 1$. Set also $r_n:=\prod_{i=1}^t q_n^{(i)}$. For $\UU$-many $n$, we have that $q_n\in\mathcal{B}_k'$ and that $q_n\nmid r_n$. Therefore, it is enough to prove that
\begin{equation}
\label{MZK2}
    \pr_\sing\circ \loc_{q_n} (\kappa_{r_nq_n,k})=\phi^\fs_{q,k}(\chi_{q})\circ \loc_q (\kappa_{r_n,k})
\end{equation}
in $H^1_{\sing}(K_{q_n},T_k)$ for all such $n$ and for some $\chi_q$. Setting $\chi_q:=\psi_q^{-1}\circ\varphi_q$ with the notation of Lemma \ref{phiqpsiq}, the previous relation was proved in \cite[Lemma 2.36]{MZ2026} under the stronger assumption that $T$ is a $G_\Q$-module. However, inspection of the abstract method described in Appendix A of \emph{loc.~cit.}~(in particular, the proof of the \emph{key formula} of Proposition A.2) shows that, to obtain \eqref{MZK2}, it is enough that $T$ carries an unramified $G_{\Q_{q_n}}$-action compatible with the $G_K$-action, and this is true in our setting thanks to Remark \ref{rmk: Frobellaction}.
\end{proof}

\subsection{Local properties of ultra-Kolyvagin classes at $p$}
\label{subsec: locatp}
In what follows, we restrict our attention to specific choices of Selmer structures.

\begin{constr}
\label{Selmeratp}
We define a (classical) Selmer structure $\FF[m]$ on $H^1(K[m],T)$ (with the convention that $K[0]=K$ and $\FF[0]=\FF$) as follows.

\medskip
If $p$ splits in $K$, fix $\frk{p}\mid p$ a prime of $K$ above $p$ and let $K_{\frk{p},\infty}$ denote the unramified $\Z_p$-extension of $K_\frk{p}$ (inside a fixed algebraic closure). Fix a $\Gal(K_{\frk{p},\infty}/K_\frk{p})$-invariant subspace $\frk{F}_\frk{p}\subseteq H^1(K_{\frk{p},\infty},V)$. Then for $m\in\mathcal{M}_T$ and for every $v\mid\frk{p}$ in $K[m]$, we know that all embeddings $K[m]_v\hookrightarrow\bar{\Q}_p$ factor through $K_{\frk{p},\infty}$. Since we assume that $\frk{F}_\frk{p}$ is Galois invariant, the preimage of $\frk{F}_{\frk{p}}$ in $H^1(K[m]_v,V)$ does not depend on the choice of embedding and we denote it by $H^1_{\FF_{\frk{p}}}(K[m]_v,V)$.

\medskip
If $p$ is inert in $K$, write $\frk{p}=p\OO_K$ and fix a subspace $\frk{F}_{\frk{p}}\subseteq H^1(K_\frk{p},V)$. Then, for every $m\in\mathcal{M}_T$, class field theory shows that $\frk{p}$ splits completely in $K[m]$, affording identifications $H^1(K_{\frk{p}},V)\cong H^1(K[m]_v,V)$ for all $v\mid\frk{p}$ in $K[m]$. In this case, we let $H^1_{\FF_\frk{p}}(K[m]_v,V)$ denote the subspace of $H^1(K[m]_v,V)$ corresponding to $\frk{F}_{\frk{p}}$ under the identification $H^1(K_{\frk{p}},V)\cong H^1(K[m]_v,V)$. 

\medskip
Finally, in either case ($p$ split or inert in $K$), we write $H^1_{\FF_{\frk{p}}}(K[m]_v,T)$ for the preimage of $H^1_{\FF_{\frk{p}}}(K[m]_v,V)$ inside $H^1(K[m]_v,T)$.

\medskip
We define a Selmer group $H^1_{\FF[m]}(K[m],T)\subseteq H^1(K[m],T)$ cut out by the following local conditions (only depending on the choice of $\frk{F}_\frk{p}$('s) made above)
\[
H^1_{\FF_v}(K[m]_v,T):=
\begin{cases}
H^1_{f}(K[m]_v,T) & \text{ if }v\mid\ell, \ell\neq p\\
H^1_{\FF_{\frk{p}}}(K[m]_v,T) & \text{ if }v\mid\frk{p}\mid p
\end{cases}.
\]

For places $v\nmid p$, $v$ lying above a place in $S$, the local condition $H^1_f(K[m]_v,T)$ means the preimage of $H^1_\ur(K[m]_v,V):=\Ker\big(H^i(K[m]_v, T)\to H^i(I[m]_v,T)\big)$ inside $H^1(K[m]_v,T)$, where $I[m]_v\subset G_{K[m]_v}$ is the inertia subgroup (cf. \cite[Definition 1.3.4]{Rub2000}).
    
\end{constr}

\begin{rmk}
For primes $v\nmid p$, $v$ lying above a prime in $S$, one could allow more freedom in the choice of local condition, depending on the setting and the envisaged applications. In this work, we focus on relaxing the type of local conditions at $p$, so we decided not to allow extra freedom for the local conditions at \emph{bad} primes away from $p$.   
\end{rmk}

If we adopt a Selmer structure of the kind described in Construction \ref{Selmeratp}, it is not clear that after applying Kolyvagin's derivative the resulting Kolyvagin classes will still satisfy the correct local conditions at primes above $p$, even if the Euler system classes lie in $H^1_{\FF[m]}(K[m],T)$. The striking advantage of working with ultra-Kolyvagin classes is the fact that, under suitable hypotheses, they will actually satisfy the correct local conditions at primes above $p$.

\medskip
Let $\frk{p}$ be a prime of $K$ above $p$. We write $\frk{p}$ also to denote the constant ultraprime of $K$ corresponding to $\frk{p}$. As explained in \S \ref{subsec: ultra Galois}, we have a restriction map
\[
\mathrm{loc}^{S\cup\mbf{r}}_\frk{p}:H^1(K^{S\cup\mbf{r}}/K, T)\to H^1(K_\frk{p},T),
\]
and it makes sense to wonder whether $\res^{S\cup\mbf{r}}_\frk{p}(\varkappa_{\mbf{r}})$ actually lies in $H^1_{\FF_\frk{p}}(K_\frk{p},T)$.

Following \cite[\S 6.4]{LZ2025}, we have the following.

\begin{prop}
\label{prop: loccondatp}
If $p$ splits in $K$, assume that $\frk{F}_\frk{p}\subseteq H^1(K_{\frk{p},\infty}, V)$ is closed for the Banach space topology. Then, in the above setting, we have
\[
\mathrm{loc}^{S\cup\mbf{r}}_\frk{p}(\varkappa_{\mbf{r}})\in H^1_{\FF_\frk{p}}(K_\frk{p},T)
\]
\begin{proof}
In the $p$-split case, the argument used to prove \cite[Theorem 6.8]{LZ2025} gives the result. When $p$ is inert, recall that, for all $m\in\mathcal{M}_T$ and all $v\mid\frk{p}$ in $K[m]$, it holds $K_\frk{p}=K[m]_v$. Hence, with the notation of the previous paragraphs, the usual Kolyvagin derivative class $\kappa_{r_n,k}$ admits for $\UU$-many $n's$ a lift $\tilde{\kappa}_{r_n,k}$ to $H^1(K^{S\cup\mbf{r}_n}/K,T)$ such that $\mathrm{loc}_\frk{p}(\tilde{\kappa}_{r_n,k})\in H^1_{\FF_{\frk{p}}}(K,T)$. Hence, 
\[\mathrm{loc}_\frk{p}(\varkappa_\mbf{r})\in H^1_{\FF_{\frk{p}}}(K_\frk{p},T)+\varpi^k H^1(K_\frk{p},T)
\]
for all $k\geq 1$, and the result follows immediately from the fact that
\[
\bigcap_{k\geq 1}\varpi^k\Big(\frac{H^1(K_\frk{p},T)}{ H^1_{\FF_{\frk{p}}}(K_\frk{p},T)}\Big)=0
\]
\end{proof}
\end{prop}

\begin{rmk}
We let $H^1_{\FF(\mbf{r})^p_\mathrm{rel}}(K^{S\cup\mbf{r}}, T)$ denote the patched Selmer group with the same local conditions as $H^1_{\FF(\mbf{r})_\mathrm{rel}}(K^{S\cup\mbf{r}}, T)$ away from $p$, and with the local conditions dictated by $\{\frk{F}_\frk{p}\}_{\frk{p}|p}$ at primes above $p$. Proposition \ref{prop: loccondatp} above shows that
\[
\varkappa_{\mbf{r}}\in H^1_{\FF(\mbf{r})^p_\mathrm{rel}}(K^{S\cup\mbf{r}}, T)
\]
for every finite set $\mbf{r}$ of distinct \emph{good} Kolyvagin ultraprimes. In particular, if one manages to show that $\loc_v^{S\cup\mbf{r}}(\varkappa_\mbf{r})$ lies in $H^1_f(K_v,T)$ for all primes $v\in S$ (and coprime to $p$), then 
\[
\varkappa_{\mbf{r}}\in H^1_{\FF(\mbf{r})}(K^{S\cup\mbf{r}}, T)
\]
and the classes $\{\varkappa_{\mbf{r}}\}$ form a modified ultra-Kolyvagin system for the triple $(T,\FF,\mathbb{B}')$ in the sense of Definition \ref{defi: mod-ultrakolysystem}.
\end{rmk}

\begin{cor}
\label{coro: ESbound}
Let $\{c_m\}_{m\in\mathcal{M}}$ be an anticyclotomic Euler system for $(T,\{\FF[m]\}_{m\in\mathcal{M}})$ (relative to the set $\mbf{a}$). Assume that $(T,\mathcal{F},\mathbb{B}')$ satisfies Assumption \ref{assT} (with $\mathbb{B}'$ as in Definition \ref{defi: goodKoly}), and that $\loc_v^{S\cup\mbf{r}}(\varkappa_\mbf{r})$ lies in $H^1_f(K_v,T)$ for all primes $v\in S$, $v\nmid p$ and for all $\mbf{r}\in\mathbb{M}'$. Then, if $c_K\neq 0$ in $H^1_\FF(K,T)$, it holds that $H^1_\FF(K,T)$ is a free $\OO$-module of rank one, and there exists a finite length $\OO$-module $M$ such that 
\[
H^1_\FF(K,A)\cong E/\OO\oplus M\oplus M
\]
and $\mathrm{length}_\OO(M)\leq \mathrm{length}_\OO\big(H^1_\FF(K,T)/\langle c_K\rangle\big)$.
\end{cor}

\subsection{Local properties of ultra-Kolyvagin classes at bad primes}
A purity condition on the $G_\Q$ representation $\TT$ implies that the Bloch--Kato condition at bad primes is satisfied automatically by ultra-Kolyvagin classes for almost all twists $T=\TT\otimes\chi^{-1}$ by anticyclotomic characters $\chi$ factoring through $\Gamma^\ac$.

\begin{prop}
\label{prop: pure-1}
Assume that $\TT$ is pure of weight $-1$ (also at bad primes $v\in S$, $v\nmid p$). Then, for all but finitely many $\chi:\Gamma^\ac\to E_\chi^\times$ and all $v\in S$, $v\nmid p$, it holds $H^1_f(K_v,T)=H^1(K_v,T)$ (with $T=\TT\otimes\chi^{-1}$).
\begin{proof}
Fix $v\in S$, $v\nmid p$. Write $\ell$ for the rational prime such that $v\mid \ell$. Under purity of weight $-1$, both $H^0(K_v,\VV)$ and $H^0(K_v,\VV'(1))$ vanish (here $\VV'=\Hom_E(\VV,E)$). The local Euler characteristic formula and Tate duality then give $H^1(K_v,\VV)=0$. Consequently, $H^1_f(K_v,\TT)=H^1(K_v,\TT)$, by the definition of the Bloch--Kato condition. If $\ell$ is inert or ramified in $K$, arguing as in Remark \ref{rmk: Frobellaction}, we see that $\chi|_{G_{K_v}}$ is trivial. Thus, for $\ell$ inert or ramified in $K$, the conclusion that $H^1_f(K_v,T)=H^1(K_v,T)$ holds for all $\chi$'s. 

Assume that $\ell$ splits in $K$ and let $u_v=\chi(\Frob_v)$. Assume that $H^0(K_v,V)\neq 0$ or $H^0(K_v,V'(1))\neq 0$. This forces $u_v$ to be an eigenvalue of $\Frob_v$ on $\VV^{I_v}$ or $\VV'(1)^{I_v}$ (where $I_v$ is the inertia subgroup at $v$). On the other hand, the value of $\chi(\Frob_v)$ determines $\chi$ on an open subgroup of $\Gamma^\ac$ when $\ell$ is split, so $H^0(K_v,V)$ and $H^0(K_v,V'(1))$ vanish except for finitely many $\chi$'s. 
Since the set $S$ is finite, the Proposition follows.
\end{proof}
\end{prop}

\section{Analytic anticyclotomic Euler systems}
\label{section: anES}
\subsection{Analytic Iwasawa cohomology}
We keep working in the setting and with the notation of \S \ref{section: fromEStoKS}.

\medskip
For $\alpha\in\Z_{\geq 1}$, let $K_\alpha$ denote the maximal $p$-subextension of $K[p^{\alpha+1}]/K$ and $K_0:=K$. Since we are assuming that the class number of $K$ is coprime to $p$, $K_\alpha$ is precisely the $\alpha$-th layer of $K^{\ac}/K$ for $\alpha\geq 0$. We let $\Gamma_\alpha:=\Gal(K_\alpha/K)$ (isomorphic to $\Z/p^\alpha\Z$ as an abstract group) and $\Gamma^\alpha:=\Gal(K^{\ac}/K_\alpha)$. Write, moreover, $\Lambda_\alpha:=\OO[\Gamma_\alpha]$ and $\Lambda^\alpha:=\OO[\![\Gamma^\alpha]\!]$.

\medskip
If $m\in\Z_{\geq 1}$ is coprime to $p$, we know (again using that the class number of $K$ is coprime to $p$) that $K[m]$ and $K_\alpha$ are disjoint over $K$. Let $K_\alpha[m]$ denote the compositum of these two fields and $K^\ac[m]$ be the compositum of $K^\ac$ and $K[m]$ (or, equivalently, the union of all $K_\alpha[m]$ for $\alpha\geq 1$).

\medskip
For $i\geq 0$ and $m\in\MM_\TT$, define the (anticyclotomic) Iwasawa cohomology groups
\[
H^i_{\mathrm{Iw},S}(K^\ac[m],\TT):=\varprojlim_{\alpha} H^i(K[m]^{S}/K_\alpha[m], \TT)
\]
and 
\[
H^i_{\mathrm{Iw},S}(K^\ac[m],\VV):=H^i_{\mathrm{Iw},S}(K^\ac[m],\TT)\otimes_\OO E.
\]
A standard application of Shapiro's lemma shows that there is a canonical isomorphism
\[
H^i_{\mathrm{Iw},S}(K^\ac[m],\TT)\cong H^i(K[m]^S/K[m],\TT\otimes_\OO\Lambda^{\ac,\iota}),
\]
where $\Lambda^{\ac,\iota}$ means $\Lambda^{\ac}$ with $G_K$-action given by the inverse of the tautological character $G_K\twoheadrightarrow\Gamma^\ac\hookrightarrow(\Lambda^{\ac})^\times$.

Let $\HH^{\ac}:=D^{\mathrm{la}}(\Gamma^{\ac},E)$ denote the ring of locally analytic $E$-valued distributions of $\Gamma^{\ac}$ (in the sense of Schneider--Teitelbaum). The analytic anticyclotomic Iwasawa cohomology of $V$ is given by
\[
H^{i}_{\an,S}(K^{\ac}[m],\VV):=H^i(K[m]^S/K[m], \VV\otimes_E \HH^{\ac,\iota})\cong H^i_{\mathrm{Iw},S}(K^{\ac}[m],\VV)\otimes_{\Lambda^{\ac}[1/p]}\HH^{\ac}.
\]
It is possible to define local analogues of (analytic) Iwasawa cohomology at primes of $K$.

\begin{rmk}
The ring $\HH^\ac$ is isomorphic to the ring of analytic functions on the rigid generic fiber $W^\ac$ of $\mathrm{Spf}(\Lambda^\ac)$ (i.e., an open disc of radius one) and can be written as $\HH^{\ac}=\varprojlim_{r}\HH^{\ac}_r$, where $\HH^{\ac}_r$ corresponds to power series converging on the closed disc of radius $r<1$. We will only consider radii $r\in p^{\Q}$ in what follows. 

This corresponds to the choice of an admissible cover of $W^\ac$ as a Stein space by affinoid subdomains. Note that $\HH^{\ac}_r$ is a Banach $E$-algebra, with unit ball given by $\HH^{\ac,\circ}_r$ (functions bounded by $1$). This induces seminorms $\Vert\cdot\Vert_r$ on $H^i_{\an,S}(K^\ac[m], \VV)$ for which the unit ball is (the image of) $H^i(K[m]^S/K[m], \TT\otimes_\OO\HH^{\ac,\circ,\iota}_r)$.
\end{rmk}

\subsection{On regulator topologies}
From now on, we assume that $\VV$ is crystalline at $p$. It follows that $\VV|_{G_{\Q_p}}$ is trianguline and we let $\DD_p^+$ denote a fixed rank one sub-$(\varphi,\Gamma^\cyc)$-module of $\DD_p:=\mbf{D}^{\dagger}_{\rig}(\VV|_{G_{\Q_p}})$ affording a triangulation. This induces corresponding triangulations on $\DD_\frk{p}(\chi^{-1}):=\mbf{D}^{\dagger}_{\rig}(\VV(\chi^{-1})|_{G_{K_\frk{p}}})$ for $\frk{p}\mid p$ and for all continuous characters $\chi:\Gamma^\ac\to E_\chi^\times$ (here $E_\chi$ is a finite extension of $E$) for $\frk{p}\mid p$. 

\medskip
We write $\Gamma^\cyc$ to emphasize the fact that we will exclusively rely on the theory of \emph{cyclotomic} $(\varphi,\Gamma)$-modules, over (the Robba ring over) $\Q_p$, $K_\frk{p}$ or larger extensions such as the $F$ appearing below), or families of cyclotomic $(\varphi,\Gamma)$-modules with coefficients in affinoid $E$-algebras or Stein rigid spaces over $\mathrm{Sp}(E)$.

\medskip
Assume that $p$ splits in $K$ and fix $\frk{p}\mid p$ a prime of $K$ above $p$. As before, let $K_{\frk{p},\infty}$ denote the unramified $\Z_p$-extension of $K_{\frk{p}}$ and let $F$ denote a finite unramified extension of the completion $\widehat{K_{\frk{p},\infty}}$. We view $\VV(\chi^{-1})$ as a representation of $G_F$ and we let $\DD_{\frk{p},F}(\chi^{-1}):=\mbf{D}^{\dagger}_{\rig, F}(\VV(\chi^{-1})|_{G_F})$ denote the corresponding $(\varphi,\Gamma^\cyc)$-module over the Robba ring over $F$. 

\medskip
Note that, for all continuous $\chi:\Gamma^\ac\to E_\chi^{\times}$, there are isomorphisms 
\begin{equation}
\label{isogalphigammacoh}
    H^1(F,\VV(\chi^{-1}))\cong H^1(F,\DD_{\frk{p},F}(\chi^{-1})).
\end{equation}

\medskip
In what follows, we borrow some results and terminology from \cite[\S 3 and \S 4]{LZ2025}, where the authors define the so-called \emph{regulator topology} on $H^1(F,\mathcal{D}(\kappa^{-1}))$ for $\mathcal{D}$ a crystalline $(\varphi,\Gamma^\cyc)$-module over the Robba ring over $F$ and all $p$-adic characters $\kappa$ of $\Gamma^\cyc$ outside a discrete subset of $\mathrm{Spf}(\OO[\![\Gamma^{\cyc}]\!])^{\mathrm{rig}}$. The terminology comes from the fact that this topology is defined exploiting the fact that, for the good $\kappa$'s, a suitable Perrin-Riou style regulator map gives an abstract isomorphism of $F$-vector spaces between $H^1(F,\mathcal{D}(\kappa^{-1}))$ and $\mbf{D}_{\cris}(\mathcal{D})$ (the latter being a finite dimensional $F$-vector space, thus carrying a canonical $F$-Banach topology).

\medskip
In \cite[Definition 3.15]{LZ2025}, the authors pin down a specific choice of regulator topology, even though there could be many admissible choices (this depends on the possibility of twisting the Perrin-Riou regulator maps). When $\mathcal{D}=\mbf{D}_{\rig,F}^\dagger(V)$ for $V$ a crystalline $G_F$-representation, they show in Proposition 4.4 of \emph{op. cit.} that any choice of regulator topology on $H^1(F,\mathcal{D}(\kappa^{-1}))$ coincides with a canonically defined Banach space topology on $H^1(F,V(\kappa^{-1}))\cong H^1(F,\mathcal{D}(\kappa^{-1}))$.

\medskip
We can exploit the aforementioned results also in our anticyclotomic settings, obtaining the following.

\begin{prop}
Assume that $p$ splits in $K$. Then, for $\frk{p}\mid p$, the set of $\chi$'s such that $H^1(F,\DD_{\frk{p},F}(\chi^{-1}))$ and $ H^1(F,\DD^+_{\frk{p},F}(\chi^{-1}))$ admit a regulator topology has discrete complement in $W^\ac$. For such characters, the image of $ H^1(F,\DD^+_{\frk{p},F}(\chi^{-1}))$ inside $H^1(F,\DD_{\frk{p},F}(\chi^{-1}))$ is a closed subspace and the regulator topology on $H^1(F,\DD_{\frk{p},F}(\chi^{-1}))$ corresponds to the Banach space topology on $H^1(F,\VV(\chi^{-1}))$ via the isomorphism \eqref{isogalphigammacoh}.
\begin{proof}
Up to twisting, we can assume that the Hodge--Tate weights of $\VV|_{G_{\Q_p}}$ lie in $[0,b]$ for some $b\geq 0$. 
Since we assume that $p$ splits in $K$, we have $K_\frk{p}=\Q_p$ and, given $\chi$ as above, viewed as a character of $G_{\Q_p}$, factors uniquely as $\chi=\chi_f\cdot\kappa$, where $\chi_f$ is unramified and $\kappa$ factors through $\Gamma^\cyc$. In particular, since $\chi_f|_{G_F}$ is trivial, we deduce that $\mathcal{D}_{\frk{p},F}(\chi^{-1})=\mathcal{D}_{\frk{p},F}(\kappa^{-1})$ (and, similarly, $\mathcal{D}^+_{\frk{p},F}(\chi^{-1})=\mathcal{D}^+_{\frk{p},F}(\kappa^{-1})$). Hence, if $\kappa$ satisfies the hypothesis of \cite[Corollary 3.13]{LZ2025}, a meaningful regulator topology can be defined on $H^1(F,\DD_{\frk{p},F}(\chi^{-1}))$ and $ H^1(F,\DD^+_{\frk{p},F}(\chi^{-1}))$. This excludes a discrete set of closed points of $W^\ac$ (cf. \cite[Corollary 3.16]{LZ2025}). Finally, it follows from \cite[Corollary 4.6]{LZ2025} that, for the \emph{good} $\chi$'s, the image of $ H^1(F,\DD^+_{\frk{p},F}(\chi^{-1}))$ inside $H^1(F,\DD_{\frk{p},F}(\chi^{-1}))$ is a closed subspace and the regulator topology on $H^1(F,\DD_{\frk{p},F}(\chi^{-1}))$ corresponds to the Banach space topology on $H^1(F,\VV(\chi^{-1}))$ via \eqref{isogalphigammacoh}.
\end{proof}
\end{prop}

\begin{defi}
\label{defi: admissible}
If $p$ splits in $K$ and $\frk{p}$ is a prime of $K$ above $p$, we say that a continuous character $\chi:\Gamma^\ac\to E_\chi^\times$ is $\frk{p}$-\emph{admissible} if the image of $ H^1(F,\DD^+_{\frk{p},F}(\chi^{-1}))$ inside $H^1(F,\DD_{\frk{p},F}(\chi^{-1}))$ is a closed subspace, with $F=\widehat{K_{\frk{p},\infty}}$.
\end{defi}

From now on, we allow again $p$ to be inert in $K$. When $p$ is inert and $\frk{p}$ is the unique prime of $K$ above $p$, we impose the following convention: the property of being $\frk{p}$-\emph{admissible} holds for \emph{any} continuous character $\chi:\Gamma^\ac\to E_\chi^\times$ (without any actual meaning or relation with the above definition).

\subsection{Selmer complexes}
In what follows, we use freely the theory developed in \cite{Pot2013}. Let $\mbf{V}:=\VV\otimes_E\HH^{\ac,\iota}$. In order to apply Pottharst's theory of analytic Selmer complexes, we have to choose local conditions $\Delta=(\Delta_v)_v\in S$, where $\Delta_v$ is consists of a perfect complex of $\HH^\ac$ modules $U_v^+$ and a map of complexes $\iota_v:U_v^+\to R\Gamma(K_v,\mbf{V})$. We let $U_v^-$ denote the mapping cone of $\iota_v$.

\begin{defi}
\label{def: analyiticlocalconditions}
In what follows, we let $\Delta$ denote the local conditions given by:
\begin{enumerate}[(i)]
    \item for $v\in S$, $v\nmid p$, we let $\Delta_v$ denote the unramified local condition 
    \[
    R\Gamma(K_v^{\ur}/K_v,\mbf{V}^{I_v})\to R\Gamma(K_v,\mbf{V})
    \]
    \item for $\frk{p}\mid p$, we let $\Delta^+_\frk{p}$ denote the trianguline local condition 
    \[
    R\Gamma(K_\frk{p},\mbf{D}^+_{\frk{p}})\to R\Gamma(K_\frk{p},\mbf{D}_{\frk{p}})\cong R\Gamma(K_\frk{p},\mbf{V})
    \]
    where $\mbf{D}_{\frk{p}}$ is the overconvergent family of $(\varphi,\Gamma^\cyc)$-modules attached to $\mbf{V}$ and $\mbf{D}^+_{\frk{p}}$ is the rank one submodule obtained using the triangulation of $\VV$. The above isomorphism follows from \cite[Theorem 2.8]{Pot2013}.
\end{enumerate}
We denote by $\widetilde{R\Gamma}(K,\mbf{V};\Delta)$ the corresponding Selmer complex.
\end{defi}
\begin{rmk}
The Selmer complex $\widetilde{R\Gamma}(K,\mbf{V};\Delta)$ is an object in the derived category of $\HH^\ac$-modules that may
be represented by perfect complexes in degree $[0,3]$ with cohomology groups that are coadmissible $\HH^\ac$-modules (cf. \cite[\S 1C and Theorem 1.11]{Pot2013}).

By construction, there is an exact triangle
\[
\widetilde{R\Gamma}(K,\mbf{V};\Delta)\to R\Gamma(K^S/K,\mbf{V}{})\to\bigoplus_{v\in S}U_v^-\xrightarrow{+1}.
\]
It follows from inflation-restriction that $H^0(U_v^-)=0$ for primes $v\in S$, $v\nmid p$.
\end{rmk}

Let $\chi:\Gamma^{\ac}\to E_\chi^\times$ be a continuous character corresponding to a maximal ideal of $\HH^{\ac}$ (with $E_\chi$ a finite extension of $E$). In the same way as above, one can obtain a Selmer complex $\widetilde{R\Gamma}(K,\VV(\chi^{-1});\Delta(\chi^{-1}))$ by specializing all the constructions. 

\begin{prop}
\label{prop: basechange}
For all continuous characters $\chi:\Gamma^{\ac}\to E_\chi^\times$ corresponding to a maximal ideal of $\HH^\ac$, the natural map
\[
\widetilde{R\Gamma}(K,\mbf{V};\Delta)\otimes^{\mbf{L}}_{\HH^\ac,\chi}E_\chi\longrightarrow\widetilde{R\Gamma}(K,\VV(\chi^{-1});\Delta(\chi^{-1}))
\]
is an isomorphism (in a suitable derived category of bounded perfect complexes).
\begin{proof}
It is clear that, for $v\in S$, $v\nmid p$, it holds $\mbf{V}^{I_v}=\VV^{I_v}\otimes_E\HH^{\ac,\iota}$, so that the formation of the unramified local condition is compatible with specialization at $\chi$. The analogous compatibility for the local conditions at primes $v\mid p$ follows from the construction. Hence, the claimed base-change isomorphism is a consequence of \cite[Theorem 1.12]{Pot2013}.
\end{proof}
\end{prop}

\begin{cor}
In the setting of the above proposition, for all continuous characters $\chi:\Gamma^{\ac}\to E_\chi^\times$ corresponding to a maximal ideal of $\HH^\ac$, there are short exact sequences
\begin{equation}
\label{SESgamma}
0\to \widetilde{H}^i(K,\mbf{V};\Delta)\otimes_{\HH^\ac}E_\chi\to \widetilde{H}^i(K,\VV(\chi^{-1});\Delta(\chi^{-1}))\to\mathrm{Tor}_1^{\HH^\ac}(\widetilde{H}^{i+1}(K,\mbf{V};\Delta),E_\chi)\to 0.    
\end{equation}
\begin{proof}
This follows immediately from Proposition \ref{prop: basechange} above, the associated spectral sequence, and the use of
\[
0\to\HH^\ac\to \HH^\ac\xrightarrow{\chi} E_\chi\to 0
\]
as a flat resolution of $E_\chi$ as $\HH^\ac$-module, where the first arrow sends $\gamma_\ac$ to $\gamma_\ac-\chi(\gamma_\ac)$.
\end{proof}
\end{cor}

\begin{defi}
For $\chi:\Gamma^\ac\to E_\chi^\times$ a continuous character, we define Selmer complexes $\widetilde{R\Gamma}_{\FF(\chi^{-1})}(K,\VV(\chi^{-1}))$ obtained by imposing the Bloch--Kato $f$-condition away from $p$ and the local condition associated with 
\[
\FF_{\frk{p}}(\chi^{-1}):=\mathrm{Im}\big(H^1(K_\frk{p},\mathcal{D}_\frk{p}^+(\chi^{-1}))\to H^1(K_\frk{p},\VV(\chi^{-1}))\big)
\]
at $\frk{p}\mid p$. We also denote by $\widetilde{R\Gamma}_{\FF(\chi^{-1})}(K,\TT(\chi^{-1}))$ the corresponding integral Selmer complex, obtained by imposing Bloch--Kato $f$-condition away from $p$ and the local condition associated with the preimage of $\FF_{\frk{p}}(\chi^{-1})$ inside $H^1(K_\frk{p},\TT(\chi^{-1}))$ at $\frk{p}\mid p$.
\end{defi}

Since the local conditions defining the Selmer complex $\widetilde{R\Gamma}_{\FF(\chi^{-1})}(K,\TT(\chi^{-1}))$ are visibly \emph{simple} in the sense of \cite[Definition 11.2.3]{KLZ2017}, we have an identification
\[
\widetilde{H}^1_{\FF(\chi^{-1})}(K,\TT(\chi^{-1}))=H^1_{\FF(\chi^{-1})}(K,\TT(\chi^{-1})).
\]
Moreover, we have an isomorphism
\[
\widetilde{H}^2_{\FF(\chi^{-1})}(K,\TT(\chi^{-1}))=\big(H^1_{\FF(\chi^{-1})^\vee}(K,\TT(\chi^{-1})^\vee(1))\big)^\vee,
\]
where $(-)^\vee$ means taking the Pontryagin dual (and on the RHS we consider the dual Selmer structure).

\begin{rmk}
\label{rmk: fromTtoA}
Note that, if an ultra-Selmer triple associated with $(\TT(\chi^{-1}),\FF(\chi^{-1}))$ satisfies Condition H.4) of Assumption \ref{assT}, then we can identify $\TT(\chi^{-1})^\vee(1)$ with $\mathrm{Tw}(\CA(\chi^{-1}))$, where $\CA:=\TT\otimes_\OO E/\OO$. In particular, as $\OO$-modules, we can identify
\[
\widetilde{H}^2_\FF(\chi^{-1})(K,\TT(\chi^{-1}))=\big(H^1_{\FF(\chi^{-1})}(K,\CA(\chi^{-1}))\big)^\vee.
\]
\end{rmk}

The next lemma allows us to compare the two Selmer complexes $\widetilde{R\Gamma}_{\FF(\chi^{-1})}(K,\VV(\chi^{-1}))$ and $\widetilde{R\Gamma}(K,\VV(\chi^{-1});\Delta(\chi^{-1}))$, in favorable cases.

\begin{lemma}
\label{lemma: PottharstvsNekovar}
If $H^0(K_\frk{p},\mathcal{D}_{\frk{p}}^-(\chi^{-1}))=0$ and $H^2(K_\frk{p},\mathcal{D}_{\frk{p}}^+(\chi^{-1}))=0$ for all $\frk{p}\mid p$, then the two complexes $\widetilde{R\Gamma}_{\FF(\chi^{-1})}(K,\VV(\chi^{-1}))$ and $\widetilde{R\Gamma}(K,\VV(\chi^{-1});\Delta(\chi^{-1}))$ are quasi-isomorphic.
\begin{proof}
The proof of \cite[Proposition 6.18]{LZ2025} applies.
\end{proof}
\end{lemma}

\begin{defi}
\label{def: generic}
We say that $\chi:\Gamma^\ac\to E_\chi^\times$ is $\mathcal{D}_\frk{p}^+$-\emph{generic} if $H^0(K_\frk{p},\mathcal{D}_{\frk{p}}^-(\chi^{-1}))=0$ and $H^2(K_\frk{p},\mathcal{D}_{\frk{p}}^+(\chi^{-1}))=0$ for all $\frk{p}\mid p$.
\end{defi}

\begin{rmk}
Note that being $\mathcal{D}_\frk{p}^+$-generic is a property satisfied by all continuous characters $\chi:\Gamma^\ac\to E_\chi^\times$ outside a discrete subset of $W^\ac$, since $\mathbf{D}_{\frk{p}}^\pm$ is a non-constant family of rank one $(\varphi,\Gamma^\cyc)$-modules.
\end{rmk}

\subsection{Analytic anticyclotomic Euler systems and main conjecture}
As in \S \ref{subsec: acKoly}, fix a set $\mbf{u}=\{u_\ell\}_{\ell\in\mathcal{B}}\subset\OO^\times$ and define a set $\mbf{a}=\{a_\ell\}_{\ell\in\mathcal{B}}\subset\OO$ by the assignment 
\[
\mathrm{Trace}(\Frob_\ell\mid \TT)=u_\ell\cdot a_\ell.
\]
For $m\in\mathcal{M}$ and a continuous character $\chi:\Gamma^\ac\to E_\chi^\times$, we let $\FF(\chi^{-1})[m]$ denote the Selmer structure on $H^1(K[m],\TT(\chi^{-1})$ obtained as in Construction \ref{Selmeratp}, with 
\[
\frk{F}_\frk{p}=\mathrm{Im}\big(H^1(F,\mathcal{D}_{\frk{p},F}^+(\chi^{-1}))\to H^1(F,\VV(\chi^{-1}))\big)
\]
when $p$ splits in $K$ (here $F=\widehat{K_{\frk{p},\infty}}$ as before), and
\[
\frk{F}_{\frk{p}}:=\mathrm{Im}\big(H^1(K_\frk{p},\mathcal{D}_\frk{p}^+(\chi^{-1}))\to H^1(K_\frk{p},\VV(\chi^{-1}))\big)
\]
when $p$ is inert in $K$.

\begin{defi}
\label{defi: anES}
An analytic anticyclotomic Euler system for the pair $(\VV,\mathcal{D}_p^+)$, relative to $\mbf{a}$ (and the choice of $\OO$-lattice $\TT$ of $\VV$) is a collection $\{\mbf{c}_{m}\}_{m\in\MM}$ of classes $\mbf{c}_{m}\in H^1_{\an,S}(K^\ac[m],\VV)$ such that:
\begin{itemize}
    \item [$(A_1)$] for any $r<1$ there is a constant $C_r\in p^{\Z}$ (independent of $m$) such that $\Vert \mbf{c}_m\Vert_r< C_r$ for all $m\in\MM$;
    \item [$(A_2)$] for any prime $\frk{p}\mid p$ in $K$, for any $m\in\MM$ and any prime $v\mid\frk{p}$ in $K[m]$,
    \[
    \mathrm{loc}_v(\mbf{c}_m)\in\mathrm{Im}\big( H^1(K[m]_v,\mathbf{D}^+_{\frk{p}})\to H^1(K[m]_v,\mathbf{V})\big);
    \]
    \item [$(A_3)$] for any $r<1$ and any continuous character $\chi:\Gamma^\ac\to E_\chi^\times$ factoring through $\HH^{\ac}_r$, the classes $C_r\cdot\chi(\mbf{c}_m)\in H^1(K[m],\VV(\chi^{-1}))$ for $m\in\MM$ are images of a unique tame anticyclotomic Euler system for the pair $(\TT(\chi^{-1}),\{\FF(\chi^{-1})[m]\}_{m\in\mathcal{M}})$ and with respect to $\mbf{a}$, in the sense of Definition \ref{defi: tameacES}.
\end{itemize}
\end{defi}

\begin{rmk}
It is clear that condition $(A_2)$ above implies that the classes $C_r\cdot \chi(\mbf{c}_m)$ satisfy the given local conditions at primes above $p$, which is part of condition $(A_3)$. Since we are working in the anticyclotomic setting, we also require the localization of $C_r\cdot \chi(\mbf{c}_m)$ at primes away from $p$ to lie in the finite subspace. This should be automatic at primes $v$ of $K[m]$ lying above rational primes $\ell$ that split in $K$ (because $v$ does not split infinitely in $K^\ac[m]$), but it is no longer automatic for primes lying over $\ell$ inert or ramified in $K$. 
\end{rmk}

\begin{rmk}
As recalled in \cite[beginning of \S 3.4]{Nak20214}, coadmissible torsion $\HH^\ac$-modules admit a reasonable theory of characteristic ideals, compatible with the theory of characteristic ideals for torsion $\Lambda^\ac$-modules. Moreover, given a coadmissible torsion $\HH^\ac$-module, the characteristic ideal $(f_M)=\mathrm{char}_{\HH^\ac}(M)$ is determined by a collection of principal ideals $(f_{M,r})$ of $\HH^\ac_r$. In turn, the ideals $(f_{M,r})$ are uniquely determined by the condition 
\[
\mathrm{length}_{\HH^\ac_{r,x}}(M_{r,x})=v_x (f_{M,r})
\]
for all maximal ideals $x$ of $\HH^\ac_r$, where $M_r=M\otimes_{\HH^\ac}\HH^\ac_r$ and $v_x$ is the $x$-adic valuation on $\HH^\ac_r$.
In particular, in order to study and compare characteristic ideals of coadmissible torsion $\HH^\ac$-modules, it is enough to work over the affinoid cover of $W^\ac$ given by $\{\mathrm{Spm}(\HH^\ac_r)\}_{r<1, r\in p^\Q}$ (or any other cover by affinoid disks with radius tending to $1$).
\end{rmk}

\subsection{The Euler system divisibility}
The following is the main technical result of this work.

\begin{teo}
\label{thm: Iwasawadiv}
Let $(\VV,\mathcal{D}_p^+)$ be as in Definition \ref{defi: anES}. Assume that the triple $(\TT,\FF,\mathbb{B}_\TT)$ satisfies Assumption \ref{assT} (where $\mathbb{B}_\TT$ is the set of all Kolyvagin ultraprimes for $\TT$) and that $\TT$ is pure of weight $-1$. Let $\{\mbf{c}_{m}\}_{m\in\MM}$ be an analytic anticyclotomic Euler system for the pair $(\VV,\mathcal{D}_p^+)$ such that $\mbf{c}_K\neq 0$. Then the $\HH^\ac$-rank of $\widetilde{H}^2(K,\mbf{V};\Delta)$ and $\widetilde{H}^1(K,\mbf{V};\Delta)$ is one. Moreover, if every continuous character $\chi:\Gamma^\ac\to E_{\chi}^\times$ is $\mathcal{D}_\frk{p}^+$-generic for $\frk{p}\mid p$, then
\begin{equation}
\label{anIwadiv}
\mathrm{char}_{\HH^\ac}\widetilde{H}^2(K,\mbf{V};\Delta)_{\mathrm{tors}}\;\Big | \;\mathrm{char}_{\HH^\ac}\Big(\frac{\widetilde{H}^1(K,\mbf{V};\Delta)}{\mbf{c}_K\cdot\HH^\ac}\Big)^2.
\end{equation}
\end{teo}

The proof of Theorem \ref{thm: Iwasawadiv} presented here is inspired by the arguments in \cite[\S 7.4, 7.5 and 8]{LZ2025} (where the authors generalize a strategy already appearing in \cite{MR2004}). We will split the proof of the Theorem into several lemmas. The assumptions of Theorem \ref{thm: Iwasawadiv} will always be enforced, and will not be recalled throughout.

\begin{rmk}
\label{rmk: allchi}
Note that, if the triple $(\TT,\FF,\mathbb{B}_{\TT})$ satisfies Assumption \ref{assT}, then, for all continuous characters $\chi:\Gamma^\ac\to E_\chi^\times$, the triple $(\TT(\chi^{-1}),\FF(\chi^{-1}),\mathbb{B}_{\TT(\chi^{-1})})$ satisfies Assumption \ref{assT}, as well. The proof follows by translating the proof of \cite[Proposition 2.1.3]{How2004} to our setting. A key input is, once more, the fact that $\chi$ is necessarily trivial modulo the maximal ideal of the ring of integers $\OO_\chi$ of $E_\chi$.
\end{rmk}

\begin{lemma}
\label{lemma: anrankone}
$\widetilde{H}^1(K,\mbf{V};\Delta)$ is $\HH^\ac$-torsion-free. The $\HH^\ac$-rank of $\widetilde{H}^2(K,\mbf{V};\Delta)$ and $\widetilde{H}^1(K,\mbf{V};\Delta)$ is one.
\begin{proof}
The torsion-freeness of $\widetilde{H}^1(K,\mbf{V};\Delta)$ is an easy consequence of the exact sequence \eqref{SESgamma} with $i=0$. It follows that the set of characters such that $\chi(\mbf{c}_K)=0$ is discrete in $W^\ac$. Proposition \ref{prop: pure-1} (here we use the purity assumption) and Remark \ref{rmk: allchi} imply that the conclusions of Corollary \ref{coro: ESbound} hold for $(\TT(\chi^{-1}),\FF(\chi^{-1}))$, for all $\chi$'s outside a discrete set in $W^\ac$. Restricting further to the good $\chi$'s that are, moreover, \emph{generic} in the sense of Definition \ref{def: generic}, we can combine Corollary \ref{coro: ESbound} with (the discussion leading to) Remark \ref{rmk: fromTtoA} and Lemma \ref{lemma: PottharstvsNekovar}, to deduce that the $E_\chi$-vector spaces $\widetilde{H}^1(K,\VV(\chi^{-1});\Delta(\chi^{-1}))$ and $\widetilde{H}^2(K,\VV(\chi^{-1});\Delta(\chi^{-1}))$ are one-dimensional for all $\chi$'s outside a discrete set in $W^\ac$. 

Using again the exact sequence \eqref{SESgamma} for $i=1,2$, together with the fact that 
\[
\mathrm{Tor}_1^{\HH^\ac}(\widetilde{H}^{i+1}(K,\mbf{V};\Delta),E_\chi)=0
\]
outside a discrete subset of the open disc $W^\ac$ (this is a general property of coadmissible $\HH^\ac$-modules), we deduce that the $\HH^\ac$-rank of $\widetilde{H}^2(K,\mbf{V};\Delta)$ and $\widetilde{H}^1(K,\mbf{V};\Delta)$ is one.
\end{proof}
\end{lemma}

We are left to prove the divisibility \eqref{anIwadiv} under the stronger hypothesis
\begin{equation}
\label{vanishhyp}
\text{every continuous character $\chi:\Gamma^{\ac}\to E_{\chi}^{\times}$ is $\mathcal{D}^+_\frk{p}$-generic, for all $\frk{p}\mid p$.}
\end{equation}

As explained at the beginning of \cite[\S 8]{LZ2025}, in order to obtain the divisibility \eqref{anIwadiv}, it is enough to prove that, for each maximal ideal $\frk{m}_\chi$ of $\HH^\ac$ corresponding to a continuous character $\chi:\Gamma^\ac\to E_{\chi}^\times$, the order of vanishing of the LHS of \eqref{anIwadiv} is at most that of the RHS. Since the residue field $E_\chi$ of $\frk{m}_\chi$ is a finite extension of $E$ and characteristic ideals behave well with respect to base field extension, we can directly assume that $\chi$ has residue field $E$ without losing generality.

\medskip
Given such $\chi:\Gamma^\ac\to E^\times$, it is clear that $|\chi(\gamma_\ac)-1|_p\leq|\varpi|_p$ (for $\gamma_\ac$ our fixed topological generator of $\Gamma^\ac$. Letting $T:=\tfrac{[\gamma_\ac]-1}{\varpi}$, we see that $\chi$ defines a point in the affinoid subspace $\mathrm{Spm}(A)$ of $W^\ac$, where $A=E\langle T\rangle$. We also let $A^\circ:=\OO\langle T\rangle$ denote the integral Tate algebra.

\begin{defi}[cf. {\cite[Definition 8.1]{LZ2025},}]
A \emph{good sequence} tending to $\chi$ is a sequence of characters $\chi_n:\Gamma^\ac\to E^\times$ for $n\in\Z_{\geq 1}$, such that $\chi_n\to \chi$ as $n\to +\infty$ and $\chi_n\neq\chi$ for $n\gg 0$. In the setting of Theorem \ref{thm: Iwasawadiv}, a good sequence is called a \emph{very good sequence} (with respect to the analytic Euler system $\{\mbf{c}_m\}_{m\in\mathcal{M}}$) if, moreover, for $n\gg 0$, $\chi_n$ is \emph{$\frk{p}$-admissible} (cf. Definition \ref{defi: admissible}) for all $\frk{p}\mid p$, $\chi_n(\mbf{c}_K)\neq 0$, and $\chi_n$ is not among the finitely many characters possibly excluded by Proposition \ref{prop: pure-1}.
\end{defi}

\begin{rmk}
Since the set of $\chi$'s that are not $\frk{p}$-admissible for $\frk{p}\mid p$ is discrete in $W^\ac$, it is easy to see that, in the setting of Theorem \ref{thm: Iwasawadiv}, one can always find a very good sequence tending to $\chi$, which we fix from now on in our discussion.
\end{rmk}

We will typically write $\frk{m}_n=\frk{m}_{\chi_n}$ (resp., $\frk{P}_n=\frk{P}_{\chi_n}$) to denote the maximal ideal of $A$ (resp., the prime ideal of $A^\circ$) corresponding to $\chi_n$.

\medskip
According to \cite[Proposition 8.2]{LZ2025}, given a finitely generated $A^\circ$-module $M^\circ$ and a good sequence $\chi_n\to \chi$, the torsion submodule of $M^\circ/\frk{P}_n M^\circ$ is finite for all $n$, and, for $n\to +\infty$, it holds
\begin{equation}
\label{ratehgrowth}
\mathrm{length}_\OO\big(M^\circ/\frk{P}_n M^\circ)_{\mathrm{tors}}\big)= h_\chi\cdot \ord_\OO(\chi_n(\gamma_\ac)-\chi(\gamma_\ac))+O(1),    
\end{equation}
where $h_\chi:=\ord_{\frk{m}_\chi}(\mathrm{char}_A M_{\mathrm{tors}})$ (and $M:=M^\circ[1/p]$). This is the kind of link that will allow us to turn the statement about lengths in Corollary \ref{coro: ESbound} into a statement about characteristic ideals as in Theorem \ref{thm: Iwasawadiv}. 

\begin{defi}
\label{defi: growthrate}
For a finitely generated $A^\circ$-module $M^\circ$ and a good sequence $(\chi_n)\to \chi$, we describe \eqref{ratehgrowth} by saying that $(M^\circ/\frk{P}_n M^\circ)_\mathrm{tors}$ grows at rate $h_\chi$.
\end{defi}

Since we want to take advantage of \eqref{ratehgrowth}, we are led to consider integral versions of the cohomology complexes that are relevant for us. We use $\mbf{D}_{\frk{p},A}$ to denote the overconvergent family of $(\varphi,\Gamma^\cyc)$-modules attached to $\mbf{V}_A:=\VV\otimes_\OO A$, and $\mbf{D}^+_{\frk{p},A}$ to denote the rank one submodule obtained using the fixed triangulation of $\VV$. 

\medskip
Following \cite[\S 8.2]{LZ2025}, for any prime $\frk{p}$ of $K$ above $p$, we can fix an $A^\circ$-lattice, denoted $R\Gamma(K_\frk{p},\mbf{D}^+_{\frk{p},A})^\circ$, in the complex $R\Gamma(K_\frk{p},\mbf{D}^+_{\frk{p},A})$, such that the natural map $R\Gamma(K_\frk{p},\mbf{D}^+_{\frk{p},A})^\circ\to R\Gamma(K_\frk{p},\mbf{V}_A)$ factors through $R\Gamma(K_\frk{p},\TT\otimes_\OO A^\circ)$. Let, moreover, $R\Gamma(K_\frk{p},\mbf{D}^-_{\frk{p},A})^\circ$ denote the cone of $R\Gamma(K_\frk{p},\mbf{D}^+_{\frk{p},A})^\circ\to R\Gamma(K_\frk{p},\TT\otimes_\OO A^\circ)$, which is an $A^\circ$-model of $R\Gamma(K_\frk{p},\mbf{D}^-_{\frk{p},A})$ (with the usual notation $\mbf{D}^-_{\frk{p},A}:=\mbf{D}_{\frk{p},A}/\mbf{D}^+_{\frk{p},A}$).

\medskip
We also let
\[
R\Gamma(K_{\frk{p}},\DD^{\pm}_{\frk{p}}(\chi_n^{-1}))^\circ:=R\Gamma(K_\frk{p},\mbf{D}^\pm_{\frk{p},A})^\circ\otimes^{\mbf{L}}_{A^\circ,\chi_n}\OO,
\]
so we have exact triangles
\[
R\Gamma(K_{\frk{p}},\DD^+_{\frk{p}}(\chi_n^{-1}))^\circ\to R\Gamma(K_{\frk{p}}, \TT(\chi_n^{-1}))\to R\Gamma(K_{\frk{p}},\DD^-_{\frk{p}}(\chi_n^{-1}))^\circ\xrightarrow{+1}.
\]
Let $\FF^\circ_{n,\frk{p}}$ denote the image of $H^1(K_\frk{p},\DD_\frk{p}^+(\chi_n^{-1}))^\circ$ in $H^1(K_\frk{p}, \TT(\chi_n^{-1}))$. The saturation of $\FF^\circ_{n,\frk{p}}$ inside $H^1(K_\frk{p}, \TT(\chi_n^{-1}))$ is, by construction, the subspace $H^1_{\FF_{\frk{p}}(\chi_n^{-1})}(K_{\frk{p}},\TT(\chi_n^{-1}))$ dictating the local condition at $\frk{p}$.

\medskip
As in \S 8.3 of \emph{op. cit.}, we define integral versions $\widetilde{R\Gamma}(K,\mbf{V}_A;\Delta)^\circ$ (resp. $\widetilde{R\Gamma}(K,\VV(\chi_n^{-1});\Delta(\chi_n^{-1}))^\circ$) of the relevant global Selmer complexes, using $R\Gamma(K_\frk{p},\mbf{D}^+_{\frk{p},A})^\circ$ (resp. $R\Gamma(K_\frk{p},\DD^+_{\frk{p}}(\chi_n^{-1}))^\circ$) as local conditions at $\frk{p}$.

\medskip
In what follows, set
\[
N_\chi:=\ord_{\frk{m}_\chi}\big(\mathrm{char}_{\HH^\ac}\widetilde{H}^2(K,\mbf{V};\Delta)_{\mathrm{tors}}\big)
\]
and 
\[
M_\chi:=\ord_{\frk{m}_\chi}\Bigg(\mathrm{char}_{\HH^\ac}\frac{\widetilde{H}^1(K,\mbf{V};\Delta)}{\mbf{c}_K\cdot\HH^\ac}\Bigg).
\]
We are left to prove that $N_\chi\leq 2 M_\chi$. The proof will be split into a series of lemmas.

\begin{lemma}
\label{lemma: rankonetrick}
We have that $H^0(K_{\frk{p}},\mbf{D}^-_{\frk{p},A})=0$, $H^2(K_\frk{p},\mbf{D}^+_{\frk{p},A})=0$, and that $H^1(K_{\frk{p}},\mbf{D}^-_{\frk{p},A})$ is $A$-torsion-free (hence free).
\begin{proof}
This is a direct consequence of our assumption \eqref{vanishhyp}.
\end{proof}
\end{lemma}

\begin{lemma}
\label{lemma: hnp}
The quotients
\[
H_{n,\frk{p}}:=\frac{H^1_{\FF_{\frk{p}}(\chi_n^{-1})}(K_{\frk{p}},\TT(\chi_n^{-1}))}{\FF_{n,\frk{p}}^\circ}
\]
are $\OO$-modules of finite length, whose order is uniformly bounded as $n\to+\infty$.
\begin{proof}
The proof of \cite[Proposition 8.7]{LZ2025} applies, \emph{mutatis mutandis}, to this setting, showing that
\[
\mathrm{length}_\OO H_{n,\frk{p}}= h_{\frk{p}}\cdot \ord_\OO(\chi_n(\gamma_\ac)-\chi(\gamma_\ac))+O(1),  
\]
with $h_{\frk{p}}=\ord_{\frk{m}_\chi}\mathcal{E}_{\frk{p}}$, where $\mathcal{E}_{\frk{p}}:=\mathrm{char}_{\HH^\ac}\big(\Ker (H^1(K_{\frk{p}},\mbf{D}_{\frk{p}}^-)_{\mathrm{tors}}\xrightarrow{\partial}H^2(K_{\frk{p}},\mbf{D}_{\frk{p}}^+))\big)$. By Lemma \ref{lemma: rankonetrick}, we see immediately that $h_{\frk{p}}=0$, and this concludes the proof.
\end{proof}
\end{lemma}
\begin{lemma}
\label{lemma: growthNchi}
The groups $\big(H^1_{\FF(\chi_n^{-1})}(K,\CA(\chi_n^{-1}))^\vee\big)_{\mathrm{tors}}$ grow at rate $N_\chi$.
\begin{proof}
It follows from \cite[Proposition 8.2]{LZ2025} (applying the discussion leading to Definition \ref{defi: growthrate} to the $H^2$-cohomology groups of the complex $\widetilde{R\Gamma}(K,\mbf{V}_A;\Delta)^\circ$) that the groups $\widetilde{H}^2(K,\VV(\chi_n^{-1});\Delta(\chi_n^{-1}))^\circ_{\mathrm{tors}}$ grow at rate $N_\chi$.

Let $K_{n,p}$ denote the kernel of the map
\[
\widetilde{H}^2(K,\VV(\chi_n^{-1});\Delta(\chi_n^{-1}))^\circ\longrightarrow  \bigoplus_{\frk{p}\mid p} H^2(K_\frk{p},\DD_\frk{p}^+(\chi_n^{-1}))^\circ.
\]
It follows from Lemma \ref{lemma: rankonetrick} that the $\OO$-modules $(K_{n,p})_{\mathrm{tors}}$ also grow at rate $N_\chi$.
Moreover, by a slight variation of \cite[Proposition 11.2.8]{KLZ2017}, the Pontryagin dual $K_{n,p}^\vee$ is identified with 
\[
\Ker\big(H^1_{\FF(\chi_n^{-1})^\vee,p-\mathrm{rel}}(K,\TT(\chi_n^{-1})^\vee(1))\to \bigoplus_{\frk{p}\mid p}(\FF_{n,\frk{p}}^\circ)^\vee\big),
\]
where $\FF(\chi_n^{-1})^\vee,p-\mathrm{rel}$ means that we impose the local conditions prescribed by $\FF(\chi_n^{-1})^\vee$ away from $p$ and the relaxed local condition (i.e., no conditions) at $\frk{p}\mid p$. In particular, $K_{n,p}^\vee$ sits in an exact sequence of $\OO$-modules
\[
0\to H^1_{\FF(\chi_n^{-1})^\vee}(K,\TT(\chi_n^{-1})^\vee)\to K_{n,p}^\vee\to I_{n,p}\to 0
\]
with $I_{n,p}\subseteq \big(\oplus_{\frk{p}\mid p}H_{n,\frk{p}}\big)^\vee$.
Passing once more to the Pontryagin duals and to torsion submodules, we get an exact sequence
\[
0\to (I_{n,p})_\mathrm{tors}\to (K_{n,p})_{\mathrm{tors}}\to \big(H^1_{\FF(\chi^{-1})}(K,\CA(\chi^{-1}))^\vee\big)_{\mathrm{tors}}\to 0,
\]
where exactness on the right follows from the fact that we already know that $I_{n,p}= (I_{n,p})_\mathrm{tors}$. Invoking Lemma \ref{lemma: hnp}, we conclude that the growth rate of 
\[
\big(H^1_{\FF(\chi^{-1})}(K,\CA(\chi^{-1}))^\vee\big)_{\mathrm{tors}}
\]
is $N_\chi$, i.e., the growth rate of the groups $(K_{n,p})_\mathrm{tors}$.
\end{proof}
\end{lemma}

By Definition \ref{defi: anES} and recalling that $\{\chi_n\}_{n\geq 1}$ is a very good sequence, we know that there exists $C\in p^\Z$ such that, for $n\gg 0$, we can view $C\cdot\chi_n(\mbf{c}_m)$ as elements of $H^1_{\FF(\chi_n^{-1})}(K[m],\TT(\chi_n^{-1}))$. Moreover, $C\cdot\chi_n(\mbf{c}_K)\neq 0$ for $n\gg 0$.

We can thus apply Corollary \ref{coro: ESbound} to deduce that, for $n\gg 0$, it holds 
\[
H^1_{\FF(\chi_n^{-1})}(K,\CA(\chi_n^{-1}))\cong (E/\OO)\oplus M_n\oplus M_n
\]
for some finite length $\OO$-modules $M_n$, such that 
\[
\mathrm{length}_\OO(M_n)\leq \mathrm{length}_\OO\big(H^1_{\FF(\chi_n^{-1})}(K,\TT(\chi_n^{-1}))/\langle C\cdot \chi_n(\mbf{c}_K)\rangle\big).
\]
We can thus conclude that, for $n\gg 0$,
\begin{equation}
\label{Kolyboundchin}
\mathrm{length}_\OO\big(H^1_{\FF(\chi_n^{-1})}(K,\CA(\chi_n^{-1}))^\vee\big)_{\mathrm{tors}}\leq 2\cdot \mathrm{length}_\OO\Bigg(\frac{H^1_{\FF(\chi_n^{-1})}(K,\TT(\chi_n^{-1}))}{\langle C\cdot \chi_n(\mbf{c}_K)\rangle_\OO}\Bigg).    
\end{equation}

In order to complete the proof of Theorem \ref{thm: Iwasawadiv}, we are thus left to show the following.
\begin{lemma}
\label{lemma: growthMchi}
For $n\gg 0$, the groups 
\[
\frac{H^1_{\FF(\chi_n^{-1})}(K,\TT(\chi_n^{-1}))}{\langle C\cdot \chi_n(\mbf{c}_K)\rangle_\OO}
\]
are finite length $\OO$-modules and grow at rate $M_\chi$.
\begin{proof}
Up to possibly modifying the constant $C\in p^\Z$ fixed above, we can lift $C\cdot\mbf{c}_K$ to an element of $\widetilde{H}^1(K,\mbf{V}_A;\Delta)^\circ$. Once more, \cite[Proposition 8.2]{LZ2025} applied to $M^\circ:=\widetilde{H}^1(K,\mbf{V}_A;\Delta)^\circ/C\cdot\mbf{c}_K\cdot A^\circ$, shows that the growth rate of the groups 
\[
\widetilde{H}^1(K,\VV(\chi_n^{-1});\Delta(\chi_n^{-1}))^\circ/\langle C\cdot\chi_n(\mbf{c}_K)\rangle_\OO
\]
is precisely $M_\chi$.
It is easy to check that the natural map
\[
\widetilde{H}^1(K,\VV(\chi_n^{-1});\Delta(\chi_n^{-1}))^\circ\to H^1_{\FF(\chi_n^{-1}),p-\mathrm{rel}}(K,\TT(\chi_n^{-1}))
\]
satisfies the following properties:
\begin{enumerate}[(i)]
    \item its kernel is a quotient of $\oplus_{\frk{p}\mid p}H^0(K_{\frk{p}},\DD_\frk{p}^-(\chi_n^{-1}))^\circ$, and it is thus (for $n\gg 0$) an $\OO$-module of finite order, uniformly bounded as $n\to +\infty$;
    \item its image $J_{n,p}$ sits in an exact sequence
    \[
    0\to J_{n,p}\to H^1_{\FF(\chi_n^{-1})}(K,\TT(\chi_n^{-1}))\to \bigoplus_{\frk{p}\mid p} H_{n,\frk{p}}.
    \]
\end{enumerate}
From (i), we deduce that the finite length $\OO$-modules $J_{n,p}/\langle C\cdot \chi_n(\mbf{c}_K)\rangle_\OO$ have growth rate $M_\chi$. From (ii) (together with Lemma \ref{lemma: hnp}), we deduce that the groups 
\[
\frac{H^1_{\FF(\chi_n^{-1})}(K,\TT(\chi_n^{-1}))}{\langle C\cdot \chi_n(\mbf{c}_K)\rangle_\OO}
\]
have growth rate $M_\chi$, as well.
\end{proof}
\end{lemma}

\begin{proof}[Proof of Theorem \ref{thm: Iwasawadiv}]
The statements concerning ranks have been proven in Lemma \ref{lemma: anrankone}. For the claimed divisibility of characteristic ideals, when we pass to the corresponding growth rates in \eqref{Kolyboundchin}, Lemmas \ref{lemma: growthNchi} and \ref{lemma: growthMchi} immediately imply that $N_\chi\leq 2 M_\chi$.
\end{proof}

\section{Applications to supersingular elliptic curves}
\label{section: applications}
\subsection{Heegner points and classes}
Let $\EE/\Q$ be an elliptic curve. We will assume that $\EE$ satisfies the (strong) Heegner hypothesis with respect to a fixed quadratic imaginary field $K$. This means that we assume that the conductor $N$ of $\EE$ is divisible only by rational primes that split in $K$. Note that this forces the sign of the functional equation for the $L$-function $L(\EE/K,s)$ to be $-1$.

\medskip
Thanks to the work of Wiles, Taylor--Wiles and others, we know that the elliptic curve $\EE$ is modular, i.e., it admits a parametrization 
\[
\pi_\EE: X_0(N)\to \EE.
\]
where $X_0(N)$ is the modular curve of level $\Gamma_0(N)$ defined over $\Q$.

\medskip
For the definition and description of Heegner points on modular curves (or Shimura curves), we refer to the account given in \cite[Section 2]{BD1996}. 

\medskip
We fix an odd rational prime $p$ not dividing the discriminant of $K$ and coprime to $N$. From now on, we assume that $K$ satisfies Assumption \ref{assK} with respect to the Galois representation given by the Tate module $\TT:=\TT_p(\EE)$ of $E$.

\medskip
Combining \cite[Proposition 3.7]{Gro1991} and the discussion in \cite[Section 2]{BD1996}, one can construct, as in \cite[\S 2.3]{How2004}, Heegner points $y_{m,\alpha}\in\EE(K_\alpha[m])$ (denoted $P_{\alpha}[m]$ in \emph{loc. cit.}) for all $\alpha\in\Z_{\geq 0}$ and $m\in\mathcal{M}_\TT$ , satisfying the following properties:
\begin{enumerate}[(i)]
    \item for $\alpha\geq 1$ and all $m\in\mathcal{M}_\TT$, 
    \[
    N_{K_{\alpha+1}[m]/K_{\alpha}[m]}(y_{m,\alpha+1})=a_p(\EE)\cdot y_{m,\alpha}-y_{m,\alpha-1};
    \]
    \item if $p$ splits in $K$ as $p\OO_K=\frk{p}\bar{\frk{p}}$, then, for all $m\in\mathcal{M}_\TT$,
    \[
    N_{K_{1}[m]/K[m]}(y_{m,1})=(a_p(\EE)-\Frob_{\frk{p}}-\Frob_{\bar{\frk{p}}})\cdot y_{m,0};
    \]
    \item if $p$ is inert in $K$, then, for all $m\in\mathcal{M}_\TT$,
    \[
    N_{K_{1}[m]/K[m]}(y_{m,1})=a_p(\EE)\cdot y_{m,0};
    \]
    \item if $m\ell\in\MM_T$ (with $\ell$ a prime), then, for all $\alpha\geq 0$,
    \[
    N_{K_{\alpha}[m\ell]/K_{\alpha}[m]}(y_{m,\alpha})=a_\ell(\EE)\cdot y_{m,\alpha};
    \]
    \item if $m\ell\in\MM_T$ (with $\ell$ a prime), then, for all $\alpha\geq 0$,
    \[
    y_{m\ell,\alpha}\equiv \Frob_{\lambda_{m,\alpha}}y_{m,\alpha}\mod \lambda_{m\ell,\alpha}
    \]
    for every prime $\lambda_{m\ell,\alpha}$ of $K_\alpha[m\ell]$ above $\ell$ and setting $\lambda_{m,\alpha}=\lambda_{m\ell,\alpha}\cap K_{\alpha}[m]$.    
\end{enumerate}

We let $c_{m,\alpha}\in H^1(K_\alpha[m],\TT)$ denote the images of the points $y_{m,\alpha}$ under the Kummer map. They will be referred to as Heegner classes.

\begin{ass}
\label{ass: ss+noinv}
We assume that
\begin{enumerate}[(i)]
    \item the elliptic curve $\EE$ is supersingular at $p$;
    \item the mod $p$ reduction $\bar{\TT}$ of the $p$-adic Tate module of $\EE$ satisfies $H^0(K,\bar{\TT})=0$.
\end{enumerate} 
\end{ass}

In particular, we have that $a_p(\EE)=0$ if $p\geq 5$ and $a_p\equiv 0\mod p$ in general.

\medskip
Let $\xi$ be a choice of a root of the Hecke polynomial at $p$ for $E$ (so $\xi=\pm p^{1/2}$ if $p\geq 5$). It always has Euclidean absolute value $p^{1/2}$, including when $p=3$.

Following \cite[\S 2.5]{BD1996}, we can obtain regularized Heegner points (and classes) by setting, for $\alpha\geq 1$,
\[
y_{m,\alpha,\xi}:=\frac{y_{m,\alpha}}{\xi^\alpha} - \frac{y_{m,\alpha-1}}{\xi^{\alpha+1}}\in E(K_\alpha[m])\otimes\Q_p
\]
and, correspondingly,
\begin{equation}
\label{cmalphaxi}
c_{m,\alpha,\xi}:=\frac{c_{m,\alpha}}{\xi^\alpha} - \frac{\mathrm{cores}^{K_{\alpha}[m]}_{K_{\alpha-1}[m]}c_{m,\alpha-1}}{\xi^{\alpha+1}}\in H^1(K_\alpha[m],\VV),    
\end{equation}
where $\VV=\TT\otimes_{\Z_p}\Q_p$.

We let $c_{m,0,\xi}:=N_{K_1[m]/K[m]}(c_{m,1,\xi})$ and, correspondingly, $y_{m,0,\xi}:=\mathrm{cores}_{K_1[m]}^{K[m]} y_{m,1,\xi}$.

\medskip
As the reader will immediately notice, since we are working in a non-ordinary setting, it is necessary to invert $p$ everywhere in our discussion (in contrast to what happens in \emph{loc. cit.}).

\medskip
The advantage of the above definitions is that the family of points $\{y_{m,\alpha,\xi}\}_{\alpha\geq 0}$ (resp. classes $\{y_{m,\alpha,\xi}\}_{\alpha\geq 0}$) is compatible under the norm (resp. corestriction) along the $\Z_p$-anticyclotomic tower $K_\infty[m]/K[m]$, for all $m\in\mathcal{M}_\TT$.

\medskip
In the above discussion, we focused, for simplicity, on the case of elliptic curves over $\Q$, but the whole discussion immediately generalizes to those abelian varieties of $\mathrm{GL}_2$-type associated (by the construction of Shimura) with a modular newform $f\in S_2(\Gamma_0(N))$ (and the self-dual twist $\TT=\TT_p(f)(1)$ of its $p$-adic Galois representation). Here, as above, $p\nmid N$ and we assume the strong Heegner hypothesis. In this slightly more general setup, Assumption \ref{ass: ss+noinv} is replaced by the following.

\begin{ass}
\label{ass: fs+modp}
We assume that:
\begin{enumerate}
    \item the roots of the $p$-th Hecke polynomial $X^2-a_p(f)X+p$ of the modular newform $f\in S_2(\Gamma_0(N))$ are distinct (this is conjecturally always true) and $a_p(f)$ is not a $p$-adic unit;
    \item the mod $p$ reduction $\bar{\TT}$ of the $p$-adic Galois representation of $f$ satisfies $H^0(K,\bar{\TT})=0$.
\end{enumerate}
\end{ass}

In particular, we do not require that $a_p(f)=0$ in what follows.

\medskip
We summarize our discussion in the following.

\begin{prop}
\label{prop: regularizedclasses}
Let $f\in S_2(\Gamma_0(N))$ be a modular newform satisfying Assumption \ref{ass: fs+modp}, with associated $p$-adic Galois representation $\TT=\TT_p(f)(1)$. Let $\xi$ be a root of its $p$-th Hecke polynomial. Then, for every $\alpha\geq 0$ and $m\in\mathcal{M}_\TT$, there exist classes $c_{m,\alpha,\xi}\in H^1(K_\alpha[m],\VV)$ such that:
\begin{enumerate}[(i)]
    \item $\xi^{\alpha+1}\cdot c_{m,\alpha,\xi}$ lifts uniquely to a class in $H^1(K_\alpha[m],\TT)$;
    \item for all $m\in\mathcal{M}_\TT$ and $\alpha\geq 0$,
    \[
    \cores_{K_\alpha[m]}^{K_{\alpha+1}[m]} c_{m,\alpha+1,\xi}=c_{m,\alpha,\xi};
    \]
    \item if $m\ell\in\MM_T$ (with $\ell$ a prime), then, for all $\alpha\geq 0$,
    \[
    \cores_{K_\alpha[m]}^{K_{\alpha}[m\ell]} c_{m\ell,\alpha,\xi}=a_\ell(f)\cdot c_{m,\alpha,\xi};
    \]
    \item if $m\ell\in\MM_T$ (with $\ell$ a prime), then, for all $\alpha\geq 0$,
    \[
    \loc_{\lambda_{m\ell}} c_{m\ell,\alpha,\xi}=\mathrm{res}_{K_\alpha[m]}^{K_{\alpha}[m\ell]}\big(\Frob_\ell(\loc_{\lambda_m}c_{m,\alpha,\xi})\big)
    \]
    for every prime $\lambda_{m\ell,\alpha}$ of $K_\alpha[m\ell]$ above $\ell$ and setting $\lambda_{m,\alpha}=\lambda_{m\ell,\alpha}\cap K_{\alpha}[m]$.    
\end{enumerate}
\end{prop}

\subsection{Analytic Iwasawa cohomology classes}
In what follows, we work with $f\in S_2(\Gamma_0(N))$ satisfying Assumption \ref{ass: fs+modp} as above. We will fix a finite and large enough extension $E$ of $\Q_p$ containing the Fourier coefficients of $f$ and the roots of its $p$-th Hecke polynomial. As usual, $\OO$ will denote the ring of integers of $E$. The $p$-adic Galois representation $\TT=\TT_p(f)(1)$ of $f$ is defined over $\OO$, and we keep writing $\VV=\TT\otimes_\OO E$.

\medskip
Let $S$ be the set of primes of $K$ dividing $Np$. Note that, by construction, the classes $c_{m,\alpha,\xi}$ are unramified outside (the primes of $K_\alpha[m]$ above those in) $S$.

\medskip
Via Shapiro's lemma, we can view the classes $c_{m,\alpha,\xi}$ as elements of 
\[
H^1(K^S/K[m],\VV\otimes_E\Lambda_\alpha^{\iota}[1/p]),
\]
compatible under the maps induced by the natural projections $\Lambda_{\alpha+1}\twoheadrightarrow\Lambda_{\alpha}$. 

Here, as usual, the notation $\Lambda_\alpha^{\iota}$ means that the action of $g\in \Gal(\bar{K}/K[m])$ is given by the multiplication by the image of $g^{-1}$ in $\Gamma_\alpha$. Moreover, it follows immediately from \eqref{cmalphaxi} that 
\begin{equation}
    \Vert c_{m,\alpha,\xi}\Vert \leq p^{(\alpha+1)\ord_p(\xi)}
\end{equation}
Here $\Vert\cdot\Vert$ is the norm induced by the choice of $\OO$-lattice given by $\TT\otimes_\OO\Lambda_\alpha^\iota$.

\medskip
We are now ready to apply the machinery of \cite[\S 2.3]{LZ2016} to produce distribution-valued cohomology classes. We identify $\Gamma^\ac$ with $\Gamma=1+p\Z_p$ via the anticyclotomic character given by sending $\gamma^\ac$ to $1+p$. We recall the definitions concerning distributions over $\Gamma$. 

\begin{defi}
Let $\lambda\geq 0$ be a real number. Let $\mathcal{C}_\lambda=\mathcal{C}_\lambda(\Gamma,E)$ denote the Banach space of $E$-valued order-$r$ functions on $\Gamma$, defined as in \cite[\S I.5]{Col2010} (here we identify $\Gamma$ with the additive group $\Z_p$) and let $\mathcal{D}_\lambda=\mathcal{D}_\lambda(\Gamma,E)$ be the continuous $E$-dual of $\mathcal{C}_\lambda$, i.e., the space of order-$\lambda$ $E$-valued distributions on $\Gamma$.
\end{defi}

As explained in \cite[\S 2.2]{LZ2016}, the spaces $\mathcal{D}_\lambda$ carry a standard norm which induces the so-called \emph{strong} topology on them (as opposed to the \emph{weak} topology, afforded by pointwise convergence on $\mathcal{C}_\lambda$).

If $W$ is a finite-dimensional $E$-vector space (equipped with the norm associated to the choice of an $\OO$-lattice), we obtain a natural norm $\Vert\cdot\Vert_{W,\lambda}$ on the space $V\otimes_E\mathcal{D}_\lambda=\mathcal{D}_\lambda(\Gamma,W)$ of $W$-valued order-$\lambda$ distributions on $\Gamma$.

In what follows, we will write $\mathcal{C}_\lambda(\Gamma^\ac,W)$ and $\mathcal{D}_\lambda(\Gamma^\ac,W)$ to denote the analogous spaces of functions and distributions obtained via the identification $\Gamma^\ac\cong 1+p\Z_p$.

\medskip
If, moreover, $W$ carries a continuous $E$-linear action of a closed subgroup $G$ of $\mathrm{Gal}(\bar{\Q}/K)$, then the continuous cohomology group $H^1(G,\mathcal{D}_\lambda(\Gamma^\ac,W))$ carries a seminorm, which we still denote $\Vert\cdot\Vert_{W,\lambda}$, or simply $\Vert\cdot\Vert_\lambda$ when $W$ is clear from the context.

\medskip


\begin{rmk}
As explained in \cite[\S 2.4]{LZ2016}, when $\lambda=0$ the space $\mathcal{C}_0$ is given by $E$-valued continuous functions on $\Gamma$, so that $\mathcal{D}_0$ is the space of $E$-valued measures on $\Gamma$ and there is a natural identification between Iwasawa cohomology and cohomology of the space of measures, i.e.,
\[
H^1(K^S/K,\mathcal{D}_0(\Gamma^\ac,\VV))\cong\Big(\varprojlim_{\alpha}H^1(K^S/K_\alpha,\TT)\Big)\otimes_\OO E.
\]
An analogous statement holds with $K$ replaced by $K[m]$ for $m\in\mathcal{M}_\TT$, using the decomposition $\mathrm{Gal}(K[mp^\infty]/K)\cong\Gal(K[m]/K)\times\Gamma^\ac$.
\end{rmk}

\begin{prop}
\label{prop: anIwclasses}
In the above setting (in particular under Assumption \ref{ass: fs+modp}), for every $m\in\mathcal{M}_\TT$, there exists a unique class 
\[
\mbf{c}_{m,\infty,\xi}\in H^1(K^S/K[m],\mathcal{D}_{\ord_p(\xi)}(\Gamma^\ac,\VV))
\]
specializing to $c_{m,\alpha,\xi}$ under the maps induced by the quotient maps $\Gamma^\ac\twoheadrightarrow\Gamma_\alpha$. Moreover, $\Vert \mbf{c}_{m,\infty,\xi}\Vert_{\VV,\ord_p(\xi)}\leq C$ for all $m\in\mathcal{M}_\TT$, where $C$ is a constant independent of $m$.
\begin{proof}
This is a direct application of \cite[Proposition 2.3.3]{LZ2016} (in the case $\lambda=\ord_p(\xi)<1$ and $h=0$, with the notation of \emph{loc. cit.}). Since we assume that $H^0(K,\bar{\TT})=0$, it follows easily that $H^0(K^\ac[m],\TT)=0$, so we can lift uniquely the classes produced by \emph{loc. cit.} to classes in  $H^1(K^S/K[m],\mathcal{D}_{\ord_p(\xi)}(\Gamma^\ac,\VV))$ satisfying the required properties.
\end{proof}
\end{prop}

Note that $\mathcal{D}_{\ord_p(\xi)}(\Gamma^\ac,\VV)$ injects naturally into $\mbf{V}=\VV\otimes_E\HH^{\ac,\iota}$, so we can view the classes $\mbf{c}_{m,\infty,\xi}$ as elements of the analytic Iwasawa cohomology group $H^{1}_{\an,S}(K^{\ac}[m],\VV)$.

\medskip
It is well-known that (the restriction to $G_{\Q_p}$ of) the representation $\VV$ is trianguline, and that we can fix a triangulation of the corresponding overconvergent $(\varphi,\Gamma^\cyc)$-module over the Robba ring $\mathcal{R}$ (here $\mathcal{R}$ means the Robba ring over $\Q_p$ with $E$-coefficients) associated with the choice of a root $\xi$ of $X^2+a_p(f)X+p$ as
\begin{equation}
\label{triangulation}
0\to\mathcal{R}(\delta_1)\to \mbf{D}^\dagger_{\rig}(\VV|_{G_{\Q_p}})\to \mathcal{R}(\delta_2)\to 0,    
\end{equation}
where:
\begin{enumerate}[(i)]
    \item for any continuous character $\delta:\Q_p^\times\to E^\times$, $\mathcal{R}(\delta)$ denotes the rank one $(\varphi,\Gamma^\cyc)$-module with basis $\{e_{\delta}\}$ and structure completely determined by $\varphi(e_\delta)=\delta(p) e_\delta$ and $\gamma\cdot e_{\delta}=\delta(\chi_\cyc(\gamma))e_\delta$ for $\gamma\in\Gamma^\cyc$;
    \item $\delta_1:\Q_p^\times\to E^\times$ is the character uniquely determined by $\delta_1(p)=\xi$ and $\delta_1(x)=x$ for $x\in\Z_p^\times$;
    \item $\delta_2:\Q_p^\times\to E^\times$ is the unramified character determined by $\delta_2(p)=\xi^{-1}$.
\end{enumerate}

In what follows, we will also resume the notations $\mathcal{D}_p^+:=\mathcal{R}(\delta_1)$ and $\mathcal{D}_p^-:=\mathcal{R}(\delta_2)$.

\begin{lemma}
\label{lemma: allgeneric}
With the above notation, every continuous character $\chi:\Gamma^{\ac}\to E_{\chi}^{\times}$ is $\mathcal{D}^+_\frk{p}$-generic, for all $\frk{p}\mid p$.
\begin{proof}
We have to check that $H^0(K_\frk{p},\mathcal{D}_{\frk{p}}^-(\chi^{-1}))=0$ and $H^2(K_\frk{p},\mathcal{D}_{\frk{p}}^+(\chi^{-1}))=0$ for all $\frk{p}\mid p$ for all $\chi:\Gamma^{\ac}\to E_{\chi}^{\times}$. We can assume directly that $E_\chi=E$. Let $\delta^\pm: K_\frk{p}^\times\to E^\times$ be the character corresponding to the rank one $(\varphi,\Gamma^\cyc)$-module $\mathcal{D}_{\frk{p}}^\pm(\chi^{-1})$ and choose $\varpi_\frk{p}=p$ as uniformizer for $K_\frk{p}$. Write $\chi_\frk{p}: K_\frk{p}^\times\to E^\times$ to denote the character corresponding to the restriction of $\chi$ to a decomposition group at $\frk{p}$ via local class field theory. In particular, $|\chi_{\frk{p}}(p)|_p=1$ and $\delta^+=(\delta_1\circ N_{K_\frk{p}/\Q_p})\cdot\chi_\frk{p}^{-1}$, $\delta^-=(\delta_2\circ N_{K_\frk{p}/\Q_p})\cdot\chi_\frk{p}^{-1}$.

If $p$ splits in $K$ (so $K_\frk{p}$ is identified with $\Q_p$), then 
\[
|\delta^+(p)|_p=|\delta_1(p)\chi_{\frk{p}}^{-1}(p)|_p=|\delta_1(p)|_p=|\xi|_p\quad\Rightarrow\quad 1/p<|\delta^+(p)|_p<1.
\]
If $p$ is inert in $K$, then
\[
|\delta^+(p)|_p=|\delta_1(p^2)\chi_{\frk{p}}^{-1}(p)|_p=|\delta_1(p^2)|_p=|\xi^2|_p\quad\Rightarrow\quad 1/p^2<|\delta^+(p)|_p<1.
\]
If $H^2(K_\frk{p},\mathcal{D}_{\frk{p}}^+(\chi^{-1}))\neq 0$, point (2) in \cite[Proposition 6.2.8]{KPX2014} implies that $\delta^+(p)=p^n$ (resp. $\delta^+(p)=p^{2n}$) for some $n\in\Z_{\geq 0}$ when $p$ splits in $K$ (resp. $p$ is inert in $K$). The above inequalities show that this is never the case for our $\delta^+$. 

Similar computations and point (1) in \cite[Proposition 6.2.8]{KPX2014} imply that 
\[
H^0(K_\frk{p},\mathcal{D}_{\frk{p}}^-(\chi^{-1}))=0.
\]
\end{proof}
\end{lemma}
\begin{teo}
The family of classes $\{\mbf{c}_{m,\infty,\xi}\}_{m\in\mathcal{M}_\TT}$ affords an analytic anticyclotomic Euler system (in the sense of Definition \ref{defi: anES}) for the triple $(\VV,\{\frk{F}_\frk{p}\}_{\frk{p}},\mathcal{B}_\TT)$, with local condition at $\frk{p}\mid p$ induced by the choice of the rank one sub-$(\varphi,\Gamma^\cyc)$ module $\mathcal{D}_p^+$ of $\mbf{D}^\dagger_{\rig}(\VV|_{G_{\Q_p}})$.
\begin{proof}
We prove that conditions $(A_1)$, $(A_2)$, and $(A_3)$ of Definition \ref{defi: anES} are satisfied. Condition $(A_1)$ follows immediately from the seminorm bound obtained in Proposition \ref{prop: anIwclasses}. 

\medskip
Condition $(A_2)$ prescribes that, for any prime $\frk{p}\mid p$ in $K$, for any $m\in\MM_{\TT}$ and any prime $v\mid\frk{p}$ in $K[m]$,
    \[
    \mathrm{loc}_v(\mbf{c}_{m,\infty,\xi})\in H^1_{\FF_{\frk{p}}}(K[m]_v,\VV\otimes_E\HH^{\ac,\iota}),
    \]
i.e., that $\mathrm{loc}_v(\mbf{c}_{m,\infty,\xi})$ lies in the image of $H^1(K[m]_v,\mbf{D}_\frk{p}^+)$ inside 
\[
H^1(K[m]_v,\mbf{D}_{\frk{p}})=H^1(K[m]_v,\VV\otimes_E\HH^{\ac,\iota}),
\]
where $\mbf{D}_{\frk{p}}$ is the overconvergent family of $(\varphi,\Gamma^\cyc)$-modules attached to $\mbf{V}|_{G_{K_\frk{p}}}$ and $\mbf{D}^+_{\frk{p}}$ is the rank one submodule obtained using the triangulation \eqref{triangulation} of $\VV$. The argument is essentially the same as in \cite[\S 6.3]{JLZ2021} (actually, our case is simpler than the one treated in \emph{op. cit.}), so we will just give a sketch. It is enough to combine the following observations.
\begin{enumerate}[(i)]
    \item For all characters $\chi:\Gamma^\ac\to\bar{\Q}_p^\times$ of finite order, for all $v\mid\frk{p}$ as above, we have
    \[
    \loc_v(\chi(\mbf{c}_{m,\infty,\xi}))\in H^1_g(K[m]_v,\VV(\chi^{-1})),
    \]
    where $H^1_g$ is the \emph{geometric} Bloch--Kato subspace. This is a direct consequence of the fact that the classes $c_{m,\alpha,\xi}$ lie in the image of a suitable \'{e}tale cycle class map and that $\chi(\mbf{c}_{m,\infty,\xi})$ is a specialization of $c_{m,\alpha,\xi}$ for $\alpha$ large enough, when $\chi$ is of finite order.
    \item For $\chi$ as in (i), the Bloch--Kato conditions $H^1_e$, $H^1_f$, $H^1_g$ on $H^1(K[m]_v,\VV(\chi^{-1}))$ coincide. For this, it is enough to check that 
    \[
    \mbf{D}_{\cris,K[m]_v}(\VV(\chi^{-1}))^{\varphi=1}=0=\mbf{D}_{\cris,K[m]_v}(\VV(\chi))^{\varphi=1}
    \]
    (recall that $\VV$ is Kummer self-dual by design). But Frobenius acts with eigenvalues of Euclidean norm $p^{-1/2}$ on  $\mbf{D}_\cris(\VV)$ and $\chi$ has finite order, so the requirement is satisfied.
    \item For $\chi$ as in (i), the local condition at $v\mid\frk{p}$ on $H^1(K[m]_v,\VV(\chi^{-1}))$ induced by the triangulation \eqref{triangulation} coincides with $H^1_e=H^1_f=H^1_g$, since by design $\mathcal{D}_p^+$ has Hodge--Tate weight $1$ and $\mathcal{D}_p^-$ has Hodge--Tate weight $0$ (restricting to $K[m]_v$ and twisting by $\chi$ does not affect Hodge--Tate weights, since $\chi$ has finite order).
\end{enumerate}
From these observations, we deduce that the image of $\mathrm{loc}_v(\mbf{c}_{m,\infty,\xi})$ in $H^1(K[m]_v,\mbf{D}_{\frk{p}}^-)$ specializes to zero at all finite order characters $\chi$ of $\Gamma^\ac$. Since those characters are Zariski dense in $W^\ac$, the image of $\mathrm{loc}_v(\mbf{c}_{m,\infty,\xi})$ in $H^1(K[m]_v,\mbf{D}_{\frk{p}}^-)$ is zero as well.

\medskip
Finally, thanks to Propositions \ref{prop: regularizedclasses} and \ref{prop: anIwclasses}, the only requirement left to check in condition $(A_3)$ is that the classes $\chi(\mbf{c}_{m,\infty,\xi})$ satisfy the \emph{finite} local condition at the \emph{bad} primes, i.e., the primes dividing $N$. As in \cite[Proposition 6.1.1]{JLZ2021}, this follows from \cite[Corollary B.3.5]{Rub2000} (upgraded to analytic Iwasawa cohomology), since $N$ is only divisible by primes split in $K$. Alternatively, one can also exploit the fact that $\TT_p(f)$ is pure of weight $-1$ (cf. \cite{Saito1997}) and, staring at the proof of Proposition \ref{prop: pure-1}, realize that for finite order characters it always follows that $H^1_f(K_v,\TT(\chi^{-1}))=H^1(K_v,\TT(\chi^{-1}))=0$ for all primes $v$ of $K$ dividing $N$.
\end{proof}
\end{teo}

\begin{rmk}
It follows that since, for $v\mid\frk{p}\mid p$,  $H^0(K[m]_v,\mbf{D}_{\frk{p}}^-)=0$ (by Lemmas \ref{lemma: rankonetrick} and \ref{lemma: allgeneric}), the map
\[
H^1(K[m]_v,\mbf{D}_\frk{p}^+)\to H^1(K[m]_v,\mbf{D}_\frk{p})
\]
is injective, so $\loc_v(\mbf{c}_{m,\infty,\xi})$ is the image inside $H^1(K[m]_v,\mbf{D}_\frk{p})$ of a unique element in $H^1(K[m]_v,\mbf{D}_\frk{p}^+)$ (and similarly for the base class $\mbf{c}_{K,\infty,\xi}$).
\end{rmk}

We introduce the two following conditions on $\TT_p(f)$:
\begin{align}
\label{absirr}
\tag{irr}
&\text{the residual $G_\Q$-representation $\overline{\TT_p}(f)$ is absolutely irreducible.}\\
\label{nontrivialscalar}
\tag{sclr}
&\text{there exists $\sigma\in G_\Q$ acting on  $\overline{\TT_p}(f)$ as a non-trivial scalar.}
\end{align}

As above, let $\xi$ be a fixed root of the $p$-th Hecke polynomial for $f$. We consider the analytic Selmer complex $\widetilde{R\Gamma}(K,\mbf{V};\Delta_\xi)$. Here $\Delta_\xi$ denotes the local conditions obtained as in Definition \ref{def: analyiticlocalconditions}, relying on the choice of the triangulation \eqref{triangulation}.

\begin{teo}
\label{thm: final}
In the above setting, we always have $\mbf{c}_{K,\infty,\xi}\neq 0$. If, moreover, the conditions \eqref{absirr} and \eqref{nontrivialscalar} are satisfied, then the $\HH^\ac$-rank of $\widetilde{H}^2(K,\mbf{V};\Delta_\xi)$ and $\widetilde{H}^1(K,\mbf{V};\Delta_\xi)$ is one, and moreover
\[
\mathrm{char}_{\HH^\ac}\widetilde{H}^2(K,\mbf{V};\Delta_\xi)_{\mathrm{tors}}\;\Big | \;\mathrm{char}_{\HH^\ac}\Bigg(\frac{\widetilde{H}^1(K,\mbf{V};\Delta_\xi)}{\mbf{c}_{K,\infty,\xi}\cdot\HH^\ac}\Bigg)^2
\]
\begin{proof}
The non-triviality of $\mbf{c}_{K,\infty,\xi}$ is a consequence of the celebrated work of Cornut \cite{Cor2002} (for $f$ associated with an elliptic curve over $\Q$) and Cornut--Vatsal \cite[Theorem 1.10]{CV2007} (treating all newforms $f\in S_2(\Gamma_0(N))$, and actually much more), together with the injectivity of the relevant Kummer maps. We are thus left to see that, if \eqref{absirr} and \eqref{nontrivialscalar} hold, then the hypotheses of Theorem \ref{anIwadiv} are satisfied. The purity of $\TT$ is well-known, cf. for instance \cite{Saito1997}. Hence, we are left to show that the triple $(\TT=\TT_p(f),\FF,\mathbb{B}')$ satisfies Assumption \ref{assT}.

Condition H.1) follows from \eqref{absirr} and \cite[Lemma 3.3.4]{SweetingKoly}.

Condition H.3) is immediate from \cite[Lemma 3.7.1]{MR2004} and the fact that our local conditions (including those at primes dividing $p$) are obtained by propagation from local conditions on the Galois cohomology of $\VV$. 

For H.4), the required pairing is the Weil pairing. For non-constant ultraprimes or constant ultraprimes associated with a prime not dividing $p$, it is well-known that the \emph{finite} condition satisfies the required orthogonality. For $\frk{p}\mid p$, it is easy to see that, in our case, the local condition on $H^1(K_{\frk{p}},\VV)$ afforded by our choice of triangulation coincides with the Bloch--Kato condition $H^1_f$ (in fact, in our setting, the Bloch--Kato conditions $H^1_e, H^1_f, H^1_g$ always coincide), which is known to satisfy the orthogonality requirements in H.4). 

Condition H.5) follows immediately from the fact that $\TT$ is odd as $G_\Q$-representation and from the Galois equivariance of the Weil pairing.

Finally, condition H.2) follows from \eqref{nontrivialscalar}, combining \cite[Lemma 3.3.4]{SweetingKoly} and Proposition \ref{prop: H2+} (the latter is applicable, since we have verified H.1), H.4) and H.5) independently).
\end{proof}
\end{teo}

\printbibliography

\end{document}